\documentclass[11pt,reqno]{amsart}

\usepackage{mathtools,amssymb,amsthm}
\usepackage{bm}
\usepackage{empheq, esint}

\usepackage[a4paper,margin=2.5cm]{geometry}
\usepackage{xcolor}
\usepackage{graphicx}
\usepackage{subcaption}

\usepackage[english]{babel}
\usepackage{csquotes}
\usepackage[backref=page]{hyperref}
\hypersetup{
  pdftitle={Ivrii's conjecture and the two-term Weyl law in the plane},
  pdfauthor={Hongtao Hu, Long-Han Huang, Wenming Zou}
}
\usepackage{orcidlink}

\newtheorem{theorem}{Theorem}[section]
\newtheorem{lemma}[theorem]{Lemma}
\newtheorem{corollary}[theorem]{Corollary}
\newtheorem{proposition}[theorem]{Proposition}

\newtheorem*{conjecture}{Conjecture}

\theoremstyle{definition}

\theoremstyle{remark}
\newtheorem{remark}[theorem]{Remark}

\numberwithin{equation}{section}

\makeatletter
\renewcommand{\subsection}{\@startsection{subsection}{2}%
  \z@{.75\linespacing\@plus.4\linespacing}{.32\linespacing}%
  {\normalfont\bfseries}}
\renewcommand{\subsubsection}{\@startsection{subsubsection}{3}%
  \z@{.55\linespacing\@plus.3\linespacing}{.22\linespacing}%
  {\normalfont\itshape}}
\makeatother

\newcommand{\RR}{\ensuremath{\mathbb{R}}}
\newcommand{\CC}{\ensuremath{\mathbb{C}}}

\DeclareMathOperator{\diam}{diam}

\newcommand{\mi}{\mathrm{i}}
\newcommand{\me}{\mathrm{e}}

\newcommand{\ol}{\overline}

\newcommand{\xqedhere}[2]{\rlap{\hbox to#1{\hfil\llap{\ensuremath{#2}}}}}
\newcommand{\orcid}[1]{\textsuperscript{\orcidlink{#1}}}

\title[Ivrii's conjecture and the two-term Weyl law in the plane]{Ivrii's conjecture and the two-term Weyl law in the plane}

\author[Hongtao Hu]{Hongtao Hu\,\orcid{0009-0000-5966-3130}}
\address{Department of Mathematical Sciences, Tsinghua University, Beijing 100084, China}
\email{\href{mailto:huht23@mails.tsinghua.edu.cn}{\texttt{huht23@mails.tsinghua.edu.cn}}}

\author[Long-Han Huang]{Long-Han Huang\,\orcid{0009-0003-1864-2829}}
\address{Department of Mathematical Sciences, Tsinghua University, Beijing 100084, China}
\email{\href{mailto:huanglh22@mails.tsinghua.edu.cn}{\texttt{huanglh22@mails.tsinghua.edu.cn}}}

\author[Wenming Zou]{Wenming Zou\,\orcid{0000-0002-4178-9568}}
\address{Department of Mathematical Sciences, Tsinghua University, Beijing 100084, China}
\email{\href{mailto:zou-wm@mail.tsinghua.edu.cn}{\texttt{zou-wm@mail.tsinghua.edu.cn}}}

\date{December 18, 2026}

\begin{document}

\begin{abstract}
For every smooth bounded planar open set, we prove that the set of periodic points of the billiard flow has Liouville measure zero. This proves Ivrii's conjecture in dimension two. As a consequence, we obtain the two-term Weyl law for both the Dirichlet and Neumann eigenvalue counting functions, with the leading coefficient determined by the area and the second coefficient by the perimeter.
\end{abstract}

\maketitle

\medskip
\noindent\textbf{Note on this preliminary version.}
This is NOT the version we had intended to share. On 17~December~2026, we first learned of the preprint \href{https://hexagonmath.org/2612.02351v1}{\texttt{hexagon:2612.02351v1}} by Peng and Wu, submitted to Hexagon on 15~December~2026. We have therefore decided to release this preliminary version, written with the assistance of ChatGPT. Our overall approach to the planar case differs substantially from that of Peng and Wu. The two proofs nevertheless share some algebraic and differential-algebraic techniques.

We completed the work in November 2026. Our original manuscript was approximately 150 pages long. We spent the next several weeks refining the proof. On 15~December~2026, we uploaded a preliminary draft to a private GitHub repository, which we have since made public.\footnote{\url{https://github.com/HuangMath/Ivrii_2D}} For the present version, we have rewritten parts of the manuscript ourselves. We will make a more readable version available shortly.
\par\medskip

\setcounter{tocdepth}{1}
\tableofcontents

\section{Introduction}

For a smooth bounded planar open set, Weyl's law determines the area from either the Dirichlet or the Neumann spectrum. Does the perimeter appear in the next term of the eigenvalue counting function? In this paper, we answer this question by proving Ivrii's conjecture on periodic billiard trajectories in dimension two.

Let~$\Omega\subseteq\RR^d$, $d\ge2$, be a nonempty smooth bounded open set. We denote the Dirichlet and Neumann eigenvalues of $-\Delta$ on~$\Omega$ by
\[
 0<\lambda_1(\Omega)\le\lambda_2(\Omega)\le\cdots,
 \qquad
 0=\mu_1(\Omega)\le\mu_2(\Omega)\le\cdots,
\]
respectively, with each eigenvalue repeated according to its multiplicity. If~$\Omega$ has $r$ connected components, then $\mu_1(\Omega)=\cdots=\mu_r(\Omega)=0<\mu_{r+1}(\Omega)$. The corresponding eigenvalue counting functions $N_{\mathrm{D}}^\Omega,N_{\mathrm{N}}^\Omega\colon\RR\to\{0,1,2,\ldots\}$ are defined by
\[
 N_{\mathrm{D}}^\Omega(E)
 =\#\{j\ge1:\lambda_j(\Omega)\le E\},\qquad
 N_{\mathrm{N}}^\Omega(E)
 =\#\{j\ge1:\mu_j(\Omega)\le E\}.
\]
When the underlying open set is clear, we omit the superscript~$\Omega$. We write $N_{\mathrm{D}}^{<}(E)$ and $N_{\mathrm{N}}^{<}(E)$ for the corresponding counts of eigenvalues strictly less than~$E$.

Let~$\omega_k$ denote the volume of the unit ball in~$\RR^k$. Weyl's law~\cite{Weyl1911,Ivrii2016} states that
\[
 N_{\mathrm{D}}(E)\sim N_{\mathrm{N}}(E)\sim
 \frac{\omega_d}{(2\pi)^d}|\Omega|E^{d/2}
 \qquad\text{as }E\to+\infty\,.
\]
Thus the leading term depends on~$\Omega$ only through its volume and is independent of the boundary condition. A sharper estimate is known for smooth bounded domains~\cite[\S3]{Ivrii1980}. That is, for both boundary conditions, we have
\[
 N_{\mathrm{B}}(E)
 =\frac{\omega_d}{(2\pi)^d}|\Omega|E^{d/2}
 +O(E^{(d-1)/2})
 \qquad\text{as }E\to+\infty,
 \quad \mathrm{B}\in\{\mathrm{D},\mathrm{N}\}.
\]
It is therefore natural to ask whether the limit
\[
 \lim_{E\to+\infty}
 \frac{N_{\mathrm{B}}(E)-\dfrac{\omega_d}{(2\pi)^d}|\Omega|E^{d/2}}
 {E^{(d-1)/2}}
\]
exists and, if so, how it depends on the geometry of~$\partial\Omega$ and the boundary condition.

The question of a second term in the eigenvalue asymptotics goes back to Weyl~\cite[pp.~199--200]{Weyl1913}. His conjecture asserts that this term is proportional to the surface measure~$|\partial\Omega|$ of the boundary. For the planar case, see Vinogradov and Postnikov~\cite[p.~2]{VinogradovPostnikov1967}. For the formulation in arbitrary dimension, see B\'erard~\cite[p.~36, (6)]{Berard1983} and Ivrii~\cite[(1.1)--(1.2)]{Ivrii2016}.

\begin{conjecture}[Weyl]
Let~$\Omega\subseteq\RR^d$, $d\ge2$, be a smooth bounded domain. Then, as~$E\to+\infty$,
\begin{align*}
 N_{\mathrm{D}}(E)
 &=\frac{\omega_d}{(2\pi)^d}|\Omega|E^{d/2}
   -\frac{\omega_{d-1}}{4(2\pi)^{d-1}}|\partial\Omega|E^{(d-1)/2}
   +o(E^{(d-1)/2})\,,\\
 N_{\mathrm{N}}(E)
 &=\frac{\omega_d}{(2\pi)^d}|\Omega|E^{d/2}
   +\frac{\omega_{d-1}}{4(2\pi)^{d-1}}|\partial\Omega|E^{(d-1)/2}
   +o(E^{(d-1)/2})\,.
\end{align*}
\end{conjecture}

In 1980, Ivrii~\cite[pp.~98--99]{Ivrii1980} established both asymptotic formulas under a dynamical assumption on the billiard flow in~$\Omega$. In the same year,
Melrose~\cite{Melrose1980} established the two-term law for compact
Riemannian manifolds with strictly geodesically concave boundary under
additional dynamical hypotheses
(see B\'erard~\cite[p.~36]{Berard1983}). The connection with billiard dynamics arises through the wave equation. The short-time asymptotics of the wave trace determine the two coefficients in Weyl's conjecture. To obtain the remainder $o(E^{(d-1)/2})$ for the counting functions themselves, Ivrii's Tauberian argument requires information about the wave trace on arbitrarily long time intervals. It is here that periodic billiard trajectories enter the proof~\cite[\S\S2--3]{Ivrii1980}.

A billiard trajectory in~$\Omega$ consists of straight line segments traversed at unit speed, with specular reflections at~$\partial\Omega$. A trajectory is called regular if all its reflections are transverse and only finitely many reflections occur in any bounded time interval. It is periodic if it returns to its initial position and direction after a positive time.

Ivrii's assumption is that the set of initial states giving rise to periodic trajectories has Liouville measure zero. Under this assumption, for each fixed~$T>0$, the initial states of periodic trajectories of period at most~$T$ can be confined to a set of arbitrarily small measure. This allows Ivrii to estimate their contribution to the remainder and then let~$T\to+\infty$~\cite[\S3, (3.3)--(3.6)]{Ivrii1980}. Ivrii~\cite{Ivrii2019} conjectured
that this assumption holds for every smooth bounded
Euclidean domain.

\begin{conjecture}[Ivrii~{\cite[Conjecture~7.4.16]{Ivrii2019}}]
Let~$\Omega\subseteq\RR^d$, $d\ge2$, be a smooth bounded open set. Then the set of periodic points of the regular billiard flow in~$\Omega\times S^{d-1}$ has Liouville measure zero.
\end{conjecture}

\subsection{Previous results}

We first review the developments concerning a fixed number of reflections. For three reflections, Rychlik~\cite[Theorem~1.2]{Rychlik1989} proved the measure-zero assertion for smooth strictly convex planar billiards, and Wojtkowski~\cite[\S4]{Wojtkowski1994} gave a proof using Jacobi fields. Vorobets~\cite{Vorobets1994} extended the conclusion to bounded domains of arbitrary dimension with piecewise $C^1$ boundary. In the plane, Merenkov and Zharnitsky~\cite[Theorem~1.1]{MerenkovZharnitsky2012} showed that the three-periodic set has Hausdorff dimension at most one when the boundary is $C^3$.

For four reflections, Glutsyuk and Kudryashov~\cite[Theorem~2]{GlutsyukKudryashov2012} established the measure-zero assertion for planar billiards with piecewise $C^4$ boundary. Their proof uses Pfaffian systems to reduce the smooth problem to a local analytic one~\cite[Theorems~3--4 and \S2.5]{GlutsyukKudryashov2012}. The space of polygon vertices also figures in the work of Baryshnikov and Zharnitsky~\cite{BaryshnikovZharnitsky2005}, who used distributions on this space to study families of periodic polygons. Fierobe~\cite[Theorem~3.40]{Fierobe2021} used a related Pfaffian reduction for local billiards in which every pair in a product of positive-measure subsets of two consecutive mirrors extends to a periodic orbit. In the complex analytic setting, Glutsyuk~\cite[Theorem~1.7]{Glutsyuk2017} classified the planar billiards with analytic mirrors that admit an open family of quadrilateral trajectories.

Under further assumptions on the boundary, the measure-zero assertion is known for arbitrarily large periods. Glutsyuk~\cite[Theorem~1.9 and Corollary~1.10]{Glutsyuk2014} treated odd periods for piecewise algebraic planar billiards whose complexified mirrors avoid the two isotropic points at infinity. For strictly convex planar billiards with analytic boundary, Vasil'ev~\cite{Vasilev1983} obtained the measure-zero conclusion for every period (see also~\cite{Vasilev1984}). Novitskii and Safarov~\cite[Corollary~4.6]{NovitskiiSafarov2001} treated the strictly convex quasianalytic case. Weinreich~\cite[Theorem~7.14]{Weinreich2025} established the all-period conclusion for classical billiards in generic real algebraic domains.

The connection between periodic trajectories and spectral asymptotics can already be seen on closed manifolds, where Duistermaat and Guillemin~\cite[Corollary~1.2 and Theorem~3.5]{DuistermaatGuillemin1975} related the singularities of the wave trace to the periods of the geodesic flow and obtained counting asymptotics under a nonperiodicity hypothesis. In the planar setting, periodic billiard trajectories also enter estimates for the size of the remainder. Eswarathasan, Polterovich and Toth~\cite[Theorem~1.3]{EswarathasanPolterovichToth2016} obtained lower bounds on the mean absolute Weyl remainder for smooth bounded star-shaped domains with an admissible family of periodic trajectories.

For smooth bounded domains, Safarov and Filonov~\cite[Theorems~1.4 and~2.1]{SafarovFilonov2010} obtained bounds at the scale of the second Weyl term, including two-sided estimates for the difference between the Neumann and Dirichlet counting functions. On balls and spherical shells, Guo, Jiang, Wang and Yang~\cite[Theorem~1.1]{GuoJiangWangYang2026} obtained pointwise remainder estimates under both boundary conditions.
For rectifiable Jordan domains,
Baur~\cite[Theorem~1.1]{Baur2026Jordan}
expressed the Dirichlet counting deficit from the area term
in terms of the eigenphases of the adjoint of the boundary
monodromy operator introduced by
Tang and Wang~\cite[\S2.3]{TangWang2026}.

Averaging the counting function allows two-term asymptotics under weaker boundary regularity. Frank and Geisinger~\cite[Theorem~1.1]{FrankGeisinger2011} proved a two-term formula for the first Dirichlet Riesz mean on $C^{1,\alpha}$ domains with $0<\alpha\leq 1$. Frank and Larson~\cite[Theorem~1.1]{FrankLarson2020} extended this formula to bounded Lipschitz open sets and later established two-term asymptotics on the same class for Riesz means of every positive order under both boundary conditions~\cite[Theorem~1.1]{FrankLarson2025}.

\subsection{Main results}
Let $\Omega\subseteq\RR^2$ be a nonempty smooth bounded open set. Let $n_{\rm in}$ denote the inward unit normal. The collision section is
\[
 \Sigma_{\Omega}=\{(x,v)\in\partial \Omega\times S^1:v\cdot n_{\rm in}(x)>0\}.
\]
We equip $\Sigma_{\Omega}$ with the measure $\mu$ defined by
\[
 \mathrm{d}\mu=\cos\varphi\,\mathrm{d}s\,\mathrm{d}\varphi,
\]
where $s$ is arclength on $\partial \Omega$ and $\varphi\in(-\pi/2,\pi/2)$ is the signed angle from $n_{\rm in}(x)$ to $v$. For $(x,v)\in\Sigma_{\Omega}$, let $x'$ be the first point of $\partial \Omega$ met by the ray $x+tv$ with $t>0$. The collision at $x'$ is called \emph{transverse} if $v\cdot n_{\rm in}(x')\ne0$. For a transverse collision, the billiard map is defined by
\[
 B(x,v)=\bigl(x',v-2(v\cdot n_{\rm in}(x'))n_{\rm in}(x')\bigr).
\]
The map $B$ preserves $\mu$, as shown in the proof of Lemma~\ref{lem:periodic-flow}. Throughout the paper, for every integer $p\ge1$, the notation $B^p$ denotes the $p$-fold composition
\[
 B^p=\underbrace{B\circ\cdots\circ B}_{p\text{ factors}}.
\]
We set $B^0=\mathrm{id}_{\Sigma_{\Omega}}$ and use $B^{-p}=(B^{-1})^p$ wherever the corresponding backward iterates are defined. For each integer $p\ge1$, let $\operatorname{Dom}(B^p)\subseteq\Sigma_{\Omega}$ consist of the states $(x,v)$ whose first $p$ flights have positive length and end at transverse collisions. Define
\[
 \mathcal P_p
 =\{(x,v)\in\operatorname{Dom}(B^p):B^p(x,v)=(x,v)\}.
\]
The least period of a point in $\mathcal P_p$ may be a proper divisor of $p$. We prove Ivrii's conjecture in dimension two.

\begin{theorem}\label{thm:ivrii}
Let~$\Omega\subseteq\RR^2$ be a nonempty smooth bounded open set. Then
\[
 \mu(\mathcal P_p)=0 \quad\text{for every integer }p\ge1,
 \quad\text{and hence}\quad
 \mu\left(\bigcup_{p\ge1}\mathcal P_p\right)=0\,.
\]
\end{theorem}

By Theorem~\ref{thm:ivrii}, the periodic points of the billiard map have $\mu$-measure zero. Lemma~\ref{lem:periodic-flow} transfers this conclusion from the collision section to the billiard flow. Together, these results prove the planar case of Ivrii's conjecture. Ivrii's spectral theorem~\cite[pp.~98--99]{Ivrii1980} then yields the two-term Weyl law for both the Dirichlet and Neumann Laplacians on every such $\Omega$.

\begin{corollary}\label{cor:weyl}
For every $\Omega$ as in Theorem~\ref{thm:ivrii}, as $E\to+\infty$, we have
\begin{align}
 N_{\mathrm{D}}(E)&=\frac{|\Omega|}{4\pi}E-\frac{|\partial \Omega|}{4\pi}\sqrt E
          +o(\sqrt E),\quad
 N_{\mathrm{N}}(E)=\frac{|\Omega|}{4\pi}E+\frac{|\partial \Omega|}{4\pi}\sqrt E
          +o(\sqrt E).\label{eq:neumann-count}
\end{align}
The same asymptotic formulas hold for $N_{\mathrm{D}}^{<}(E)$ and $N_{\mathrm{N}}^{<}(E)$, respectively. In particular, for each fixed~$\Omega$, the Dirichlet and Neumann eigenvalue multiplicities satisfy
\begin{align*}
 \#\{j\ge1:\lambda_j(\Omega)=E\}
 &=N_{\mathrm{D}}(E)-N_{\mathrm{D}}^{<}(E)=o(\sqrt E)\,,\\
 \#\{j\ge1:\mu_j(\Omega)=E\}
 &=N_{\mathrm{N}}(E)-N_{\mathrm{N}}^{<}(E)=o(\sqrt E)\,,
\end{align*}
as~$E\to+\infty$.
\end{corollary}

Corollary~\ref{cor:weyl} proves Weyl's conjecture in dimension two. In particular, either spectrum determines the perimeter of~$\Omega$ through the coefficient of~$\sqrt E$ in~\eqref{eq:neumann-count}. Subtracting the Dirichlet asymptotic formula from the Neumann one and using $N_{\mathrm{N}}(E)-N_{\mathrm{N}}^{<}(E)=o_{\Omega}(\sqrt E)$, we obtain
\begin{equation}\label{eq:count-gap}
 N_{\mathrm{N}}^{<}(E)-N_{\mathrm{D}}(E)
 =\frac{|\partial\Omega|}{2\pi}\sqrt E+o_{\Omega}(\sqrt E)
 \qquad\text{as }E\to+\infty\,.
\end{equation}
Since $N_{\mathrm{D}}(E)-N_{\mathrm{D}}^{<}(E)=o_{\Omega}(\sqrt E)$ by Corollary~\ref{cor:weyl}, \eqref{eq:count-gap} remains valid with $N_{\mathrm{D}}(E)$ replaced by $N_{\mathrm{D}}^{<}(E)$. This determines the leading term of $N_{\mathrm{N}}^{<}(E)-N_{\mathrm{D}}^{<}(E)$ and sharpens the two-sided estimates of Safarov and Filonov~\cite[Theorem~2.1]{SafarovFilonov2010} for smooth bounded planar domains.

In terms of the individual eigenvalues, this comparison leads naturally to P\'olya's conjecture. Write
\[
 a_{\Omega}=\frac{|\Omega|}{4\pi},\qquad
 b_{\Omega}=\frac{|\partial\Omega|}{2\sqrt{\pi|\Omega|}}\,.
\]
In dimension two, the modern formulation of P\'olya's conjecture~\cite{Polya1961,TangWang2026} asserts that
\[
 \mu_{j+1}\le \frac{j}{a_{\Omega}}\le\lambda_j
 \qquad\text{for every }j\ge1\,.
\]
For disks, Filonov, Levitin, Polterovich and Sher~\cite[Theorem~1.2 and Corollary~1.6]{FilonovLevitinPolterovichSher2023} proved both P\'olya inequalities for every~$j\ge1$. For circular annuli, the Dirichlet inequality was proved by the same authors~\cite[Theorem~1.1]{FilonovLevitinPolterovichSher2026} and the Neumann inequality by Dai and Sun~\cite[Theorem~1.1]{DaiSun2026}. More recently, Tang and Wang established the strict Dirichlet inequality for bounded simply connected planar domains~\cite[Theorem~1.2]{TangWang2026} and the strict Neumann inequality under the additional assumption that the boundary is Lipschitz~\cite[Theorem~1.1]{TangWang2026Neumann}.
Our Corollary~\ref{cor:weyl} yields an asymptotically sharp refinement of both inequalities for sufficiently large indices. Indeed, we deduce that $(a_{\Omega}\lambda_j-j)$ and $(j-a_{\Omega}\mu_{j+1})$ are both asymptotic to~$b_{\Omega}\sqrt j$ as~$j\to\infty$.

\begin{corollary}\label{cor:polya}
Let~$\Omega$ be as in Theorem~\ref{thm:ivrii}. For every~$\varepsilon\in(0,1)$, there exists $j_0=j_0(\Omega,\varepsilon)$ such that, for all~$j\ge j_0$,
\begin{equation*}
 \lambda_j>\frac{j}{a_{\Omega}}
   +(1-\varepsilon)\frac{b_{\Omega}}{a_{\Omega}}\sqrt j\,,
 \qquad
 \mu_{j+1}<\frac{j}{a_{\Omega}}
   -(1-\varepsilon)\frac{b_{\Omega}}{a_{\Omega}}\sqrt j\,.
\end{equation*}
The constant~$b_{\Omega}/a_{\Omega}$ is optimal in both inequalities. More precisely, as~$j\to\infty$,
\begin{equation}\label{eq:ordered-spectra}
 a_{\Omega}\lambda_j=j+b_{\Omega}\sqrt j+o_{\Omega}(\sqrt j)\,,
 \qquad
 a_{\Omega}\mu_j=j-b_{\Omega}\sqrt j+o_{\Omega}(\sqrt j)\,.
\end{equation}
In particular,
\begin{equation*}
 \sqrt{\lambda_j}-\sqrt{\mu_j}
 \longrightarrow \frac{|\partial\Omega|}{|\Omega|}
 \qquad\text{as }j\to\infty\,.
\end{equation*}
\end{corollary}

For smooth bounded planar domains, the estimates of Safarov and Filonov~\cite[Theorem~1.4 and the proof of Theorem~2.1]{SafarovFilonov2010} imply that, for every fixed~$0<c<b_{\Omega}/2$,
\[
 a_{\Omega}\lambda_j-j\ge c\sqrt j\,,
 \qquad
 j-a_{\Omega}\mu_{j+1}\ge c\sqrt j
\]
for all sufficiently large~$j$. Corollary~\ref{cor:polya} sharpens these estimates by showing that both differences are asymptotic to~$b_{\Omega}\sqrt j$.

The conjectured P\'olya inequalities would imply that
$\mu_{j+1}\le\lambda_j$ for every~$j\ge1$. A direct argument using plane waves, due to Filonov~\cite{Filonov2005}, yields the strict inequality $\mu_{j+1}<\lambda_j$ in the present setting. For bounded simply connected planar Lipschitz domains, Rohleder~\cite[Theorem~1.1]{Rohleder2026} obtained the stronger inequality $\mu_{j+2}<\lambda_j$ for every~$j\ge1$.

It is natural to ask how large the index shift~$p_j$ can be while the inequality $\mu_{j+p_j}\le\lambda_j$ still holds. Freitas and Gama~\cite[Conjectures~1 and~2]{FreitasGama2025} formulated two conjectures in this direction. In dimension two, their first conjecture asserts that one can take $p_j=\lfloor2C_2\sqrt j\rfloor$ for every~$j\ge1$ and every bounded planar domain, with a universal constant~$C_2\in(0,1]$, and that the exponent~$1/2$ is optimal. Their second conjecture asserts that, for bounded convex planar domains, one can take $p_j=\lfloor2Cb_{\Omega}\sqrt j\rfloor$ for every~$j\ge1$, with a universal constant~$C\in(0,1)$. Under Ivrii's nonperiodicity condition, Freitas and Gama~\cite[Theorem~3.5]{FreitasGama2025} proved the latter inequality for all sufficiently large~$j$.

Corollary~\ref{cor:shift} below shows that, for every smooth bounded planar domain~$\Omega$, the largest nonnegative integer~$s$ such that $\mu_{j+s}<\lambda_j$ is asymptotic to~$2b_{\Omega}\sqrt j$ as~$j\to\infty$. Since $2b_{\Omega}\ge2$ by the isoperimetric inequality, both conjectured inequalities hold strictly for all sufficiently large~$j$ and every fixed~$C_2,C\in(0,1)$. For each fixed~$\Omega$, we also characterize the constants~$c\ge0$ for which $\mu_{j+\lceil c\sqrt j\rceil}<\lambda_j$ holds for every~$j\ge1$.

\begin{corollary}\label{cor:shift}
Let~$\Omega$ be as in Theorem~\ref{thm:ivrii}, and let~$r$ denote the number of connected components of~$\Omega$.
\begin{enumerate}
\item For each~$j\ge1$, define
\begin{equation*}
 s_j=N_{\mathrm{N}}^{<}(\lambda_j)-j,\qquad
 t_j=N_{\mathrm{N}}(\lambda_j)-j+1\,.
\end{equation*}
Then~$s_j\ge r$. Moreover, $s_j$ is the largest nonnegative integer~$s$ such that $\mu_{j+s}<\lambda_j$, and $t_j$ is the smallest nonnegative integer~$s$ such that $\mu_{j+s}>\lambda_j$.

\item As~$j\to\infty$,
\begin{equation*}
 s_j=2b_{\Omega}\sqrt j+o_{\Omega}(\sqrt j),\qquad
 t_j=2b_{\Omega}\sqrt j+o_{\Omega}(\sqrt j)\,.
\end{equation*}
More generally, for any sequence~$(p_j)$ of nonnegative integers such that $p_j/\sqrt j\to c$ for some~$c\in[0,\infty)$, we have
\begin{equation}\label{eq:shift-limit}
 \lim_{j\to\infty}
 \frac{a_{\Omega}(\lambda_j-\mu_{j+p_j})}{\sqrt j}=2b_{\Omega}-c\,.
\end{equation}
Consequently, for all sufficiently large~$j$,
\begin{equation*}
 \mu_{j+p_j}<\lambda_j \quad\text{if }c<2b_{\Omega}\,,
 \qquad
 \mu_{j+p_j}>\lambda_j \quad\text{if }c>2b_{\Omega}\,.
\end{equation*}
In particular, if~$\Omega$ is not a disk, then~$2b_{\Omega}>2$ and
\begin{equation*}
 \mu_{j+\lfloor2\sqrt j\rfloor+1}<\lambda_j
 \qquad\text{for all sufficiently large }j\,.
\end{equation*}
At the critical value~$c=2b_{\Omega}$, either strict inequality is possible. Indeed, both $s_j/\sqrt j$ and $t_j/\sqrt j$ converge to~$2b_{\Omega}$, yet
\begin{equation*}
 \mu_{j+s_j}<\lambda_j<\mu_{j+t_j}
 \qquad\text{for every }j\ge1\,.
\end{equation*}

\item The sequence~$(s_j/\sqrt j)_{j\ge1}$ is bounded away from zero. Moreover, for every~$c\ge0$,
\begin{equation*}
 \mu_{j+\lceil c\sqrt j\rceil}<\lambda_j
 \quad\text{for every }j\ge1
 \qquad\Longleftrightarrow\qquad
 c\le\inf_{j\ge1}\frac{s_j}{\sqrt j}\,.
\end{equation*}
\end{enumerate}
\end{corollary}

\begin{remark}
For connected domains, Filonov~\cite[pp.~2--3]{Filonov2026} studies the maximal index shift~$s$ for which $\mu_{j+s}\le\lambda_j$. For each~$j\ge1$, this maximal shift is $(N_{\mathrm{N}}(\lambda_j)-j)$, which differs from~$s_j$ by the Neumann multiplicity of~$\lambda_j$, namely
\[
 N_{\mathrm{N}}(\lambda_j)-N_{\mathrm{N}}^{<}(\lambda_j)\,.
\]
Since $\lambda_j\sim j/a_{\Omega}$ by~\eqref{eq:ordered-spectra}, Corollary~\ref{cor:weyl} implies that this multiplicity is $o(\sqrt j)$ as~$j\to\infty$. Thus the maximal index shifts for the strict and non-strict inequalities have the same leading term. In particular,
\begin{equation*}
 N_{\mathrm{N}}(\lambda_j)-j
 =2b_{\Omega}\sqrt j+o_{\Omega}(\sqrt j)
 \qquad\text{as }j\to\infty\,.
\end{equation*}
\end{remark}

\subsection{Organization of the paper}

In Section~\ref{sec:reduction}, we reduce the geometric theorem to two lemmas on reflection sequences. Section~\ref{sec:source} proves the transcendence assertion for the initial abscissa, and Section~\ref{sec:fields} proves the separation of the function fields generated by the first and last lines. Finally, Section~\ref{sec:weyl} passes to the billiard flow and proves the two-term Weyl law, the eigenvalue comparisons and the Riesz mean asymptotics.

\section{Reduction to reflections on algebraic arcs}\label{sec:reduction}

Suppose that~$\mu(\mathcal P_{k_0})>0$ for some integer~$k_0\ge1$. At any density point~$z^*\in\mathcal P_{k_0}$ the Taylor series of~$B^{k_0}-\mathrm{id}$ vanishes. An analytic return map would then fix a whole neighbourhood of~$z^*$. For a smooth return map this need not follow from the Taylor series.

For four reflections, Glutsyuk and Kudryashov~\cite[Theorem~3 and \S2.5]{GlutsyukKudryashov2012} allow the table to change. Starting from a planar table with~$C^4$ boundary and~$\mu(\mathcal P_4)>0$, they obtain a table with piecewise analytic boundary admitting an open family of quadrilateral orbits. The construction uses the second prolongation of the Pfaffian system for quadrilaterals.

Our argument for arbitrary~$k_0$ concerns a single orbit. Following~\cite[\S3.1, Definitions~29 and~31]{GlutsyukKudryashov2012}, we call the germ of~$\partial \Omega$ at a point of reflection a \emph{mirror}. We take a separate copy of the mirror at each visit to the same point.

We shall find a density point~$z^*$ and a segment of its orbit whose end lines determine each other rationally. This may be the whole circuit cut halfway along a flight. On the chosen segment each intermediate mirror has a Taylor series converging to an algebraic function. We can thus replace these mirrors by algebraic arcs without altering the formal map between the end lines.

\subsection{Lines and reflections}

The reference orbit involves only finitely many flight lines and tangents. Choose orthonormal coordinates in which none is vertical and write~$\ell=(p,h)$ for the line~$Y=pX+h$, with orientation chosen locally by continuity. At a point~$(x,f(x))$ of a mirror~$Y=f(X)$, let~$m=f'(x)$. The incident and reflected lines~$(p,h)$ and~$(p',h')$ satisfy
\begin{equation}\label{eq:reflection}
 h=f(x)-px,\qquad p'=\frac{2m+(m^2-1)p}{1-m^2+2mp},\qquad h'=f(x)-p'x\,.
\end{equation}
In~\eqref{eq:reflection} we expand each variable about its value on the reference orbit, indicated by a superscript~$*$. The denominator~$1-m^2+2mp$ has nonzero constant term because the reflected line is nonvertical. Transversality means that both~$m-p$ and~$m-p'$ have nonzero constant terms. The formal graph~$Y=f(X)$, with~$f\in\RR[[X-x^*]]$, is \emph{algebraic} if~$f$ is algebraic over~$\CC(X)$.

We express all the lines of a reflection sequence in terms of the same two initial parameters. A pair of series in these parameters forms a system of \emph{formal coordinates} if its Jacobian determinant has nonzero constant term. After translation of the centres the pair then admits a formal inverse.

For~$\ell=(p,h)$, let~$\CC(\ell)=\CC(p,h)$ be the field generated over~$\CC$ by its slope and intercept. The ambient field is the fraction field of the formal power series ring over~$\CC$ in the two centred parameters. For analytic families one can also work with meromorphic germs after complexification. Thus~$\CC(\ell)=\CC(\ell')$ precisely when the slope and intercept of either line are rational functions of those of the other.

\subsection{What the end lines determine}
Let~$Y=f_0(X)$ be the initial mirror and let~$s_0$ be the abscissa of its transverse intersection with the initial line~$Y=pX+h$. The incidence relation in~\eqref{eq:reflection}, with~$f=f_0$ and~$x=s_0$, gives~$h=f_0(s_0)-ps_0$. Holding the intersection point fixed while changing the slope from~$p$ to~$p+t$ therefore changes the intercept from~$h$ to~$h-ts_0$. Thus the lines through this point form an affine line of direction~$(1,-s_0)$ in the~$(p,h)$ plane.

In the nonalgebraic case, we choose a segment whose final point depends only on its initial point. As the first line varies through the fixed initial point, the last line therefore passes through a fixed final point. It follows that the positive-order derivatives of the last line coordinates along this variation are collinear. The determinants expressing this collinearity are homogeneous polynomials in the direction, with coefficients in the field~$T$ defined below. If~$s_0$ is transcendental over~$T$, their vanishing at~$(1,-s_0)$ forces them to vanish in every direction. The following lemma supplies this transcendence.

\begin{lemma}\label{lem:source}
Suppose that~$(p,h)$ are formal coordinates and that the line~$Y=pX+h$ meets a nonalgebraic real formal graph~$Y=f_0(X)$ transversely at~$(s_0,f_0(s_0))$. Starting with this line, take a finite, possibly empty, sequence of transverse reflections on real formal graphs as in~\eqref{eq:reflection}.

List the subsequent reflection points on nonalgebraic graphs in order as~$(s_i,f_i(s_i))$, $1\le i\le n$. Assume that~$(s_i,s_j)$ are formal coordinates for every~$0\le i<j\le n$. Let~$T$ be the subfield of~$\operatorname{Frac}\CC[[p-p^*,h-h^*]]$ generated over~$\CC$ by~$p,h$, the coordinates of all subsequent lines and reflection points, and the Laurent series fields
\begin{equation*}
 L_i=\CC((s_i-s_i^*)),\qquad 1\le i\le n\,.
\end{equation*}
Then~$s_0$ is transcendental over~$T$.
\end{lemma}

The generators of~$T$ include the initial line but omit the initial point and its Laurent series field. Section~\ref{sec:source} proves Lemma~\ref{lem:source}.

For the full circuit, the formal return identity implies that the first and last lines generate the same field. If some mirror has a nonalgebraic Taylor series, we shall use Lemma~\ref{lem:source} to establish~\eqref{eq:segment-line-fields} for a segment whose intermediate mirrors all have algebraic Taylor series.

Weinreich~\cite[pp.~1--2 and proof of Theorem~7.14]{Weinreich2025} studies periodicity for generic algebraic curves by specializing to the Fermat hyperbola. He allows all choices of the next intersection with a single curve. Here we fix a branch at each reflection and allow the curve to vary. Under the hypotheses below, each end line determines the other algebraically (Lemma~\ref{lem:intersections}), but the dependence cannot be rational in both directions.

\begin{lemma}\label{lem:algebraic}
Let~$\Gamma_1,\ldots,\Gamma_n$, $n\ge1$, be real analytic algebraic arcs in~$\RR^2$, none contained in a straight line. Several arcs may lie on the same irreducible algebraic curve. Let~$\ell$ vary in a nonempty open set of oriented lines. Assume that, for a fixed choice of local branches of intersection, each~$\ell$ undergoes successive transverse reflections on~$\Gamma_1,\ldots,\Gamma_n$ in this order.

For each such~$\ell$, denote by~$P_i\in\Gamma_i$ the $i$th reflection point and by~$v_i$ the outgoing unit vector there, $1\le i\le n$. Assume that~$P_{i+1}-P_i=t_i(\ell)v_i$ for some~$t_i(\ell)>0$ whenever~$1\le i<n$. If~$\ell'$ is the line through~$P_n$ in the direction~$v_n$, then~$\CC(\ell)\ne\CC(\ell')$.
\end{lemma}

In Section~\ref{sec:fields} we will prove Lemma~\ref{lem:algebraic} by comparing rational functions of the end lines up to multiplication by squares. Unfolding a straight mirror leaves both fields unchanged and joins two flights of positive length into one. If any nonlinear arc remains, the lemma contradicts~\eqref{eq:segment-line-fields}.

\subsection{From a density point to a segment}

\begin{proof}[Proof of Theorem~\ref{thm:ivrii} assuming Lemmas~\ref{lem:source} and~\ref{lem:algebraic}]
Assume that~$\mu(\mathcal P_{k_0})>0$ for some integer~$k_0\ge1$. A straight flight of positive length cannot end where it began, so~$k_0\ge2$. When some mirror series is nonalgebraic, we shall use Lemma~\ref{lem:source} twice. The first application leads to~\eqref{eq:segment-line-fields}. The second shows that any nonalgebraic intermediate mirror would contradict this equality.

\emph{Step 1. Local coordinates at a reflection.}
Project~$(1,p)$ orthogonally onto the span of~$(1,m)$. Subtracting the original vector from twice this projection gives the reflected vector
\begin{equation*}
 \frac{2(1+mp)}{1+m^2}(1,m)-(1,p)
 =\frac{1}{1+m^2}\bigl(1-m^2+2mp,\,2m+(m^2-1)p\bigr)\,.
\end{equation*}
Its slope is~$p'$ in~\eqref{eq:reflection}. For fixed~$x$, reflection induces a smooth involution on slopes. Either incidence equation in~\eqref{eq:reflection} determines~$x$ locally by the implicit function theorem, since the respective derivatives in~$x$ are~$m-p\ne0$ and~$m-p'\ne0$. We may thus use any of the pairs~$(p,h)$, $(x,p)$, $(x,p')$ and~$(p',h')$ as local coordinates on~$\Sigma_{\Omega}$.

The intersection at the end of a flight remains the first collision for nearby initial states. Indeed, near each endpoint transversality ensures a unique intersection with the boundary graph. The ray still enters~$\Omega$ at the first endpoint and leaves it at the second. Between these two neighbourhoods the reference flight stays a positive distance from~$\partial \Omega$, so a small perturbation introduces no earlier collision.

The line leaving one collision is the line entering the next. In the outgoing line chart at the initial state and the incoming line chart at its image, $B$ is therefore represented by the identity. Iteration shows that for every integer~$r\ge1$, $\operatorname{Dom}(B^r)$ is open in~$\Sigma_{\Omega}$ and~$B^r$ is a smooth local diffeomorphism there. Its fixed point set~$\mathcal P_r$ is relatively closed in~$\operatorname{Dom}(B^r)$.

\emph{Step 2. Choosing the density point.}
Rychlik~\cite[\S3]{Rychlik1989} uses a cone argument at a density point in his proof for three reflections on a smooth strictly convex planar table. Glutsyuk and Kudryashov~\cite[proof of Lemma~17]{GlutsyukKudryashov2012} use density points to derive differential relations among the vertices of periodic polygons. Here the choice of point must also take account of the Jacobian determinants of pairs of abscissae.

For each state in~$\mathcal P_{k_0}$, follow the orbit twice and number the visits from~$0$. This allows us to start at any of the first~$k_0$ visits and still follow a full period. By Step~1 all~$2k_0$ flights persist in a neighbourhood of the initial state. We use the same boundary chart at visits~$i$ and~$i+k_0$, $0\le i<k_0$, since the two points coincide on the periodic orbit. As~$\Sigma_{\Omega}$ is second countable, countably many such neighbourhoods cover~$\mathcal P_{k_0}$. Choose one, say~$U$, with~$\mu(U\cap\mathcal P_{k_0})>0$.

Identify~$U$ with its image in local arclength and angle coordinates~$z$. For~$0\le i<2k_0$, write~$x_i\colon U\to\RR$ for the abscissa at visit~$i$. The abscissa is a local coordinate at that visit, and~$B^i$ is a local diffeomorphism, so~$\mathrm{d}x_i$ is nowhere zero on~$U$.

In these coordinates~$\mathrm{d}\mu=\cos\varphi\,\mathrm{d}z$ with~$|\varphi|<\pi/2$, so~$U\cap\mathcal P_{k_0}$ has positive Lebesgue measure. We apply the Lebesgue density theorem to this set and to the zero sets
\begin{equation*}
 \{z\in U:\det D_z(x_i,x_j)=0\},\qquad 0\le i<j<2k_0\,.
\end{equation*}
Almost every point of each set is a density point. Since there are only finitely many pairs~$(i,j)$, we can choose~$z^*\in U\cap\mathcal P_{k_0}$ outside the union of the exceptional null sets. At~$z^*$ the return set and every one of the displayed sets containing~$z^*$ have density one.

A smooth function~$g\colon V\to\RR$ on a neighbourhood~$V$ of~$z^*$ has zero Taylor series there if its zero set has density one at~$z^*$. Indeed, suppose the first nonzero homogeneous term is~$H_d$, of degree~$d$. There exist~$c>0$ and a nonempty open arc~$A\subseteq S^1$ on which~$|H_d|\ge2c$. Taylor's formula, with remainder uniform in direction, gives~$\varepsilon>0$ such that
\begin{equation*}
 |g(z^*+r\omega)|\ge cr^d
 \qquad\text{for all }\omega\in A\text{ and }0<r<\varepsilon\,.
\end{equation*}
The zero set of~$g$ would thus miss a sector occupying a fixed positive fraction of every disc of radius less than~$\varepsilon$ centred at~$z^*$, contrary to density one.

Since~$B^{k_0}$ fixes~$z^*$, we may use the same chart at the start and end of the circuit. Each component of~$B^{k_0}-\mathrm{id}$ vanishes on~$U\cap\mathcal P_{k_0}$ near~$z^*$ and hence has zero Taylor series at~$z^*$. It follows that~$x_{i+k_0}=x_i$ as formal series at~$z^*$ for~$0\le i<k_0$, since locally~$x_{i+k_0}=x_i\circ B^{k_0}$.

Finally, fix~$0\le i<j<2k_0$. If~$\det D_z(x_i,x_j)$ vanishes at~$z^*$, its zero set has density one there, so the determinant has zero Taylor series at~$z^*$. Otherwise~$(x_i,x_j)$ are formal coordinates at~$z^*$. We take the trajectory through~$z^*$ as our reference trajectory.

\emph{Step 3. Analytic representatives of algebraic mirrors.}
Let~$f\in\RR[[x-x^*]]$ be the Taylor series of a boundary graph at~$x^*$ and suppose that~$f$ is algebraic over~$\CC(x)$. Since~$f$ has real coefficients, a nonzero polynomial in~$\CC[X,Y]$ vanishing at~$(x,f(x))$ has a nonzero real or imaginary part that also vanishes there. Thus~$f$ is algebraic over~$\RR(x)$. Clearing denominators in its minimal polynomial over~$\RR(x)$ yields~$F\in\RR[X,Y]$ with~$F(x,f(x))=0$. By separability, $F_Y(x,f(x))$ is a nonzero formal series, although~$F_Y(x^*,f(x^*))$ may vanish.

To reduce to a simple root, Adamczewski and Bell~\cite[\S3.1, p.~971]{AdamczewskiBell2013} truncate the series at the order of vanishing of a resultant. Here we use the order of~$F_Y$ along the given branch. Write~$t=x-x^*$ and let~$ct^\nu$ be the first nonzero term of~$F_Y(x,f(x))$. Let~$P$ be the Taylor polynomial of~$f$ through degree~$\nu$ and write~$f(x)=P(x)+t^{\nu+1}\widehat w(t)$ with~$\widehat w\in\RR[[t]]$.

Expand~$F(x,P(x)+t^{\nu+1}w)$ in its second variable about~$f(x)$. The constant term~$F(x,f(x))$ vanishes. The increment is~$t^{\nu+1}(w-\widehat w(t))$, so modulo~$t^{2\nu+2}$ the expansion reduces to its linear term. We obtain
\begin{align*}
 F(x,P(x)+t^{\nu+1}w)
 &\equiv t^{\nu+1}F_Y(x,f(x))\bigl(w-\widehat w(t)\bigr)\\
 &\equiv ct^{2\nu+1}\bigl(w-\widehat w(0)\bigr)\pmod{t^{2\nu+2}}\,.
\end{align*}
Dividing out~$t^{2\nu+1}$, we see that
\begin{equation*}
 G(t,w)=\frac{F(x^*+t,P(x^*+t)+t^{\nu+1}w)}{t^{2\nu+1}}
\end{equation*}
is a polynomial with~$G(0,w)=c(w-\widehat w(0))$. The root~$\widehat w(0)$ is simple since~$c\ne0$. The analytic implicit function theorem therefore furnishes a real analytic germ~$w\colon(\RR,0)\to(\RR,\widehat w(0))$ satisfying~$G(t,w(t))=0$. Its Taylor series must be~$\widehat w$, the unique formal solution with that constant term. Thus~$f$ converges and defines a real analytic algebraic germ, or \emph{Nash germ}.

Consider a transverse reflection on this graph. The incoming line coordinates~$p,h$ are algebraically independent by Step~1. The leading coefficient of~$F(X,pX+h)$ in~$h$ is that of~$F(X,Y)$ in~$Y$, so~$F(X,pX+h)$ is nonzero in~$\CC(p,h)[X]$. Its root~$x$ is therefore algebraic over~$\CC(p,h)$. As~$x$ is a local coordinate, the series~$F_Y(x,f(x))$ remains nonzero in the fraction field even if its constant term vanishes. Differentiating~$F(x,f(x))=0$ and substituting~$f(x)=px+h$, we find
\begin{equation*}
 f'(x)=-\frac{F_X(x,px+h)}{F_Y(x,px+h)}\in\CC(p,h,x)\,.
\end{equation*}
It follows from~\eqref{eq:reflection} that~$p',h'\in\CC(p,h,x)$. We can equally well start from the reflected line, since reflection at a fixed point is an involution. Hence~$\CC(p,h,x)=\CC(p',h',x)$, and this field is finite over both~$\CC(p,h)$ and~$\CC(p',h')$.

\emph{Step 4. Where to cut the orbit.}
For a segment with first line~$X=(p_0,h_0)$ and last line~$(u,k)$, let~$\Psi\colon(\RR^2,X^*)\to(\RR^2,(u^*,k^*))$ be the composition of the intermediate reflections. Thus~$\Psi(X)=(u,k)$ as formal series, and~$D\Psi_{X^*}$ is invertible by Step~1.

If all the mirror series are algebraic, we simply cut the circuit at the midpoint of the flight leaving visit~$0$. In this case~$\Psi$ is the Taylor series of~$B^{k_0}$ written in outgoing line coordinates. By Step~2, $\Psi(X)=X$, which proves~\eqref{eq:segment-line-fields}. We may pass directly to Step~8.

Otherwise, take a visit~$0\le r<k_0$ at which the mirror series is nonalgebraic. The mirror at visit~$r+k_0$ has the same series and, by Step~2, $x_{r+k_0}=x_r$ to all orders. Hence~$\det D_z(x_r,x_{r+k_0})$ has zero Taylor series at~$z^*$.

We can therefore choose~$0\le i<j<2k_0$ so that the mirror series at both visits are nonalgebraic and~$\det D_z(x_i,x_j)$ vanishes to all orders at~$z^*$. Minimize~$j-i$ among such pairs. The pair~$(r,r+k_0)$ shows that~$j-i\le k_0$.

In fact~$j-i\ge2$. Two consecutive points are distinct because the flight length is positive, and their abscissae determine the joining line smoothly. Conversely, transverse intersection with the two boundary graphs recovers the abscissae smoothly from that line. By Step~1, consecutive abscissae are therefore local coordinates.

Cut the orbit at visits~$i$ and~$j$. The line~$X$ leaves~$(s,f(s))$, where~$s=x_i$, and~$\Psi(X)$ is the line arriving at visit~$j$. To vary the initial slope while fixing the first endpoint, use the coordinates~$(s,p_0)$ of Step~1. The chain rule gives, as a formal identity,
\begin{equation*}
 0=\det D_z(x_i,x_j)=\det D_z(s,p_0)\,\partial_{p_0}x_j\,.
\end{equation*}
The factor~$\det D_z(s,p_0)$ is a unit. Thus~$\partial_{p_0}x_j=0$, and in characteristic zero this means that the expansion of~$x_j$ contains no positive powers of~$p_0-p_0^*$. The ordinate at visit~$j$ is a formal series in~$x_j-x_j^*$, so it too depends only on~$s$. Denote the second endpoint by~$Q(s)=(Q_1(s),Q_2(s))\in\RR[[s-s^*]]^2$, with~$Q_1(s)=x_j$. The two incidence relations read
\begin{equation}\label{eq:endpoints}
 h_0=f(s)-p_0s,\qquad k=Q_2(s)-uQ_1(s)\,.
\end{equation}

Now take any two visits~$i\le r_1<r_2<j$ to nonalgebraic mirrors. Since~$r_2-r_1<j-i$, our choice of~$i,j$ implies that~$\det D_z(x_{r_1},x_{r_2})$ cannot vanish to all orders at~$z^*$. By Step~2 it must be nonzero at~$z^*$ itself. Thus~$(x_{r_1},x_{r_2})$ are formal coordinates.

\emph{Step 5. Varying the initial line.}
Apply Lemma~\ref{lem:source} to the sequence starting at~$(s,f(s))$ with the line~$X$ and ending just before the reflection at visit~$j$. The generators of~$T$ include~$u,k$ and omit the coordinates of~$Q(s)$. All intersections are transverse, the initial series~$f$ is nonalgebraic, and Step~4 verifies the pairwise Jacobian condition. It follows that~$s$ is transcendental over~$T$.

We shall use derivatives of~$u$ and~$k$ of arbitrary order. To see that they all lie in~$T$, fix~$\partial\in\{\partial_{p_0},\partial_{h_0}\}$. It preserves~$\CC(p_0,h_0)$. Suppose inductively that it preserves the field~$K$ obtained on reaching the line~$(a,b)$, and let~$(x,g(x))$ be the next reflection point.

At an algebraic mirror we need only adjoin~$x$ to~$K$, by Step~3. Let~$P$ be the minimal polynomial of~$x$ over~$K$ and let~$\partial P$ denote the polynomial obtained by differentiating its coefficients. Since~$P'(x)\ne0$ by separability, differentiation of~$P(x)=0$ yields~$\partial x=-(\partial P)(x)/P'(x)\in K(x)$.

If~$g$ is nonalgebraic, we adjoin~$\CC((x-x^*))$ to~$K$. Differentiating~$b=g(x)-ax$ and using the chain rule, we obtain
\begin{equation}\label{eq:point-derivative}
 \partial x=\frac{x\,\partial a+\partial b}{g'(x)-a},\qquad
 \partial q(x)=q'(x)\,\partial x
 \quad\text{for }q\in\CC((x-x^*))\,.
\end{equation}
Since~$g'(x)-a$ is a unit by transversality and~$q'\in\CC((x-x^*))$, both derivatives in~\eqref{eq:point-derivative} lie in the enlarged field. This field also contains the outgoing line coordinates by~\eqref{eq:reflection}. Thus~$\partial$ preserves~$T$ by induction. In particular, all partial derivatives of~$u$ and~$k$ belong to~$T$.

The lines through a fixed point form a \emph{pencil}. Let~$V_0=(1,-s(X))$ and vary the initial line along~$X+tV_0$, with~$V_0$ independent of~$t$. By the first identity in~\eqref{eq:endpoints}, $(p_0+t)s+h_0-ts=f(s)$. Since~$f'(s)-p_0$ is a unit, the formal intersection is unique, so~$s(X+tV_0)=s(X)$. The final lines therefore lie in the pencil through~$Q(s)$. By the second identity in~\eqref{eq:endpoints},
\begin{equation*}
 \Psi(X+tV_0)-\Psi(X)
 =\bigl(u(X+tV_0)-u(X)\bigr)\bigl(1,-Q_1(s)\bigr)\,.
\end{equation*}
For each integer~$r\ge1$, the coefficient of~$t^r$ on the left is~$D^r\Psi_X[V_0,\ldots,V_0]/r!$. These coefficients, including~$D\Psi_X V_0$ for~$r=1$, are all multiples of~$(1,-Q_1(s))$. Hence, for~$V=V_0$,
\begin{equation}\label{eq:all-directions}
 \det\bigl(D\Psi_X V,D^r\Psi_X[V,\ldots,V]\bigr)=0\,.
\end{equation}

For fixed~$r$, the left-hand side of~\eqref{eq:all-directions} is a homogeneous polynomial in~$V=(V_1,V_2)$ of degree~$r+1$ with coefficients in~$T$. Substituting~$V=(1,-\xi)$ yields a polynomial in~$T[\xi]$ that vanishes at~$\xi=s$. Since~$s$ is transcendental over~$T$, this polynomial is identically zero. For~$0\le m\le r+1$, the coefficient of~$\xi^m$ is~$(-1)^m$ times the coefficient of~$V_1^{r+1-m}V_2^m$ in the determinant. This proves~\eqref{eq:all-directions} for arbitrary~$V$ and every integer~$r\ge1$.

\emph{Step 6. Rational dependence of the end lines.}
The freedom to choose~$V$ in~\eqref{eq:all-directions} allows us to compare the images of two independent points. We first normalize the derivative at~$X^*$. Since~$D\Psi_{X^*}$ is invertible by Step~4, we may define~$\Phi\colon(\RR^2,0)\to(\RR^2,0)$ by
\begin{equation*}
 \Phi(W)=(D\Psi_{X^*})^{-1}\bigl(\Psi(X^*+W)-\Psi(X^*)\bigr)\,.
\end{equation*}
Then~$\Phi(0)=0$ and~$D\Phi_0=I$. The determinant in~\eqref{eq:all-directions} changes by the factor~$(\det D\Psi_{X^*})^{-1}$, so the identity holds for~$\Phi$ as well.

Let~$W,Y$ be independent pairs of formal variables centred at zero. In~\eqref{eq:all-directions} for~$\Phi$, take~$W$ as base point and~$Y-W$ as direction. The first column is independent of~$r$. Summing the second columns with weights~$1/r!$ over~$r\ge1$ gives~$\Phi(Y)-\Phi(W)$ by Taylor's formula. Only finitely many terms contribute to each total degree since~$D^r\Phi_W[Y-W,\ldots,Y-W]$ has order at least~$r$ in~$(W,Y)$. We obtain
\begin{equation}\label{eq:normalized-line-identity}
 \det\bigl(D\Phi_W(Y-W),\Phi(Y)-\Phi(W)\bigr)=0\,.
\end{equation}

To relate~$Y$ to~$Z=\Phi(Y)$, hold~$Y$ fixed and differentiate~\eqref{eq:normalized-line-identity} with respect to~$W$ at~$W=0$. Write~$H=D^2\Phi_0$. At~$W=0$ the two columns are~$Y$ and~$Z$, and their derivatives in the direction~$e_r$ are~$H[e_r,Y]-e_r$ and~$-e_r$, respectively. Hence
\begin{equation*}
 \det(e_r-H[e_r,Y],Z)=\det(e_r,Y),\qquad r=1,2\,.
\end{equation*}
The term~$\det(H[e_r,Y],Z)$ is bilinear in~$Y,Z$. Thus we have a linear system for either pair with polynomial coefficients in the other. At the origin both coefficient matrices reduce to~$\left(\begin{smallmatrix}0&1\\-1&0\end{smallmatrix}\right)$. Cramer's rule gives~$\CC(Y_1,Y_2)=\CC(Z_1,Z_2)$, or, in the original coordinates,
\begin{equation}\label{eq:segment-line-fields}
 \CC(p_0,h_0)=\CC(u,k)\,.
\end{equation}

\emph{Step 7. Algebraicity of the intermediate mirrors.}
Suppose, to the contrary, that one of the intermediate mirror series is nonalgebraic. Let~$r$ be the first such visit between~$i$ and~$j$. Write~$(x,g(x))$ for the reflection point, with~$x=x_r$, and denote the incoming and outgoing lines by~$(a,b)$ and~$(a',b')$, respectively.

Start at~$(x,g(x))$ with the outgoing line~$(a',b')$ and retain only the reflections at visits~$r+1,\ldots,j-1$. Let~$T'$ be the field of this shorter sequence, as defined in Lemma~\ref{lem:source}. By Step~1, the change of coordinates from~$(p_0,h_0)$ to~$(a',b')$ is formally invertible, so we may regard~$T'$ as a subfield of~$\operatorname{Frac}\CC[[p_0-p_0^*,h_0-h_0^*]]$. All intersections are transverse, and Step~4 verifies the pairwise Jacobian condition. Lemma~\ref{lem:source} therefore implies that~$x$ is transcendental over~$T'$.

The field~$T'$ contains~$u,k$, since~$(u,k)$ is also the last line of the shorter sequence. For~$r=j-1$ there are no further reflections and~$(u,k)=(a',b')$. By~\eqref{eq:segment-line-fields} we also have~$p_0,h_0\in T'$. Now~$(a,b)$ either coincides with~$(p_0,h_0)$, if~$r=i+1$, or is obtained from it by reflections on mirrors with algebraic Taylor series. Step~3 therefore implies that~$a,b$ are algebraic over~$T'$.

To recover~$x$ we need the two slopes at visit~$r$ to be distinct as formal series. By~\eqref{eq:reflection},
\begin{equation*}
 a'-a=\frac{2(g'(x)-a)(1+ag'(x))}{1-g'(x)^2+2ag'(x)}\,.
\end{equation*}
The denominator and~$g'(x)-a$ are units by the choice of axes and transversality, respectively. Only at normal incidence can~$1+ag'(x)$ have zero constant term. Then~$a^*g'(x^*)=-1$, so~$g'(x^*)\ne0$. In the formal coordinates~$(x,a)$ of Step~1, differentiation at fixed~$x$ gives~$\partial_a(1+ag'(x))=g'(x)$, so the factor cannot vanish identically.

We can therefore divide by~$a-a'$ in the fraction field. From~$ax+b=a'x+b'$ and~$a',b'\in T'$ we obtain~$x=(b'-b)/(a-a')\in T'(a,b)$. This is impossible since~$T'(a,b)$ is finite over~$T'$ and~$x$ is transcendental over~$T'$.

\emph{Step 8. Replacing the mirrors and unfolding the path.}
For either choice of segment in Step~4, we have proved~\eqref{eq:segment-line-fields} and shown that all intermediate mirror series are algebraic. Replace only the intermediate mirrors by the analytic arcs of Step~3. This preserves the reference points of reflection and their tangents. By transversality the analytic implicit function theorem applies at each intersection. The resulting map on lines has Taylor series~$\Psi$ by uniqueness of the formal solutions.

After complexification, Taylor expansion at~$X^*$ embeds the ring of holomorphic germs into the formal power series ring. Passing to fraction fields shows that~\eqref{eq:segment-line-fields} holds for the meromorphic germs of the line coordinates. For the full circuit, $\Psi(X)=X$ by Step~4, so the analytic return fixes all lines near~$X^*$.

For a flight from~$A$ to~$C$ with outgoing unit vector~$v$ at~$A$, the signed length~$(C-A)\cdot v$ is continuous in~$X$ and positive at~$X^*$. As there are only finitely many reflections, all the flight lengths remain positive and all the intersections transverse in a common neighbourhood of~$X^*$.

We use a construction that Glutsyuk and Kudryashov~\cite[p.~307, proof of Lemma~43, Case~I]{GlutsyukKudryashov2012} attribute to V.~Kleptsyn. In the quadrilateral case, two successive reflections of one vertex across adjacent straight mirrors turn three sides into a single segment. We proceed along the path, reflecting the rest of it and all later mirrors across each straight mirror in turn. The adjacent flights then point in the same direction and their lengths add.

Each unfolding leaves the initial line unchanged and acts on the final line by an isometry independent of~$X$. We may rotate the axes so that no reference line is vertical. The isometry acts projectively on the homogeneous line coordinates~$[p:-1:h]$ and hence rationally in both directions on slopes and intercepts. Thus the end lines still generate the same field.

If any nonlinear arcs remain, they are real analytic and algebraic. The chosen intersections are still transverse, and the new flight lengths are sums of positive lengths. Lemma~\ref{lem:algebraic} then contradicts~\eqref{eq:segment-line-fields}.

It remains to treat the case of straight mirrors only. Let~$P$ be the initial point of the reference segment and~$Q'$ the image of its terminal point under unfolding. We vary the slope~$p_0$ of the initial line through~$P$.

For the segment between two nonalgebraic mirrors, $P=(s^*,f(s^*))$. With~$h_0=f(s^*)-p_0s^*$, the first identity in~\eqref{eq:endpoints} has the unique formal solution~$s=s^*$. The second identity then shows that the final line passes through~$Q(s^*)$ before unfolding. For the circuit cut at the midpoint~$P$ of a flight, the identity return ensures that the final line passes through~$P$ itself.

In either case the isometry applied to the final line is independent of~$p_0$. After unfolding, the initial and final lines coincide, so the line through~$P$ of slope~$p_0$ also passes through the fixed point~$Q'$. Hence
\begin{equation*}
 Q'_2-P_2=p_0(Q'_1-P_1)
 \qquad\text{in }\RR[[p_0-p_0^*]]\,.
\end{equation*}
Comparing first the linear terms and then the constant terms, we obtain~$Q'_1=P_1$ and~$Q'_2=P_2$. But the unfolded reference path runs in a single direction from~$P$ to~$Q'$, so~$|Q'-P|$ equals the strictly positive length of the reference segment. This contradiction proves that~$\mu(\mathcal P_{k_0})=0$ for every integer~$k_0\ge1$. By countable subadditivity, $\mu(\bigcup_{k_0\ge1}\mathcal P_{k_0})=0$.
\end{proof}

\section{Transcendence of the initial abscissa}\label{sec:source}

The identity~$f_0(s_0)=ps_0+h$ places both coordinates of the initial point in~$T(s_0)$. The difficulty in Lemma~\ref{lem:source} is that~$T$ contains entire fields of Laurent series at the later nonalgebraic reflections. We shall isolate the information about the initial point that a single polynomial relation over~$T$ could encode. For at most one subsequent nonalgebraic reflection, a direct count of independent coordinates suffices. With two or more, we use induction at both ends of the sequence.

Omitting the last nonalgebraic reflection will allow us to put the initial data in a finitely generated differential field. We call a point of an algebraic model of this field an \emph{initial state}. Its first two coordinates specify the position. Omitting the first nonalgebraic reflection will allow us to vary the state while keeping the line leaving that reflection fixed.

Two distinct positions determine a line. By moving two states on the same line we can therefore detect changes in both its slope and its intercept. If one state has~$q+1$ independent coordinates, the construction will use~$d+2$ parameters with~$d\le q$. Differentiation will force the two output states to have~$2(q+1)$ independent coordinates over the field of the input states. The resulting inequalities~$2(q+1)\le d+2\le q+2$ are incompatible with~$q\ge1$.

\subsection{Constants and linear disjointness}

A segment consists of one or more consecutive lines and the reflections between them. Its \emph{segment field} is generated over~$\CC$ by the coordinates of these lines and reflection points and by~$L_i$ for each nonalgebraic reflection~$i$ in the segment. In particular, a point at an end of the segment contributes no generators unless its reflection is included.

Two subfields~$K,L$ of a common field are \emph{linearly disjoint} over a subfield~$k\subseteq K\cap L$ if every finite family in~$L$ that is linearly independent over~$k$ remains linearly independent over~$K$.

\begin{lemma}\label{lem:segment-constants}
Let~$R$ be a segment field in the setting of Lemma~\ref{lem:source}, and let~$(a,b)$ be the coordinates of any line of the segment. Then~$\partial_a,\partial_b$ preserve~$R$ and have common constant field~$\CC$. Suppose the line meets a formal graph transversely at~$(x,f(x))$ with~$x$ transcendental over~$R$. Then
\begin{equation}\label{eq:constants}
 R(x)^{\partial_a-x\partial_b}=\CC(x,b+ax)=\CC(x,f(x))\,.
\end{equation}
Moreover,~$R(x)$ and~$L=\CC((x-x^*))$ are linearly disjoint over~$\CC(x,f(x))$.
\end{lemma}

\begin{proof}
\emph{Step 1. Differentiate along the segment.} By transversality and the involution on slopes in~\eqref{eq:reflection},~$(a,b)$ are formal coordinates. Both~$\partial_a$ and~$\partial_b$ preserve the segment field. Indeed, starting from~$\CC(a,b)$, we can follow the reflections in either direction. At an algebraic reflection, substituting the line equation into a defining polynomial gives a nonzero polynomial in the abscissa, since the two line coordinates are algebraically independent. The tangent slope is algebraic as well, by differentiating the separable minimal polynomial of the graph function. Thus the point and the reflected line give a finite separable extension, to which both derivations extend uniquely. At a nonalgebraic reflection~$i$, the two identities in~\eqref{eq:point-derivative} show that both derivations preserve the field obtained by adjoining~$L_i$, and~\eqref{eq:reflection} expresses the next line rationally over this field.

For any pair of centred formal coordinates~$t_1,t_2$, the ambient field~$\operatorname{Frac}\CC[[t_1,t_2]]$ embeds in~$\CC((t_1))((t_2))$. Comparing coefficients of powers of~$t_2$ shows that the kernels of~$\partial_{t_1}$ and~$\partial_{t_2}$ in the ambient field are~$\CC((t_2))$ and~$\CC((t_1))$, respectively. In particular, the common constants of~$\partial_a$ and~$\partial_b$ in the segment field are precisely~$\CC$.

The definition of linear disjointness is symmetric. Indeed, expanding the coefficients of a relation in a basis of their finite-dimensional~$k$-span converts a failure of independence in either direction into one in the other. In particular, for any centred formal coordinates~$t_1,t_2$, the fields~$\CC((t_1))$ and~$\CC((t_2))$ are linearly disjoint over~$\CC$. Indeed, in a relation~$\sum_j c_j(t_2)g_j(t_1)=0$ with some nonzero coefficient, the lowest power of~$t_2$ among the coefficients gives a nontrivial~$\CC$-linear relation among the~$g_j$.

\emph{Step 2. Fix the intersection point.} By~\eqref{eq:point-derivative}, the derivation~$\partial_a-x\partial_b$ annihilates~$x$ and every element of~$L$. Since~$x$ is transcendental over~$R$, we may replace it by an indeterminate~$z$. Let~$V=\partial_a-z\partial_b$ with~$Vz=0$. Write~$F=\ker_R\partial_b$. The derivatives commute, so~$\partial_a$ preserves~$F$. Expanding an invariant rational function at infinity as~$\sum_{j\ge j_0} r_jz^{-j}$ and equating coefficients gives~$\partial_b r_{j_0}=0$ and~$\partial_b r_{j+1}=\partial_a r_j$ for~$j\ge j_0$. If~$r_j\in F[b]$ then~$\partial_a r_j\in F[b]$, since~$\partial_a b=0$. Since~$\partial_b b=1$, a polynomial~$\sum_i c_i b^i$ over~$F$ has primitive~$\sum_i c_i b^{i+1}/(i+1)$ in~$F[b]$. Subtracting this primitive of~$\partial_a r_j$ from~$r_{j+1}$ leaves an element of~$F$. Induction therefore places every~$r_j$ in~$F[b]$.

The rational function itself belongs to~$F(b)(z)$. To see this, write it as~$P/Q$ with~$P,Q\in R[z]$. Choose a basis of the~$F(b)$-span of their finitely many coefficients and expand~$P,Q$ in that basis. In~$P=Q\sum_j r_j z^{-j}$ each Laurent coefficient can be compared component by component, since~$r_j\in F(b)$. Any component with nonzero denominator therefore represents the same function over~$F(b)$.

The element~$b$ is transcendental over~$F$, since~$\partial_b$ kills every element algebraic over~$F$ but~$\partial_b b=1$. In~$F(b)(z)=F(b+az,z)$ the derivation~$V$ acts on the coefficients alone, since~$a\in F$ and~$V(b+az)=Vz=0$. Write a reduced fraction in~$b+az,z$ with one denominator coefficient normalized to one. For this fraction~$P/Q$, the identity~$QVP=PVQ$ implies~$Q\mid VQ$. Since~$V$ does not increase total degree and the normalized coefficient has derivative zero,~$VQ=0$. The numerator then has derivative zero as well. All coefficients therefore belong to~$\ker_F\partial_a=\CC$. Conversely, both~$z$ and~$b+az$ are invariant, which proves~\eqref{eq:constants}.

\emph{Step 3. Apply the constant field criterion.} Suppose a family of derivations on a common extension preserves~$K$ and annihilates~$L$, and the common constants in~$K$ form a subfield~$k$ of~$L$. Then~$K,L$ are linearly disjoint over~$k$. Indeed, in a shortest dependence over~$K$ among~$k$-independent elements of~$L$, normalize one coefficient to one. Differentiation by any of the derivations eliminates the normalized term. By minimality each coefficient must therefore lie in~$k$, contradicting the original independence.

Apply this criterion with~$K=R(x)$ and the single derivation~$\partial_a-x\partial_b$. By~\eqref{eq:constants} its constants in~$K$ are exactly~$\CC(x,f(x))\subseteq L$, as required.
\end{proof}

\subsection{A differential field at the initial point}\label{sec:initial-field}

Use the notation of Lemma~\ref{lem:source}. Write~$L_0=\CC((s_0-s_0^*))$, let~$\delta_i$ denote ordinary differentiation in~$s_i$ on~$L_i$, and denote composita by juxtaposition. For~$n\ge2$ we use two overlapping segments, numbering only the nonalgebraic reflections.
\begin{itemize}
\item Let~$R$ be the field from the initial line up to the line~$(a_n,b_n)$ entering visit~$n$, excluding that reflection.
\item Let~$Z$ be the field from the line~$(u,k)$ leaving visit~$1$ to the end, excluding reflection~$1$.
\end{itemize}

The first segment omits the field~$L_n$. A polynomial relation for~$s_0$ can involve only finitely many elements of this field. To differentiate without introducing further elements of~$L_n$, we hold the last point fixed.

\begin{lemma}\label{lem:initial-field}
Under the hypotheses of Lemma~\ref{lem:source}, let~$n\ge2$. Suppose that~$s_0$ is transcendental over~$R$ and algebraic over~$T$. There exists a finitely generated subfield~$F_n\subseteq L_n$ over~$\CC$ containing~$s_n$ such that, for
\begin{equation*}
 U=RF_n(s_0),\qquad B_0=U\cap L_0\,,
\end{equation*}
the extension~$U/RF_n$ is finite and~$B_0$ is finitely generated over~$\CC$, with
\begin{equation*}
 \CC(s_0,f_0(s_0))\subseteq B_0\subseteq L_0,\qquad \delta_0 B_0\subseteq B_0\,.
\end{equation*}
\end{lemma}

\begin{proof}
\emph{Step 1. Fix the last point.} The extension~$T/RL_n$ is finite, since reflection at~$s_n$ is rational in the incident line, the point and the tangent slope, and only algebraic reflections follow it. By transitivity of algebraicity, there is a polynomial relation for~$s_0$ over~$RL_n$. Writing its coefficients as quotients of finite sums of products uses only finitely many elements of~$L_n$. Let~$F_n$ be the field generated over~$\CC$ by those elements and~$s_n$.
Thus~$U/RF_n$ is finite. The derivation~$V=\partial_{a_n}-s_n\partial_{b_n}$ annihilates~$F_n$ and maps~$R$ into~$R(s_n)$. It follows that~$V$ preserves~$RF_n$ and, by separability,~$U$. Since~$Va_n=1$, the derivation is nonzero. As~$(s_0,s_n)$ are coordinates and~$V$ kills~$s_n$, we have~$Vs_0\ne0$. The normalized derivative~$(Vs_0)^{-1}V$ preserves~$U$ and acts on~$L_0$ as ordinary differentiation~$\delta_0$ in~$s_0$. Since~$f_0(s_0)=ps_0+h$, the field~$B_0$ contains~$s_0,f_0(s_0)$ and is closed under~$\delta_0$.

\emph{Step 2. Prove finite generation.} The field~$A=R(s_0)$ is contained in~$U$ and~$U/A$ is finitely generated. The intermediate field~$AB_0$ is finitely generated over~$A$. To check this, choose a transcendence basis~$t$ of~$AB_0/A$ and a transcendence basis~$z$ of~$U/AB_0$. The tuple~$(t,z)$ is then a transcendence basis of~$U/A$. A linear relation over~$A(t,z)$ among elements of~$AB_0$ can be cleared of denominators and compared coefficient by coefficient in~$z$, which is algebraically independent over~$AB_0$. Thus
\begin{equation*}
 [AB_0:A(t)]=[AB_0(z):A(t,z)]\le[U:A(t,z)]<\infty\,.
\end{equation*}
The generators of~$AB_0$ over~$A$ involve only a finite tuple~$b$ of elements of~$B_0$, so~$AB_0=A(b)$. Since~$s_0$ is transcendental over~$R$, Lemma~\ref{lem:segment-constants} applied to the initial line makes~$A,L_0$ linearly disjoint over~$K_0=\CC(s_0,f_0(s_0))$. This implies~$B_0=K_0(b)$. Indeed, for any~$c\in B_0$ clear denominators in~$c\in A(b)$ and expand the coefficients from~$A$ in a~$K_0$-linearly independent list~$a_i$. This gives~$\sum_i a_i(cQ_i(b)-P_i(b))=0$ with~$P_i,Q_i$ over~$K_0$ and some~$Q_i(b)\ne0$. Independence over~$L_0$ now gives~$c=P_i(b)/Q_i(b)$ for that index.
\end{proof}

\subsection{Separation of the differentials}

We now hold the later data in~$Z$ fixed. A variation at the first nonalgebraic reflection can then induce a variation of the initial state. To apply the same variation to two initial states, we must separate its dependence on the first reflection from its dependence on the chosen state.

Write~$x=s_1$,~$y=f_1(x)$,~$m=f_1'(x)$ and~$\kappa=f_1''(x)$. The incoming and outgoing lines at this reflection are
\begin{equation}\label{eq:linepair}
 r=(a,b)=(a,y-ax),\qquad s=(u,k)=(u,y-ux)\,.
\end{equation}
The two slopes are related by~\eqref{eq:reflection}. Fixing the data in~$Z$ fixes~$u,k$, so the incidence relation~$y=ux+k$ imposes~$\mathrm{d}y=u\,\mathrm{d}x$ in the space of differentials relative to~$Z$. Ordinary differentiation along the graph would instead give~$\mathrm{d}y=m\,\mathrm{d}x$. Since~$u\ne m$, the difference~$\mathrm{d}y-m\,\mathrm{d}x$ detects a change of~$x$ when the outgoing line is fixed.

For fields~$K\subseteq F$ we write~$\Omega_{F/K}$ for the space of K\"ahler differentials. It is generated over~$F$ by the symbols~$\mathrm{d}f$,~$f\in F$, subject to additivity, the product rule and~$\mathrm{d}c=0$ for~$c\in K$. Each derivation~$D$ of~$F$ over~$K$ defines an~$F$-linear functional by~$\mathrm{d}f\mapsto Df$, and conversely. Unless otherwise specified the base field is~$\CC$. On a smooth algebraic chart these are the usual differentials of rational functions. For a field of formal series these rules do not require differentiation to commute with infinite sums. In particular~$\mathrm{d}f_1(x)$ need not equal~$f_1'(x)\,\mathrm{d}x$.

For the initial state we choose a transcendence basis~$s_0,\psi_1,\ldots,\psi_q$ of~$B_0/\CC$ with~$\psi_1=f_0(s_0)$. Such a choice is possible because~$f_0$ is nonalgebraic. Define the column~$\eta$ by
\begin{equation*}
 \eta_i=\mathrm{d}\psi_i-(\delta_0 \psi_i)\,\mathrm{d}s_0,\qquad 1\le i\le q\,.
\end{equation*}

\begin{proposition}\label{prop:separation}
Assume the hypotheses of Lemma~\ref{lem:initial-field} and suppose in addition that~$x=s_1$ is transcendental over~$Z$. Let~$S=T(s_0)$ and take~$B_0,U$ as in that lemma. The forms~$\eta_i$ form a basis of the annihilator of~$\delta_0$ in~$\Omega_{B_0/\CC}$, and~$\mathcal L_{\delta_0}\eta=A_0\eta$ for a~$q\times q$ matrix~$A_0$ over~$B_0$.

There exist an integer~$0\le d\le q$, a~$q\times d$ matrix~$\Theta$ of rank~$d$ over~$B_0$ and a column~$\gamma$ of~$d$ forms in~$\Omega_{L_1/\CC}$ annihilating~$\delta_1$. In~$\Omega_{S/Z}$ their images are independent over~$S$ and satisfy~$\eta=\Theta\gamma$. Moreover,~$\delta_0\Theta=A_0\Theta$.
\end{proposition}

\begin{proof}
\emph{Step 1. Choose coordinates for the relative differentials.} In characteristic zero the differentials of a transcendence basis form a basis of the space of differentials, also for infinitely generated fields. Indeed the derivative of a separable minimal polynomial determines the differential of its root, and the coordinate derivations on a transcendence basis extend uniquely to the whole field. In particular, for~$\CC\subseteq K\subseteq F$ the map~$F\otimes_K\Omega_{K/\CC}\to\Omega_{F/\CC}$ is injective, as one sees by extending a transcendence basis.

We work in~$\Omega_{S/Z}$. The extension~$S/ZL_1$ is finite. Indeed~$L_1$ and the outgoing line recover the incoming line by~\eqref{eq:reflection}, the preceding algebraic reflections are reversible, and~$s_0$ is algebraic over~$T$. Applying Lemma~\ref{lem:segment-constants} to the outgoing line in~$Z$ gives linear disjointness of~$Z(x)$ and~$L_1$ over~$\CC(x,y)$. Choose a transcendence basis~$\mathcal B$ of~$L_1/\CC(x)$ containing~$y$, possible because~$f_1$ is nonalgebraic. Since~$x$ is transcendental over~$Z$ and~$y=ux+k$, a transcendence basis of~$S/Z$ consists of~$x$ and~$\mathcal B\setminus\{y\}$. For independence, apply linear disjointness of~$Z(x),L_1$ over~$\CC(x,y)$ to the monomials in~$\mathcal B\setminus\{y\}$. For generation up to algebraic extension, observe that~$y=ux+k$ already belongs to~$Z(x)$ and that~$L_1$ is algebraic over~$\CC(x,\mathcal B)$. We can therefore replace the basis~$\mathrm{d}x,(\mathrm{d}g)_{g\in\mathcal B\setminus\{y\}}$ of~$\Omega_{S/Z}$ by
\begin{equation*}
 w_g=\mathrm{d}g-g'\,\mathrm{d}x,\qquad g\in\mathcal B\,,
\end{equation*}
where the prime denotes ordinary differentiation in~$L_1$. In fact~$w_y=(u-m)\mathrm{d}x$ with~$u-m\ne0$, and the other~$w_g$ differ from~$\mathrm{d}g$ only by multiples of~$\mathrm{d}x$.

We need one restriction on the coefficients in this basis. For~$f\in U$, we claim that the coefficients of~$\mathrm{d}f$ lie in~$U$, even though the basis is over~$S$. For~$f\in L_1$ expand its absolute differential in~$\mathrm{d}x$ and the~$\mathrm{d}g$ over~$L_1$, then substitute~$\mathrm{d}x=w_y/(u-m)$ and~$\mathrm{d}g=w_g+g'\,\mathrm{d}x$. The resulting coefficients belong to~$U$ since~$u\in R$ and~$L_1\subseteq R$.

The generators of~$R$ from the outgoing line at visit~$1$ onwards belong to~$Z$. Also~$F_n\subseteq L_n\subseteq Z$. Thus every one of these generators and every element of~$F_n$ has zero relative differential. The incoming line is rational in~$u,k,x,y,m$, and all earlier lines and points are recovered by finite algebraic extensions inside~$R$. For a root~$\alpha$ of a minimal polynomial~$\sum_i c_i X^i$, implicit differentiation gives
\begin{equation*}
 \mathrm{d}\alpha=-\frac{\sum_i\alpha^i\,\mathrm{d}c_i}{\sum_{i\ge1}i c_i\alpha^{i-1}} \,.
\end{equation*}
The denominator is nonzero by separability. This formula keeps all coefficients in~$U$ and applies once more to~$s_0$ over~$RF_n$. The product and quotient rules now give the assertion throughout~$U$.

\emph{Step 2. Compare the two line derivatives.} Replacing~$\mathrm{d}\psi_i$ by~$\eta_i$ in the basis~$\mathrm{d}s_0,\mathrm{d}\psi_1,\ldots,\mathrm{d}\psi_q$ preserves independence. Since~$\mathrm{d}s_0(\delta_0)=1$ and~$\eta_i(\delta_0)=0$, the~$\eta_i$ span the annihilator of~$\delta_0$. For a derivation~$D$ the Lie derivative is defined by~$\mathcal L_D(f\,\mathrm{d}g)=(Df)\mathrm{d}g+f\,\mathrm{d}(Dg)$. In particular~$\mathcal L_{\delta_0}\eta_i=\mathrm{d}(\delta_0 \psi_i)-(\delta_0^2 \psi_i)\,\mathrm{d}s_0$ also vanishes on~$\delta_0$. Thus~$\mathcal L_{\delta_0}\eta=A_0\eta$ for a~$q\times q$ matrix~$A_0$ over~$B_0$.

Expand the relative images of these forms in the basis at the first reflection,
\begin{equation*}
 \eta=P w,\qquad w=(w_g)_{g\in J}\,,
\end{equation*}
where~$J$ is a finite subset of~$\mathcal B$ and~$P$ has entries in~$U$. We use the same symbols for absolute forms and their relative images. Such a finite set suffices because each of the~$q$ images is a finite linear combination of basis elements.

The two line derivatives~$\partial_u,\partial_k$ preserve~$Z$ and~$T$ by Lemma~\ref{lem:segment-constants}, hence also~$S$ by separability. For either one, denoted by~$\partial$, Lie differentiation descends to~$\Omega_{S/Z}$ since~$\mathcal L_\partial(\mathrm{d}h)=\mathrm{d}(\partial h)=0$ there for~$h\in Z$. If~$f\in B_0$ for~$i=0$ or~$f\in L_1$ for~$i=1$, the chain rule~$\partial f=(\partial s_i)\delta_i f$ yields
\begin{align*}
        \mathcal L_{\partial}\big(\mathrm{d}f-(\delta_i f)\mathrm{d}s_i\big)
        &=\mathrm{d}\big((\partial s_i)\delta_i f\big)-(\partial s_i)\delta_i^2 f\,\mathrm{d}s_i-(\delta_i f)\mathrm{d}(\partial s_i)\\
        &=(\partial s_i)\big(\mathrm{d}(\delta_i f)-(\delta_i^2 f)\mathrm{d}s_i\big)\,.
\end{align*}
Applying this identity to~$\eta=Pw$ yields
\begin{equation*}
 (\partial s_0)A_0Pw=(\partial P)w+(\partial x)P\,\mathcal L_{\delta_1}w\,,
\end{equation*}
where~$\mathcal L_{\delta_1}w$ is calculated on~$L_1$ before taking the relative image. The Jacobian of~$(s_0,x)$ with respect to~$(u,k)$ is invertible. Writing~$\partial P=(\partial s_0)\partial_{s_0}P+(\partial x)\partial_xP$, we can therefore compare the coefficients of~$\partial s_0$ and~$\partial x$ in these two identities. The coefficient of~$\partial s_0$ gives~$(A_0P-\partial_{s_0}P)w=0$, whereas the coefficient of~$\partial x$ involves the derivatives of the forms themselves. Independence of the entries of~$w$ in the first equality gives
\begin{equation}\label{eq:matrix}
 \partial_{s_0}P=A_0P,\qquad
 (\partial_x P)w=-P\,\mathcal L_{\delta_1}w\,.
\end{equation}
Only the original two Lie derivatives act on relative forms. Neither~$\partial_{s_0}$ nor~$\partial_x$ is required to preserve~$Z$.

\emph{Step 3. Separate the variables.} Set~$d=\operatorname{rank}P$. If~$d=0$, the relative image of~$\eta$ vanishes and the factorization holds with empty factors. For~$d>0$ let~$P_1$ consist of~$d$ independent rows of~$P$ and write~$P=CP_1$. A nonzero~$d\times d$ minor of~$P_1$ determines~$C$ over~$U$. The second identity in~\eqref{eq:matrix} also holds for the chosen rows. Subtracting~$C$ times their identity from the full one gives~$(\partial_x C)P_1w=0$. The components of~$P_1w$ are independent, so~$\partial_x C=0$. In the coordinates~$(s_0,x)$ the kernel of~$\partial_x$ in the ambient field is~$L_0$ by coefficient comparison as in Lemma~\ref{lem:segment-constants}. Thus~$C$ has entries in~$U\cap L_0=B_0$.

Expand each column of~$P$ as a Laurent series in~$x-x^*$ over~$L_0$, with~$x^*=s_1^*$. By~$P=CP_1$ the coefficient vectors lie in the column space of~$C$ over~$L_0$. They span it, for otherwise~$P$ would have rank less than~$d$ over~$L_0((x-x^*))$. Choose~$d$ such vectors as the columns of~$\Theta$. Here~$\partial_{s_0}$ acts coefficientwise because the expansion holds~$x$ fixed. By the first identity in~\eqref{eq:matrix}, every coefficient vector~$v$ satisfies~$\delta_0v=A_0v$. In particular~$\delta_0\Theta=A_0\Theta$. Writing~$v=\Theta c$ and differentiating gives~$\Theta\delta_0c=0$. Full column rank implies~$\delta_0c=0$, so~$c\in\CC^d$.

Reassembling these constant vectors into Laurent series gives~$P=\Theta\Lambda$ over~$L_0((x-x^*))$, with~$\Lambda$ over~$L_1$. Since~$P$ has rank~$d$, the matrix~$\Lambda$ has a right inverse over~$L_1\subseteq U$. Multiplying~$P$ by this inverse shows that~$\Theta$ has entries in~$U$ and hence in~$U\cap L_0=B_0$. The equality~$P=\Theta\Lambda$ now holds in~$S$, since both sides belong to~$S$ and its Laurent expansion map is injective. Substituting~$P=\Theta\Lambda$ into~$\eta=Pw$ now gives
\begin{equation}\label{eq:factor}
 \eta=\Theta\gamma,\qquad \gamma=\Lambda w,\qquad \delta_0\Theta=A_0\Theta\,.
\end{equation}
The components of~$\gamma$ are independent even in relative differentials and, as absolute forms on~$L_1$, they vanish on~$\delta_1$.

Passing from absolute to relative differentials amounts to setting~$\mathrm{d}h=0$ for~$h\in Z$. Thus in~$\Omega_{S/\CC}$ the first identity of~\eqref{eq:factor} means
\begin{equation}\label{eq:absolute}
 \eta-\Theta\gamma=\sum_i c_i\,\mathrm{d}h_i,\qquad c_i\in S^q,\quad h_i\in Z\,,
\end{equation}
with a finite sum. This follows from the definition of~$\Omega_{S/Z}$ as the quotient by the~$S$-span of the~$\mathrm{d}h$ with~$h\in Z$.
\end{proof}

\subsection{Algebraic variations of the initial state}

We want to vary the first reflection with the outgoing line fixed and prescribe the initial state from which this motion starts. We realize~\eqref{eq:factor} on a finite-dimensional space. Its points need not represent real trajectories, and the construction never evaluates a possibly divergent series away from its centre. Here a \emph{Nash map} is a holomorphic map whose coordinate functions are algebraic over the function field of the source. A general point lies outside the proper algebraic subsets where the rational functions used have poles, the required ranks drop or a chosen root ceases to be simple.

\begin{lemma}\label{lem:state-motion}
Under the hypotheses and with the data of Proposition~\ref{prop:separation}, there exist a finitely generated field~$K\subseteq L_1$ containing~$x,y,m,\kappa$ over which~$\gamma$ is defined, and smooth complex algebraic models~$N_0,N_1$ of~$B_0,K$, respectively. On~$N_0$ write~$(s_0,f_0)$ for the position functions. On~$N_1\times\mathbb A^1_a$ let~$r,s$ be given by~\eqref{eq:linepair} and~\eqref{eq:reflection}, and pull back~$\gamma$ from~$N_1$.

Near a general point~$\beta_0$ of this product, both line maps are submersions. The preceding algebraic reflections give a local Nash diffeomorphism~$\chi$ from the initial line to~$r$. Put~$(p(\beta),h(\beta))=\chi^{-1}(r(\beta))$. For some~$w_0\in N_0$ whose position lies on the initial line at~$\beta_0$, there is a Nash map~$\mathcal G$ defined near~$(\beta_0,\beta_0,w_0)$ on the triples~$(\beta',\beta,w)$ satisfying~$s(\beta')=s(\beta)$ and~$f_0(w)=p(\beta)s_0(w)+h(\beta)$. At~$w_0$ the position map,~$\eta$ and~$\Theta$ have ranks~$2,q,d$, respectively. The map satisfies~$\mathcal G(\beta,\beta,w)=w$, and the position of~$\mathcal G(\beta',\beta,w)$ lies on~$\chi^{-1}(r(\beta'))$. For every~$v\in\ker \mathrm{d}s_{\beta'}$,
\begin{equation}\label{eq:pull}
 \eta_{\mathcal G}\big(\mathrm{d}_{\beta'}\mathcal G(v)\big)=\Theta(\mathcal G)\gamma_{\beta'}(v)\,.
\end{equation}
\end{lemma}

\begin{proof}
\emph{Step 1. Realize the fields on algebraic varieties.} Use the finite sum in~\eqref{eq:absolute}. Choose finitely generated fields~$K\subseteq L_1$ and~$H\subseteq Z$ containing, respectively,~$x,y,m,\kappa$ and the coefficients and functions occurring in~$\gamma$, and~$u,k$ and the~$h_i$. Let~$E$ be the subfield of~$S$ generated by~$KH$,~$B_0$, the entries of the~$c_i$ and the points and lines of the algebraic reflections preceding visit~$1$. We can take~$E/KH$ finite. Indeed the extra generators, including a finite generating set for~$B_0$, are algebraic over~$ZL_1$, so we need only enlarge~$K,H$ by the finitely many elements occurring in the coefficients of these relations. Equation~\eqref{eq:absolute} already holds over~$E$, by injectivity for absolute differentials.

Take a transcendence basis~$z$ of~$H/\CC(u,k)$. Since~$(u,k)$ are formal coordinates and~$x$ is transcendental over~$Z$, the tuple~$(u,k,z,x)$ is algebraically independent. Replacing~$k$ by~$y=ux+k$ and using linear disjointness of~$Z(x),L_1$ over~$\CC(x,y)$ to the monomials in~$(u,z)$ shows that~$(u,z)$ is algebraically independent over~$K$. The slope involution implies~$K(u,z)=K(a,z)$, so~$(a,z)$ is also independent over~$K$. Since~$K(a,z)$ contains~$\CC(u,k,z)$ and~$H$ is finite over the latter,~$E$ is finite separable over~$K(a,z)$.

Use smooth open parts~$N_0,N_1$ of algebraic models of~$B_0,K$, respectively. In other words, take varieties with these function fields and work off the singularities and the poles of the data. In this description one initial state is a point of~$N_0$. At a general point we can use~$s_0,\psi_1,\ldots,\psi_q$ as local coordinates. The first two specify the position, and the remaining~$q-1$ coordinates vary at fixed position. In these coordinates the position map has rank two. We also restrict to the open set where the ranks in Proposition~\ref{prop:separation} are attained.

Locally at a general point the data in~$E$ are jointly Nash in~$(\beta,z)$, where~$\beta\in N_1\times\mathbb A^1_a$. Indeed~$E$ is generated over~$K(a,z)$ by a single element whose minimal polynomial has simple roots away from the zeros of its discriminant and the poles of its coefficients. Choosing one such root determines the retained data simultaneously by rational operations, so all the identities in~$E$ hold on this branch.

We take local inverses and sections at points of full rank. They are Nash by the implicit function theorem applied in algebraic coordinates, fixing the unused coordinates. Compositions here retain this property, since the successive implicit systems together have block triangular Jacobian with invertible diagonal blocks.

The inclusion~$B_0\subseteq E$ determines the initial state~$\Psi(\beta,z)\in N_0$ on this branch. We regard~$r,s$ in~\eqref{eq:linepair} as functions of~$\beta$. Both are submersions since~$x,y$ are independent and either slope is a free coordinate. Indeed,~$(x,y)$ extend to local coordinates on~$N_1$, and we may use either~$a$ or~$u$ as the extra coordinate by the slope involution. At fixed~$x$ each map~$(v,y)\mapsto(v,y-vx)$ has determinant one. Each~$h_i\in H$ is algebraic over~$\CC(u,k,z)$. With~$s,z$ fixed, it varies among the roots of a fixed polynomial, so it is locally constant. The right side of~\eqref{eq:absolute} therefore vanishes on these variations, which gives~$\Psi^*\eta=(\Theta\circ\Psi)\gamma$ on every local fibre of~$(s,z)$.

The initial line~$(p,h)$ and the incoming line~$r$ determine one another up to finitely many choices, since all intervening reflections are algebraic and reversible. On the chosen branch, each coordinate of one line is thus algebraic over the coordinates of the other. Away from the discriminants the two resulting local maps are inverse by the identities in~$E$. Denote the map from~$(p,h)$ to~$r$ by~$\chi$, taking the identity for an empty sequence. In particular,~$(p,h)=\chi^{-1}(r(\beta))$ is independent of~$z$.

\emph{Step 2. Prescribe the starting state.} For fixed~$\beta$, we must be able to choose~$z$ so that~$\Psi(\beta,z)$ equals any nearby state~$w$ on the initial line. Write~$(p(\beta),h(\beta))=\chi^{-1}(r(\beta))$. The incidence condition is
\begin{subequations}
\begin{equation}\label{eq:incidence}
 f_0(w)=p(\beta)s_0(w)+h(\beta)\,.
\end{equation}
Here~$s_0,f_0$ denote the rational functions on~$N_0$ representing the two initial position coordinates. They are algebraically independent, so their differentials are independent at a general point. Thus the incidence equation defines a smooth hypersurface there, of dimension~$\dim N_1+q+1$.

The map~$(\beta,z)\mapsto(\beta,\Psi(\beta,z))$ takes values in this hypersurface by the identity~$f_0(s_0)=ps_0+h$ in~$E$. Its projection to~$N_1\times N_0$ has rank~$\dim N_1+q+1$ at a general point. Indeed~$K\subseteq L_1$ and~$B_0\subseteq L_0$ are linearly disjoint over~$\CC$ because~$(x,s_0)$ are formal coordinates. The union of their transcendence bases is therefore algebraically independent. Its differentials remain independent in~$E$ by extension of a transcendence basis and give a nonzero minor of the projected map of size~$\dim N_1+\dim N_0$. This rank equals the dimension of the hypersurface, so the map to it is locally a submersion.

A local Nash section has the form~$(\beta,w)\mapsto(\beta,\zeta(\beta,w))$ and satisfies~$\Psi(\beta,\zeta(\beta,w))=w$. Choose a general point~$(\beta_0,z_0)$ of the branch and set~$w_0=\Psi(\beta_0,z_0)$. The projection onto~$\beta$ is a submersion, so we can impose any additional nonempty Zariski open condition on~$\beta_0$. Keeping this choice of~$z$ fixed, define
\begin{equation}\label{eq:move}
 \mathcal G(\beta',\beta,w)=\Psi(\beta',\zeta(\beta,w)),\qquad s(\beta')=s(\beta)\,.
\end{equation}
\end{subequations}
Then~$\mathcal G(\beta,\beta,w)=w$ by the section identity, and~\eqref{eq:incidence} at~$\beta'$ gives the asserted position. Since~$z=\zeta(\beta,w)$ stays fixed as~$\beta'$ varies, the identity for~$\Psi^*\eta$ on the fibre gives~\eqref{eq:pull}.
\end{proof}

\subsection{Variations at the first reflection}

In~\eqref{eq:move} the moving point~$\beta'$ stays in a fibre of~$s$. We may choose different starting points~$\beta$ in a fibre of~$r$ without changing the initial line. We use this freedom to vary both line coordinates and all~$d$ components of~$\gamma$.

\begin{proposition}\label{prop:reflection-span}
For a nonalgebraic real formal graph~$f_1$, put~$x=s_1$,~$y=f_1(x)$,~$m=f_1'(x)$ and~$\kappa=f_1''(x)$. Let~$K\subseteq L_1$ be any finitely generated extension of~$\CC$ containing these four elements. Let~$N_1$ be a smooth model of~$K$ and let~$\gamma$ be a column of~$d$ independent forms in~$\Omega_{K/\CC}$ whose images in~$\Omega_{L_1/\CC}$ annihilate~$\delta_1$. Define~$r,s$ on~$N_1\times\mathbb A^1_a$ by~\eqref{eq:linepair} and~\eqref{eq:reflection}.

At a general point~$\beta_0$ one has~$\gamma_{\beta_0}(\ker \mathrm{d}s_{\beta_0})=\CC^d$. In every sufficiently small neighbourhood of~$\beta_0$ the columns
\begin{equation}\label{eq:columns}
 \big(\mathrm{d}r_\beta w,\gamma_\beta w\big),\qquad
 r(\beta)=r(\beta_0),\quad w\in\ker \mathrm{d}s_\beta\,,
\end{equation}
span~$\CC^{d+2}$.
\end{proposition}

\begin{proof}
\emph{Step 1. Prescribe the values of the forms.} There exists a rational vector field~$D$ on~$N_1$ with
\begin{equation*}
 Dx=1,\qquad Dy=m,\qquad Dm=\kappa,\qquad \gamma D=0 \,.
\end{equation*}
Indeed these are linear equations over~$K$ for the derivatives of a transcendence basis. Ordinary differentiation in~$L_1$ solves them over that field. The coefficient and augmented matrices have the same ranks over~$K$ as over~$L_1$, so the equations have a solution over~$K$. We do not require that ordinary differentiation preserve~$K$. By independence,~$\gamma$ has rank~$d$ at a general point of~$N_1$. It retains this rank on~$\ker \mathrm{d}s$. For any vector on~$N_1$ we may add a multiple of~$D$ to make~$\mathrm{d}y-u\,\mathrm{d}x$ vanish on it, since~$m-u\ne0$. This leaves its~$\gamma$-value unchanged. Lift the adjusted vector using~$u$ as the extra coordinate and setting~$\mathrm{d}u=0$. Then~$\mathrm{d}k=\mathrm{d}y-u\,\mathrm{d}x-x\,\mathrm{d}u=0$ as required.

\emph{Step 2. Specialize at tangency.} A constant row annihilating~\eqref{eq:columns} also annihilates derivatives of the columns along the fibre of~$r$. To find~$d+1$ independent directions we first use one such derivative. The series~$\kappa$ is nonzero, since otherwise~$f_1$ would be affine. We do not need its value at the centre to be nonzero.

Complete~$x,y$ to a transcendence basis~$x,y,\xi_1,\ldots,\xi_l$ of~$K$. Write~$L=\partial_y$ and~$U_j=\partial_{\xi_j}$ in these coordinates. On~$F=K(a)$ extend the derivations on~$K$ by keeping~$a$ fixed. The vector fields
\begin{equation*}
 Z_0=D+(a-m)L,\qquad U_1,\ldots,U_l
\end{equation*}
form a basis of the tangent space to the fibres of~$r$ at a general point. Indeed~$Z_0a=0$,~$Z_0x=1$ and~$Z_0y=a$, and the~$U_j$ fix~$a,x,y$. The fibres have dimension~$l+1$ by~\eqref{eq:linepair}.

Let~$W=D+(u-m)L$. For~$T=W$ or~$T=U_j$, we have~$Ty=uTx$. Lift~$T$ to a vector field~$w_T$ in~$\ker \mathrm{d}s$ by prescribing
\begin{equation*}
 w_T a=A_T=\frac{2(1+a^2)}{1+m^2}Tm \,.
\end{equation*}
To verify the lift, set~$B=1-m^2+2ma$ in~\eqref{eq:reflection}. Expanding the square of the numerator and differentiating the quotient give
\begin{equation*}
 1+u^2=\frac{(1+m^2)^2(1+a^2)}{B^2},\qquad
 \mathrm{d}u=\frac{2(1+m^2)(1+a^2)\,\mathrm{d}m-(1+m^2)^2\,\mathrm{d}a}{B^2}\,.
\end{equation*}
Thus~$\mathrm{d}u/(1+u^2)=2\,\mathrm{d}m/(1+m^2)-\mathrm{d}a/(1+a^2)$. The prescribed value of~$w_Ta$ makes~$w_Tu=0$, and~$Ty=uTx$ gives~$w_Tk=0$. The lifts form a basis of~$\ker \mathrm{d}s$, since~$Wx=1$, the~$U_j$ are independent with~$U_jx=0$ and this kernel has dimension~$l+1$. Write~$M_T=(\mathrm{d}r\,w_T,\gamma w_T)$ as a column. In particular
\begin{equation*}
 M_W=(A_W,u-a-xA_W,(u-m)\gamma L)\,.
\end{equation*}

Consider the matrix with columns~$M_W$,~$Z_0M_W$ and the~$M_{U_j}$, where~$Z_0$ acts entry by entry. Its entries are rational functions of~$a$ regular at~$a=m$, since the slope denominator there is~$1+m^2\ne0$. The specialization is made in this matrix alone. All billiard flights in Lemma~\ref{lem:source} remain transverse. We differentiate before substituting~$a=m$, since~$Z_0(a-m)$ need not vanish there. At~$a=m$ we have~$u=m$ and~$A_W=2\kappa$. Here~$Z_0a=0$ and~$Z_0m=\kappa$ at~$a=m$, so the identity for~$\mathrm{d}u$ above gives~$Z_0u=2\kappa$. In the second entry of~$Z_0M_W$ the terms~$Z_0u$ and~$-(Z_0x)A_W$ cancel. Thus the specialized columns are
\begin{align*}
        M_W&=(2\kappa,-2x\kappa,0),\\
        Z_0M_W&=(Z_0 A_W,-xZ_0 A_W,\kappa\gamma L),\\
        M_{U_j}&=(A_{U_j},-xA_{U_j},\gamma U_j)\,.
\end{align*}
Since~$D,L,U_1,\ldots,U_l$ form a basis and~$\gamma D=0$, the vectors~$\gamma L,\gamma U_j$ span~$K^d$. The first column has nonzero first entry~$2\kappa$ and zero last~$d$ entries. This gives rank at least~$d+1$. In every column the second entry is~$-x$ times the first, so the rank is exactly~$d+1$ and the left kernel is generated by~$(x,1,0)$.

\emph{Step 3. Recover the last direction.} Work over~$F=K(a)$. Take the columns~$M_W,Z_0M_W,M_{U_j}$ before specialization. Adjoin their derivatives along~$Z_0,U_1,\ldots,U_l$. Suppose the enlarged matrix has rank less than~$d+2$ over~$F$. Both matrices then have rank~$d+1$ and the same left kernel. Its unique row with second entry one has the form~$(R,1,c)$. Indeed, the minor omitting the second row can be chosen nonzero at~$a=m$, so this normalized row is regular there and specializes to~$(x,1,0)$.

Write~$M$ for the original matrix and~$\rho=(R,1,c)$. For every~$V\in\{Z_0,U_1,\ldots,U_l\}$ we have~$\rho(VM)=0$ by the choice of the enlarged matrix. Differentiating~$\rho M=0$ gives~$(V\rho)M=0$. As~$V\rho$ has second entry zero, it vanishes. Hence the entries of~$\rho$ are algebraic over~$\CC(a,b)$. Indeed, the fibre derivatives span the derivations over this field. If an entry were transcendental, we could include it in a transcendence basis and differentiate with respect to it.

Evaluation at~$a=m$ embeds the relative algebraic closure of~$\CC(a,b)$ in~$F$ into~$K$. To see this, the images~$m,y-mx$ of~$a,b$ are algebraically independent, since
\begin{equation*}
 \det\begin{pmatrix}
 Dm & D(y-mx)\\
 Lm & L(y-mx)
 \end{pmatrix}
 =\det\begin{pmatrix}
 \kappa&-x\kappa\\
 Lm&1-xLm
 \end{pmatrix}=\kappa\ne0\,.
\end{equation*}
Hence every nonzero element of~$\CC(a,b)$ is regular and nonzero at this specialization. The same holds for any nonzero element algebraic over it, since a zero or a pole would leave the constant or the leading term of its minimal polynomial as the unique term of lowest order. Denote the resulting embedding by~$\iota$. It follows that~$c=0$ and~$\iota(R)=x$.

Since~$A_W$ specializes to~$2\kappa\ne0$, we may set~$\Delta=w_W/A_W$. The row relation gives~$\Delta a=1$,~$\Delta b=-R$, and~$\Delta$ annihilates~$\CC(u,k)$. Thus~$\Delta$ preserves~$\CC(a,b,R)$ by separability. For every~$f$ in this field,
\begin{equation}\label{eq:residue}
 \delta_1(\iota f)=\kappa\,\iota(\Delta f)\,.
\end{equation}
Indeed~$\delta_1 m=\kappa$ and~$\delta_1(y-mx)=-x\kappa$ in~$L_1$. Using~$\iota(R)=x$, the two sides agree on~$a,b$. Both are derivations with values in~$L_1$ via~$\iota$, so differentiating the separable minimal polynomial of~$R$ forces agreement on~$R$ as well. By~\eqref{eq:residue} the constants of~$\Delta$ in~$\CC(a,b,R)$ are~$\CC$, since the constants of~$\delta_1$ in~$L_1$ are~$\CC$.

The constant field criterion in the proof of Lemma~\ref{lem:segment-constants} applied to~$\Delta$ would make~$\CC(a,b,R)$ and~$\CC(u,k)$ linearly disjoint over~$\CC$. In particular all monomials in~$a,b$ would be linearly independent over~$\CC(u,k)$, so~$\mathrm{d}a,\mathrm{d}b$ would be independent in~$\Omega_{F/\CC(u,k)}$. But the row~$(R,1,0)$ says that~$R\,\mathrm{d}a+\mathrm{d}b$ vanishes on the basis~$w_W,w_{U_j}$ of derivations over~$\CC(u,k)$. This would give the nontrivial relation~$R\,\mathrm{d}a+\mathrm{d}b=0$ in that space, a contradiction.

The enlarged matrix thus has full rank. Choose~$\beta_0$ where a maximal minor is nonzero and all the vector fields and columns used are regular. A constant row annihilating~\eqref{eq:columns} on a fibre neighbourhood would annihilate the columns~$M_T$ there and all their indicated derivatives at~$\beta_0$. This proves the spanning assertion.
\end{proof}

\subsection{Simultaneous variations of two initial states}

One position does not determine a line. With two distinct positions we can recover the line throughout a motion and hence use both components of~$\mathrm{d}r$ in~\eqref{eq:columns}.

Glutsyuk and Kudryashov~\cite[\S2, Definition~16 and proof of Lemma~18]{GlutsyukKudryashov2012} recover analytic boundary germs by projecting a nontrivial integral surface of the billiard distribution onto the individual vertices. Here the two factors represent initial states on a single algebraic model. The constraint couples their velocities through a common value of~$\gamma$. For the final dimension count we need motions algebraic in the starting states and the parameters. We use holomorphic flows only to identify the tangent spaces and construct the motions themselves from~\eqref{eq:move}.

Let~$Y=N_0\times N_0$ and let~$D_1,D_2$ denote the copies of~$\delta_0$ on its two factors. From now on~$y=(y_1,y_2)$ denotes a pair of states. On the open set where~$\eta$ and~$\Theta$ have ranks~$q$ and~$d$ on both factors, define
\begin{equation*}
 \mathcal D_y=\{(v_1,v_2)\in T_yY:\exists\,c\in\CC^d,\ \eta_{y_\nu}(v_\nu)=\Theta(y_\nu)c\ \text{for }\nu=1,2\}\,.
\end{equation*}

\begin{lemma}\label{lem:paired-motion}
With the data of Lemma~\ref{lem:state-motion}, there is a pair~$y^*\in Y$ with distinct positions and a Nash map~$G$ from a neighbourhood of~$(y^*,0)$ in~$Y\times\CC^{d+2}$ to~$Y$ such that~$G(y,0)=y$ and
\begin{equation*}
 \operatorname{Im}\mathrm{d}_\lambda G(y,\lambda)=\mathcal D_{G(y,\lambda)},\qquad
 \dim\mathcal D_{G(y,\lambda)}=d+2\,.
\end{equation*}
In particular, the image contains both~$D_1$ and~$D_2$ evaluated at~$G(y,\lambda)$.
\end{lemma}

\begin{proof}
\emph{Step 1. Move both states on a common line.} By Proposition~\ref{prop:separation}, the kernel of~$\eta$ at a general state is the line generated by~$\delta_0$. Thus the velocities with~$c=0$ span precisely the two directions~$D_1,D_2$. Every~$c$ occurs because the two maps~$\eta_{y_\nu}$ are surjective. Conversely the velocities determine~$c$ uniquely because~$\Theta$ has full column rank. Hence~$\dim\mathcal D_y=d+2$.

The forms in Lemma~\ref{lem:state-motion} satisfy Proposition~\ref{prop:reflection-span}, since a dependence over~$K$ would persist in~$\Omega_{S/Z}$, contrary to Proposition~\ref{prop:separation}. Choose~$\beta_0$ where both local constructions apply. Take~$d+2$ choices~$(\beta_j,w_j)$ with independent columns in~\eqref{eq:columns}, with all~$\beta_j$ close to~$\beta_0$ and~$r(\beta_j)=r_0=r(\beta_0)$. Choose two nearby initial states whose distinct positions lie on~$\chi^{-1}(r_0)$. This is possible since~$(s_0,f_0)$ has rank two on~$N_0$. We may separate the positions along the line and lift these displacements by a local section of the position map. Choose both states and all~$\beta_j$ within the neighbourhood of the section in Lemma~\ref{lem:state-motion}. Denote the resulting pair by~$y^*$.

For every nearby pair~$y$ the two positions determine a line~$\ell(y)$. Continue each~$\beta_j$ by a local Nash section~$\beta_j(y)$ of~$r$ over~$\chi(\ell(y))$. For a fixed~$j$, put~$\beta=\beta_j(y)$ and vary~$\beta'$ on~$s(\beta')=s(\beta)$. By~\eqref{eq:move} the two maps
\begin{equation*}
 g_{y,\nu}(\beta')=\mathcal G(\beta',\beta,y_\nu),\qquad \nu=1,2\,,
\end{equation*}
start at the prescribed states. Both pairs~$(\beta,y_\nu)$ satisfy~\eqref{eq:incidence} because~$\chi^{-1}(r(\beta))=\ell(y)$. We choose the two parameter values~$\zeta(\beta,y_\nu)$ separately and keep each fixed as~$\beta'$ varies. The positions of~$g_{y,1}(\beta')$ and~$g_{y,2}(\beta')$ lie on the common line~$\chi^{-1}(r(\beta'))$.

By~\eqref{eq:pull}, both maps satisfy~$g_{y,\nu}^*\eta=(\Theta\circ g_{y,\nu})\gamma$ with the same~$\gamma$ on this fibre. Hence the differential of~$g_y=(g_{y,1},g_{y,2})$ takes values in~$\mathcal D$. At the starting point, the image of this differential together with~$D_1,D_2$ spans~$\mathcal D_y$, since~$\gamma$ maps~$\ker \mathrm{d}s$ onto~$\CC^d$.

\emph{Step 2. Construct a local integral manifold.} Each~$D_i$ has a local holomorphic flow preserving~$\mathcal D$. Indeed, along the flow in factor~$i$, let~$v_i(t)$ be the differential of the flow applied to~$v_i(0)$. The derivative of~$\eta(v_i(t))$ is~$(\mathcal L_{\delta_0}\eta)(v_i(t))=A_0\eta(v_i(t))$. By~\eqref{eq:factor},~$\Theta c$ satisfies the same linear equation for fixed~$c$. Uniqueness preserves the equality~$\eta(v_i)=\Theta c$ with this same~$c$, and the other factor does not move.

For one choice of~$\beta$, restrict~$g_y$ to a~$d$-dimensional slice of the fibre of~$s$ on which~$\gamma$ has rank~$d$ at~$\beta$. For~$d=0$ take just the point~$\beta$. Apply the two flows successively to this image, with their times as two additional parameters. The resulting map has rank~$d+2$ at the starting point by the spanning property above. Its differential takes values in~$\mathcal D$ everywhere by flow invariance. Thus its local image is a submanifold through~$y$ with tangent space~$\mathcal D$ at each of its points.

Every sufficiently short piecewise~$C^1$ path starting at~$y$ with velocity in~$\mathcal D$ stays in this submanifold. Indeed, express the velocity in a local frame of~$\mathcal D$ along the path. Using the same time-dependent coefficients defines a vector field tangent to the submanifold, so uniqueness for the ordinary differential equation on each smooth piece proves the assertion. The construction is local in~$y$ as well, since the slice can be chosen in fibre coordinates using the same nonvanishing minor for all nearby~$y$. Keeping~$y$ as an extra variable in the inverse function theorem gives local graph representations of these submanifolds on a common smaller neighbourhood.

\emph{Step 3. Compose the algebraic motions.} At each~$\beta_j(y)$ take a straight path in local Nash coordinates on the fibre of~$s$, with coordinate velocity chosen to represent~$w_j$ at the reference pair. Substitution into~$g_y$ gives a jointly Nash map~$g_j(y,t)$ with~$g_j(y,0)=y$. Compose the~$d+2$ maps in order, using the output pair at each step as the next input. Write the result as~$G(y,\lambda)$,~$\lambda\in\CC^{d+2}$. For fixed~$y$ and small~$\lambda$, traverse the~$j$-th motion along~$t\mapsto t\lambda_j$,~$0\le t\le1$. After shrinking the parameter neighbourhood, the paths stay in the charts of Step~2 by continuity and have total length tending to zero with~$\lambda$. These paths are tangent to~$\mathcal D$, so their concatenation stays in the submanifold through~$y$. Thus every parameter derivative belongs to~$\mathcal D_{G(y,\lambda)}$.

At the reference pair and zero parameters the derivatives are independent. Indeed~$\mathrm{d}_y g_j(y,0)=I$, so they are precisely the chosen initial velocities. A vanishing linear combination makes the line through the positions stationary. Indeed, the slope and intercept are rational functions of the positions with denominator the difference of their abscissae, which is nonzero on our nonvertical line. Differentiating~$\chi(\ell(g_y(\beta')))=r(\beta')$ gives the same vanishing combination of the vectors~$\mathrm{d}r_{\beta_j}w_j$. Applying~$\eta$ in the first factor and using the full column rank of~$\Theta$ gives the corresponding relation among the~$\gamma_{\beta_j}w_j$. By~\eqref{eq:columns} all coefficients vanish. The parameter derivatives therefore span~$\mathcal D_{G(y,\lambda)}$ throughout a neighbourhood.
\end{proof}

Only the two directions~$D_1,D_2$ enter the lower bound on the number of parameters. We use the algebraicity of~$G$ to bound the transcendence degree of the output field over the input field.

\begin{proposition}\label{prop:parameter-bound}
Let~$B_0\subseteq L_0$ be a finitely generated field over~$\CC$ containing~$s_0$, stable under~$\delta_0$ and of transcendence degree~$q+1$. Let~$N_0$ be a smooth model of~$B_0$, with~$Y,D_1,D_2$ as above. Suppose that for some integer~$m\ge0$ a Nash map~$G$ from a neighbourhood of~$(y^*,0)$ in~$Y\times\CC^m$ to~$Y$ satisfies~$G(y,0)=y$ and
\begin{equation*}
 D_i(G(y,\lambda))\in\operatorname{Im}\mathrm{d}_\lambda G(y,\lambda),\qquad i=1,2\,,
\end{equation*}
where both vector fields are regular. Then~$m\ge2(q+1)$.
\end{proposition}

\begin{proof}
Work in the field of meromorphic germs in~$(y,\lambda)$. The two evaluations of~$\CC(Y)$ at~$y$ and at~$G(y,\lambda)$ are injective because~$G(y,0)=y$. Each of~$D_1,D_2$ at~$G(y,\lambda)$ is a linear combination of the parameter derivatives of~$G$ with meromorphic coefficients, obtained by solving on a nonzero minor of maximal rank. The same combination of the~$\partial_{\lambda_j}$ annihilates the input field and acts by the corresponding derivation on the output field.

The common constants of~$D_1,D_2$ in~$\CC(Y)$ are~$\CC$. Indeed the two copies of~$B_0$ embed in Laurent series in independent variables~$t_1,t_2$ by~$s_0-s_0^*\mapsto t_\nu$ on factor~$\nu$. Coefficient comparison embeds their tensor product, hence its fraction field~$\CC(Y)$, in~$\CC((t_1))((t_2))$, where~$D_\nu=\partial_{t_\nu}$. The constant field test in the proof of Lemma~\ref{lem:segment-constants} therefore shows that the input and output fields are linearly disjoint over~$\CC$.

Apply linear disjointness to the monomials in a transcendence basis of the output field. Its~$2(q+1)$ elements remain algebraically independent over the input field. Since~$G$ is Nash, every element of the output field is algebraic over~$\CC(Y)(\lambda_1,\ldots,\lambda_m)$. Thus its transcendence degree over the input field, computed in the compositum, is at most~$m$.
\end{proof}

\subsection{Proof of Lemma~\ref{lem:source}}

\begin{proof}
We induct on the number~$n$ of subsequent nonalgebraic reflections. Suppose for a contradiction that~$s_0$ is algebraic over~$T$.

\emph{Step 1. The cases~$n=0$ and~$n=1$.} By incidence,~$T(s_0)$ contains~$f_0(s_0)=ps_0+h$. For~$n=0$, all reflections are algebraic, so we have a finite extension~$T(s_0)/\CC(p,h)$. Yet~$s_0,f_0(s_0)$ are algebraically independent by nonalgebraicity, and~$p$ is transcendental over~$L_0$ because~$(s_0,p)$ are formal coordinates. This gives three independent elements in a field of transcendence degree two.

For~$n=1$, let~$a$ be the incident slope at~$s_1$. Its intercept is~$f_1(s_1)-as_1$, and~\eqref{eq:reflection} recovers the outgoing line over~$L_1(a)$. All other reflections are algebraic in either direction. Hence~$T(s_0)$ is finite over~$L_1(a)$. But~$(s_0,s_1)$ are formal coordinates, so coefficient comparison as in Lemma~\ref{lem:segment-constants} gives linear disjointness of~$L_0,L_1$ over~$\CC$. Applying it to the monomials in~$s_0,f_0(s_0)$ gives two algebraically independent elements over~$L_1$, again a contradiction.

\emph{Step 2. The induction step.} Let~$n\ge2$ and assume the assertion for fewer than~$n$ subsequent nonalgebraic reflections. Use the segments defining~$R$ and~$Z$ in Section~\ref{sec:initial-field}. The first starts with the initial line at~$s_0$ and ends just before reflection~$n$. The second starts with the outgoing line at~$s_1$. Both starting lines are transverse to their respective nonalgebraic graphs, both segments contain~$n-1$ subsequent nonalgebraic reflections, and the pairwise coordinate condition is inherited. Thus~$s_0$ is transcendental over~$R$ and~$s_1$ over~$Z$.

Lemma~\ref{lem:initial-field} now gives a differential field~$B_0$ of finite transcendence degree~$q+1\ge2$, since it contains~$s_0,f_0(s_0)$. Proposition~\ref{prop:separation} gives~$d\le q$. The local motions of Lemma~\ref{lem:state-motion} and the spanning property of Proposition~\ref{prop:reflection-span} yield the Nash family of Lemma~\ref{lem:paired-motion}. Its parameter derivatives span both distinguished directions, so Proposition~\ref{prop:parameter-bound} gives
\begin{equation*}
 2(q+1)\le d+2\le q+2\,.
\end{equation*}
This contradicts~$q\ge1$ and completes the induction.
\end{proof}

\section{Function fields of algebraic reflection sequences}\label{sec:fields}

To prove Lemma~\ref{lem:algebraic} we must rule out rational dependence of the two end lines on each other in both directions. Each prescribed real branch selects one intersection at each reflection. A rational function of the first line is fixed by every field automorphism fixing its coordinates. We therefore study how permutations of the intersection points under these automorphisms affect the last line. For conics, the two roots differ by the choice of sign of a square root. The main difficulty is to determine which signs can change independently and where positivity of the flight lengths rules out cancellation.

\subsection{Intersection polynomials and splitting fields}

For a single smooth irreducible curve, Weinreich~\cite[Definitions~3.1--3.3]{Weinreich2025} constructs the secant correspondence by removing the diagonal from the incidence relation for two points on a line of prescribed direction, then reflects at the second point. Here the next arc may lie on a different curve. We therefore start with all intersections of the line with the next curve. When two consecutive arcs lie on the same curve, we remove the known root corresponding to the preceding point, since~$P_{i+1}-P_i=t_i v_i$ with~$t_i>0$ and~$|v_i|=1$.

We work with reduced curves in the complex projective plane. Irreducibility and degree are understood over~$\CC$. Write~$\mathcal L$ for the dual plane, whose point~$M=(M_1:M_2:M_3)$ represents the line~$M_1X+M_2Y+M_3Z=0$. For a nonlinear irreducible curve~$A$, its dual~$A^*\subset\mathcal L$ is the Zariski closure of the tangent lines at smooth points of~$A$.

We use the convention of Glutsyuk~\cite[Definition~1.3]{Glutsyuk2014} for isotropic lines. An affine line is \emph{isotropic} if its direction~$v\ne0$ satisfies~$v_1^2+v_2^2=0$. Taking~$v=(-M_2,M_1)$ gives the homogeneous quadratic form and its zero set
\begin{equation*}
 \sigma(M)=M_1^2+M_2^2,\qquad I=\{M\in\mathcal L:\sigma(M)=0\}\,.
\end{equation*}
The factors~$M_1\pm iM_2$ give the pencils through~$(1:\pm i:0)$. Their common point~$(0:0:1)$ represents the line at infinity.

\begingroup
\theoremstyle{remark}
\newtheorem*{branchremark}{Remark}
\begin{branchremark}
Each arc~$\Gamma_i$ in Lemma~\ref{lem:algebraic} has an irreducible projective closure defined over~$\RR$. Indeed, a nonzero polynomial vanishing on the arc factors over~$\CC$, and one irreducible factor must vanish identically on the arc by real analyticity. Its curve and the complex conjugate curve share the entire arc, so they coincide by B\'ezout's theorem. Normalizing one nonzero coefficient to one then gives a real defining polynomial.

We may restrict the given open set so that every selected point is smooth on its curve. Choose axes so that all the lines and tangents of a reference trajectory are nonvertical, and restrict to a neighbourhood where this persists. By transversality and the slope involution in~\eqref{eq:reflection}, each intermediate line gives local coordinates, and the abscissa of its reflection point is one of a pair of local coordinates. The preimage of the finite singular set of each curve is therefore closed with empty interior. Avoiding the union of these finitely many sets leaves a nonempty open set. At any incident line in this set, the analytic implicit function theorem gives simultaneous holomorphic germs of the selected points and lines after complexification.
\end{branchremark}
\endgroup

Fix such an incident line. For a consecutive segment~$W$, let~$K_W$ be the subfield of the meromorphic germs at this common incident line generated over~$\CC$ by the slope and intercept of one line of~$W$ and the two affine coordinates of each reflection point in~$W$.

To compare quadratic extensions we record the parity of zeros and poles. For~$a\in K^\times$ the \emph{square class} of~$a$ is~$[a]_K=aK^{\times2}$ in~$K^\times/K^{\times2}$. It becomes trivial in~$K(\sqrt a)$. For~$a\in\CC(\mathcal L)^\times$ we call an irreducible curve~$D\subset\mathcal L$ an \emph{odd component} of~$a$ if~$\operatorname{ord}_D(a)$ is odd. This depends only on the square class, since~$\operatorname{ord}_D(az^2)=\operatorname{ord}_D(a)+2\operatorname{ord}_D(z)$. For a quotient of coprime homogeneous polynomials of the same degree, the odd components are precisely the curves defined by irreducible factors of odd multiplicity in the numerator or denominator.

An odd permutation of the roots changes the sign of the product of their pairwise differences. This product is a square root of the discriminant of the monic intersection polynomial. We need to locate the nonlinear odd components of that discriminant in the dual plane.

\begin{lemma}\label{lem:intersections}
For every consecutive segment~$W$ in Lemma~\ref{lem:algebraic}, the field~$K_W$ is independent of the line used to define it and is finite over~$\CC(\ell)$ for each line~$\ell$ of~$W$.

Let~$A$ be an irreducible complex projective plane curve of degree~$e\ge2$. In the chart~$Y=pX+h$ of~$\mathcal L$, put~$K=\CC(\mathcal L)=\CC(p,h)$. Let~$F$ be a homogeneous defining polynomial of~$A$ and let~$P\in K[X]$ be the monic polynomial obtained by dividing~$F(X,pX+h,1)$ by its leading coefficient. Then~$P$ is separable of degree~$e$ with Galois group~$S_e$ over~$K$. Its discriminant class
\begin{equation*}
 \delta_A=[\operatorname{disc}P]_K
\end{equation*}
has exactly one nonlinear odd component, namely~$A^*$. Moreover,~$(A^*)^*=A$, and~$\deg A^*\ge3$ if~$e\ge3$.

For any root~$\alpha$ of~$P$, the polynomial~$P/(X-\alpha)$ has Galois group~$S_{e-1}$ over~$K(\alpha)$. Its discriminant class is the image of~$\delta_A$ in~$K(\alpha)^\times/K(\alpha)^{\times2}$.
\end{lemma}

\begin{proof}
\emph{Step 1. Recover the lines of a segment.} Let~$\ell=(p,h)$ be either line adjacent to a reflection point~$(x,y)$ of~$W$, and let~$F$ define the corresponding mirror curve. Since the curve is irreducible and nonlinear,~$F(X,pX+h,1)$ is a nonzero polynomial in~$\CC(\ell)[X]$. Its root~$x$ is algebraic over~$\CC(\ell)$, and~$y=px+h$. At the chosen smooth point the tangent is nonvertical, so~$F_Y(x,y,1)\ne0$ and the tangent slope is~$-F_X(x,y,1)/F_Y(x,y,1)$. The slope involution and the intercept formula in~\eqref{eq:reflection} therefore give both coordinates of the other line in~$\CC(\ell)(x)$.

Starting from any line of~$W$ and proceeding in both directions, we recover all line and point coordinates by finitely many algebraic adjunctions. Thus~$K_W$ is finite over the field of the starting line. Since it contains the coordinates of every line and every reflection point of~$W$, it is independent of that choice.

For consecutive segments~$U,V$ sharing an end line~$\ell$, using~$\ell$ in all three definitions gives~$K_{UV}=K_UK_V$. An empty segment consists of a single line~$\ell$ and has field~$\CC(\ell)$. Reversing~$W$ leaves the line and point coordinates unchanged and preserves the positive flight lengths, since~$P_i-P_{i+1}=t_i(-v_i)$ with~$t_i>0$.

\emph{Step 2. Prove double transitivity.} The assertion that the Galois group is~$S_e$ is the plane case of the uniform position principle stated in~\cite[\S1, (1)]{PirolaSchlesinger2005}. For hyperplane sections of a quasireflexive curve, Entin~\cite[Proposition~3.1 and proof of Theorem~2]{Entin2021} deduces double transitivity on each component from the irreducibility of the incidence variety of ordered pairs of distinct points. A hyperplane with a single simple tangency then yields a transposition. We use the same two arguments for plane curves. Here two distinct points determine their line, and the calculation at a simple tangency also gives the vanishing order of the discriminant.

The coefficient of~$X^e$ in~$F(X,pX+h,1)$ is~$F(1,p,0)$, which is nonzero in~$K$ because the line at infinity is not a component of~$A$. Among nonvertical lines, exclude those through a singular point or a point at infinity of~$A$, as well as those in~$A^*$. The excluded lines lie in finitely many pencils and the closure of the image of the tangent map from the smooth locus of~$A$. Each of these sets has dimension at most one in the dual plane, so the remaining lines form a nonempty Zariski open set~$U$. By B\'ezout's theorem each~$\ell\in U$ meets~$A$ in~$e$ distinct affine points. Their abscissae are distinct since~$\ell$ is nonvertical. Thus~$P$ has degree~$e$ and is separable over~$K$.

Consider the incidence variety
\begin{equation*}
 \{(\ell,Q_1,Q_2)\in U\times A\times A: Q_1,Q_2\in\ell,\ Q_1\ne Q_2\}\,.
\end{equation*}
Forgetting~$\ell$ identifies it with the nonempty open subset of~$A\times A$ consisting of distinct pairs whose joining line belongs to~$U$. Hence it is irreducible. The projection to~$U$ has~$e(e-1)$ points in each fibre, one for each ordered pair of distinct intersections. Transversality makes each point a simple solution of the two intersection equations. Thus the degree of the function field extension over~$K=\CC(U)$, equal to the number of points in a general fibre counted with multiplicity, is~$e(e-1)$.

Write~$Q_i=(x_i,px_i+h)$ for~$i=1,2$. The incidence field is~$K(x_1,x_2)$, which we identify with a subfield of the splitting field of~$P$. Since the extension is separable, it has~$e(e-1)$ distinct~$K$-embeddings into that splitting field. Each embedding is determined by the images of~$x_1,x_2$, so these images exhaust the~$e(e-1)$ ordered pairs of distinct roots. Every such embedding extends to a~$K$-automorphism of the splitting field because it is Galois over~$K$. The orbit of~$(x_1,x_2)$ therefore consists of all ordered pairs of distinct roots.

\emph{Step 3. Determine the contact of a general tangent.} The tangent map sends a smooth point of~$A$ to~$(F_X:F_Y:F_Z)$ evaluated at that point. Its image has irreducible closure~$A^*$. At a smooth affine point where~$F_Y\ne0$, write~$Y=f(X)$ locally. The tangent at~$(x,f(x))$ has parameters~$p=f'(x)$ and~$h=f(x)-xf'(x)$. Differentiation gives
\begin{equation*}
 \frac{\mathrm{d}p}{\mathrm{d}x}=f''(x),\qquad \frac{\mathrm{d}h}{\mathrm{d}x}=-xf''(x)\,.
\end{equation*}
The points where~$F_Y=0$ on~$A$ are finite. Otherwise~$F$ would divide~$F_Y$, forcing~$F_Y$ to be the zero polynomial. Then~$F$ would be a homogeneous polynomial in~$X,Z$, which factors into linear forms over~$\CC$. On the graph charts, implicit differentiation gives~$f''$ as a rational function on~$A$. It is nonzero as a rational function, since an identically vanishing second derivative would put an open part of~$A$ on a line. We exclude the singular points, the points at infinity, the zeros of~$F_Y$ on~$A$, and the zeros of~$f''$ on the graph charts. This excludes only finitely many points. On the remaining locus~$p$ varies locally and the slope~$\mathrm{d}h/\mathrm{d}p=-x$ varies with~$x$. Hence~$A^*$ is a nonlinear curve.

Choose a smooth point~$(p,h)$ in the image of the tangent map whose line avoids those finitely many exceptional points of~$A$. Such choices exist because the lines through each exceptional point form a pencil, which meets the irreducible nonlinear curve~$A^*$ in finitely many points. The slope~$\mathrm{d}h/\mathrm{d}p$ of~$A^*$ at~$(p,h)$ determines the abscissa~$x=-\mathrm{d}h/\mathrm{d}p$ of every contact point. The ordinate is~$px+h$, so the contact point is unique. Near each intersection,~$F(X,Y,1)$ is~$Y-f(X)$ times a holomorphic unit because~$F_Y\ne0$. The intersection multiplicity is therefore the order of vanishing of~$f(X)-pX-h$. At the contact point the first derivative vanishes and the second derivative is~$f''(x)\ne0$, so the multiplicity is two. At every other intersection the first derivative is nonzero, so the multiplicity is one.

The tangent to~$A^*$ at~$(p,h)$ has equation~$h'-h=-x(p'-p)$ in line coordinates~$(p',h')$. This equation describes the pencil through the contact point~$(x,px+h)$. These contact points range over a dense subset of~$A$ as~$(p,h)$ varies over general tangents, so~$(A^*)^*=A$. If~$A^*$ has degree two, its symmetric defining matrix is invertible by irreducibility. The tangent map of the conic is given by that matrix, so the inverse matrix defines the dual conic. Thus~$e\ge3$ implies~$\deg A^*\ge3$.

\emph{Step 4. Exchange two roots and compute the discriminant.} At the tangent with coordinates~$(p_0,h_0)$ chosen in Step~3, the leading coefficient of~$F(X,p_0X+h_0,1)$ is nonzero because this line avoids the points of~$A$ at infinity. Thus the monic polynomial~$P$ has holomorphic coefficients near~$(p_0,h_0)$. Keep~$p=p_0$ and set~$h=h_0+t$. This slice is transverse to~$A^*$ because~$\mathrm{d}p/\mathrm{d}x\ne0$ at the contact point. An intersection with abscissa~$x+z$ near the contact point satisfies
\begin{equation*}
 t=f(x+z)-f(x)-p_0z=z^2 u(z),\qquad u(0)=\tfrac12 f''(x)\ne0\,.
\end{equation*}
Take a holomorphic square root of~$u$ near~$0$. The coordinate~$w=z\sqrt{u(z)}$ has a holomorphic inverse~$z=\phi(w)$ with~$\phi'(0)\ne0$. Thus the two roots near~$x$ are~$x+\phi(\pm\sqrt t)$. The other roots are holomorphic in~$t$ near~$0$ by the implicit function theorem, since they are simple.

In a disc about~$t=0$ where these descriptions hold, a circle about~$0$ exchanges the two roots near~$x$ and fixes the others. At the base line of the circle, all roots are simple and define holomorphic germs in both line coordinates. Adjoining these germs to the rational functions~$K=\CC(p,h)$ gives the splitting field of~$P$. The roots remain simple along the circle, so continuation in neighbourhoods of its points preserves every algebraic relation among the germs over~$K$ after clearing denominators. The reverse loop gives the inverse, so the exchange defines a~$K$-automorphism. By double transitivity from Step~2, conjugates of this transposition exchange any prescribed pair of roots. These transpositions generate~$S_e$.

The quotient~$(\phi(w)-\phi(-w))/w$ extends to an even holomorphic function with value~$2\phi'(0)\ne0$ at~$0$. Hence the squared difference of the two roots near~$x$ has a simple zero in~$t$. Every other squared root difference has a nonzero limit, so~$\operatorname{disc} P$ has a simple zero on the transverse slice. Near~$(p_0,h_0)$ the discriminant vanishes on~$A^*$ because the nearby tangents from Step~3 have a repeated root. Thus it is divisible by a local defining equation of~$A^*$. That equation has a simple zero on the slice by transversality. The quotient is therefore nonzero at~$(p_0,h_0)$, giving~$\operatorname{ord}_{A^*}(\operatorname{disc} P)=1$. On the open set~$U$ of Step~2 the discriminant is regular and nonzero. The complement of~$U$ is contained in the union of~$A^*$ and finitely many lines in the dual plane, so~$A^*$ is the only nonlinear odd component of~$\delta_A$.

Finally, let~$\alpha$ be a root of~$P$ and put~$Q=P/(X-\alpha)$. Over~$K(\alpha)$ the splitting field of~$Q$ is the splitting field of~$P$, since it contains~$\alpha$ and all the remaining roots. The subgroup fixing~$K(\alpha)$ is the stabilizer of~$\alpha$ in~$S_e$, so the Galois group of~$Q$ is~$S_{e-1}$. Separating the factors involving~$\alpha$ in the product of squared root differences gives
\begin{equation*}
 \operatorname{disc} P=Q(\alpha)^2\operatorname{disc} Q\,.
\end{equation*}
Since~$Q(\alpha)=P'(\alpha)\ne0$, the discriminants represent the same square class over~$K(\alpha)$. When~$e=2$, this class is trivial because~$Q$ is monic linear and has discriminant one.
\end{proof}

\subsection{Confocal conics and quadratic norms}

Let~$C$ be a nonsingular conic with a real arc. Its dual has equation~$d_C(M)=M^{\mathsf T}D_0M=0$, where~$D_0$ is real, symmetric and invertible. The confocal pencil of~$C$ consists of
\begin{equation*}
 d_C-\lambda\sigma=0\quad(\lambda\in\CC),\qquad \sigma=0\quad(\lambda=\infty)\,.
\end{equation*}
A nonsingular conic is \emph{confocal} with~$C$ if its dual belongs to this pencil. Any nonsingular member and the member~$\sigma=0$ determine the pencil. A \emph{block} is a maximal consecutive sequence of reflections on conics in one confocal family.

The double reflection theorem of Dragovi\'c and Radnovi\'c~\cite[Theorem~7]{DragovicRadnovic2008} uses poles of the tangent hyperplanes to construct the line common to the two orders of reflection. For confocal ellipses, Bakiev and Molodyk~\cite[Theorems~1--2]{BakievMolodyk2026} recover the reflected oriented line using the second tangent from the intersection of two tangents. Suris~\cite[\S3 and proof of Theorem~4.2]{Suris2016} proves equality of the two sums of the velocity generating function for billiards in confocal ellipsoids by evaluating their difference on an axial trajectory. Here we keep both intersection branches on each conic and track the signed increment~$P\cdot(v-v')$ at a reflection from velocity~$v$ to~$v'$ at~$P$. The dot product on complex vectors is the bilinear extension of the real Euclidean dot product.

\begin{lemma}\label{lem:block}
Consider a nonempty block of reflections on nonsingular real confocal conics under the hypotheses of Lemma~\ref{lem:algebraic}. For a general incident line with velocity~$v$ satisfying~$v\cdot v\ne0$, adjoin one square root~$q_\lambda$ for each distinct conic as in~\eqref{eq:root}. At each reflection in that conic, the two intersections have signs~$\varepsilon=\pm1$ given by~$Az+B=\varepsilon q_\lambda$. The roots stay fixed as the velocity is carried through the block by reflection.

On the space of lines with their velocities and the chosen roots, the two branch maps for one conic are inverse rational maps. For distinct conics the branch maps commute for every choice of their signs. Exchanging two successive reflections with each sign attached to its conic preserves the sum of their increments~$P\cdot(v-v')$.

For the prescribed real trajectory with positive flight lengths and unit velocities, at least one conic has nonzero sum of the signs of its visits.
\end{lemma}

\begin{proof}
We keep the two intersections distinct by following a square root of the discriminant. To prove commutation, we vary one conic in the pencil. A differential identity will show that both the commutator and the sum of its increments are independent of the varying parameter. When the two conics coincide, the four reflections cancel in pairs. This argument also applies to parabolic pencils.

\emph{Transporting the square roots.} Represent a line with velocity $v$ by the vector $\ell=(n,-h)$, with $n=(-v_2,v_1)$ and $n\cdot P=h$ for points $P$ on the line. We use the complex bilinear dot product, so $\sigma(\ell)=v\cdot v$, which we abbreviate to $\sigma$ and assume nonzero. Write $C_\lambda$ for the conic dual to the nonsingular member $d_C-\lambda\sigma=0$. Define
\[
 D_\lambda=D_0-\lambda\operatorname{diag}(1,1,0),\qquad
 \Delta_\lambda=\det D_\lambda\ne0,\qquad J=\ell^{\mathsf T}D_0\ell .
\]
For $\widehat P=(P,1)$ the equation of $C_\lambda$ is $\widehat P^{\mathsf T}D_\lambda^{-1}\widehat P=0$, since its tangent there has coordinates proportional to $D_\lambda^{-1}\widehat P$. Multiply by $\Delta_\lambda$ and substitute $P=hn/\sigma+zv$. This gives
\begin{equation}\label{eq:root}
 \widehat P^{\mathsf T}\operatorname{adj}(D_\lambda)\widehat P=Az^2+2Bz+C,\qquad
 B^2-AC=\Delta_\lambda(\lambda\sigma-J)=q_\lambda^2 .
\end{equation}
Indeed the cross product of $(hn/\sigma,1)$ and $(v,0)$ equals $\ell$, and for a symmetric matrix $B_*$ and the matrix $V$ with columns $e,f$, the determinant of $V^{\mathsf T}B_*V$ is $(e\times f)^{\mathsf T}\operatorname{adj}(B_*)(e\times f)$ by the Cauchy--Binet formula. With $B_*=\operatorname{adj}(D_\lambda)$ this yields $AC-B^2=\ell^{\mathsf T}\operatorname{adj}(\operatorname{adj}D_\lambda)\ell=\Delta_\lambda(J-\lambda\sigma)$.

For a general line the two intersections are distinguished by $Az+B=\varepsilon q_\lambda$, $\varepsilon=\pm1$. For $v=(1,p)$ the root $q_\lambda$ generates the quadratic intersection field of the member $C_\lambda$. The class $[q_\lambda^2]_{\CC(\mathcal L)}=\delta_{C_\lambda}$ is represented by the dual equation divided by the square of a linear coordinate, since nonzero complex constants are squares.

Reflection reverses the normal component of $v$ and hence the directional derivative $2(Az+B)$ of the defining quadratic polynomial at $P$. It preserves $\sigma$. By~\eqref{eq:root}, the value of $J$ can be read from $\sigma$ and the square of this derivative, so it too is preserved. Carry along one value of $q_\lambda$ for every distinct member, unchanged at all steps. With these data each choice defines a rational map $S_\lambda^\varepsilon$, whose inverse uses the opposite sign at the same point. The two increments then cancel. Scaling $v,h$ and all roots by the same nonzero number leaves the points unchanged and scales the increments by that number. We can therefore use initial velocity $(1,p)$ for field computations, reserving unit velocities for the real length calculation.

\emph{Varying one conic.} To prove commutation, fix $\sigma$ and let one parameter $\lambda$ vary. Denote a chosen branch by $S_\lambda$ and its increment by $G=P\cdot(v-v')$. On the two-dimensional space of lines with this speed use the form
\[
 \alpha=h\,\frac{v_1\,\mathrm{d}v_2-v_2\,\mathrm{d}v_1}{\sigma}.
\]
Since $v\cdot \mathrm{d}v=0$, we have $P\cdot \mathrm{d}v=(hn/\sigma+zv)\cdot \mathrm{d}v=\alpha$. For $f_\lambda(P)=\widehat P^{\mathsf T}D_\lambda^{-1}\widehat P$ put $g=\nabla_P f_\lambda$. The first two entries of $D_\lambda^{-1}\widehat P$ are $g/2$, so differentiating the inverse matrix gives $\partial_\lambda f_\lambda=g\cdot g/4$. Hence $g\cdot \mathrm{d}P=-(g\cdot g)\mathrm{d}\lambda/4$ along the conic. Also $\Delta_\lambda g\cdot v=2(Az+B)$ by~\eqref{eq:root}.

The term $P\cdot(\mathrm{d}v-\mathrm{d}v')$ in $\mathrm{d}G$ equals $\alpha-S_\lambda^*\alpha$, since both lines pass through $P$. Using $v-v'=2(g\cdot v)g/(g\cdot g)$ we obtain
\begin{align*}
 \begin{aligned}
 S_\lambda^*\alpha+\mathrm{d}G-\alpha
 =(v-v')\cdot \mathrm{d}P=-\tfrac12(g\cdot v)\,\mathrm{d}\lambda
 =-\frac{\varepsilon q_\lambda}{\Delta_\lambda}\,\mathrm{d}\lambda .
 \end{aligned}
\end{align*}
For a second, fixed member $\mu$ the corresponding right side is zero. For the inverse of $S_\lambda$ it has the opposite sign because the same point is selected with the opposite sign in~\eqref{eq:root}.

For a composition, pull back the identity for the second map by the first and add the identity for the first. The two terms in $\alpha$ at the intermediate line cancel, while the increments add. In the commutator $H=S_\mu^{-1}S_\lambda^{-1}S_\mu S_\lambda$ the two terms in $\mathrm{d}\lambda$ therefore cancel because $q_\lambda$ is unchanged. Writing $G_H$ for the sum of the four increments, we obtain $H^*\alpha+\mathrm{d}G_H=\alpha$, and exterior differentiation yields $H^*\mathrm{d}\alpha=\mathrm{d}\alpha$.

In local coordinates consisting of the line and $\lambda$, $\mathrm{d}\alpha=\mathrm{d}h\wedge(v_1\,\mathrm{d}v_2-v_2\,\mathrm{d}v_1)/\sigma$ has kernel exactly the parameter direction. Since $H$ is locally invertible and preserves $\mathrm{d}\alpha$ and $\lambda$, it sends $\partial_\lambda$ to $\partial_\lambda$. Thus the output line and velocity are independent of $\lambda$ locally, and evaluation of $H^*\alpha+\mathrm{d}G_H=\alpha$ on $\partial_\lambda$ yields $\partial_\lambda G_H=0$.

It remains to identify these constants for both signs. For a fixed general input and a fixed root $q_\mu$, each irreducible component of the affine curve $q^2=\Delta_\lambda(\lambda\sigma-J)$ meets the fibre $\lambda=\mu$. Indeed projection to $\lambda$ is finite, with no vertical component. There $q=\pm q_\mu\ne0$, so $\lambda$ is a local parameter and the variable branch is either the fixed branch or its inverse. In both cases the four reflections cancel in pairs, including their increments. All four are regular for general input since each fixed branch has a rational inverse on the space with the chosen roots.

The preceding local constancy and rationality on each component now give $H=\mathrm{id}$ and $G_H=0$ identically. Specializing at any nonsingular member proves the required commutation for either choice of its root, first at general inputs and then by continuity on the chosen regular branches wherever the two compositions are defined.

\subsubsection{Positive flights and cancellation}\label{sec:positive}

For each conic in the block let $n_C$ be the sum of the branch signs for visits to member $C$, using the roots transported from the first line. The preceding calculation permits grouping the visits by member and cancelling opposite signs, both for the line map and for the total increment. Only the conics with $n_C\ne0$ are needed to determine the last line. We show that at least one such conic remains.

If every $n_C$ were zero, the initial and final unit velocities would be equal and the total increment would vanish. Write $P_1,\ldots,P_m$ for the successive points and $v_0,\ldots,v_m$ for the velocities, with $v_m=v_0$. The case $m=1$ already has nonzero sign sum. For $m\ge2$, telescoping gives
\[
 \sum_{i=1}^m P_i\cdot(v_{i-1}-v_i)
 =\sum_{i=1}^{m-1}\big(|P_{i+1}-P_i|-v_0\cdot(P_{i+1}-P_i)\big)>0.
\]
Since $P_{i+1}-P_i=|P_{i+1}-P_i|v_i$, the $i$-th summand on the right is $|P_{i+1}-P_i|(1-v_0\cdot v_i)$. It is nonnegative, and the first is strictly positive by transversality at $P_1$. Reversing the block and all its velocities preserves positivity of the flights, so the conclusion holds in either order.

Let $K$ be the field of an adjacent segment containing the input line, or just the field of that line. Denote the distinct conics of the block by $\mathcal C$, and use $\delta_A$ also for a representative of the discriminant class of a curve $A$ on the relevant line. If $K'$ is obtained by adjoining the points of the block and $\ell'$ is its output line, then
\begin{equation}\label{eq:block}
 K'=K(\sqrt{\delta_C}:C\in\mathcal C),\qquad
 \CC(\ell')\subseteq K(\sqrt{\delta_C}:C\in\mathcal C,\ n_C\ne0).
\end{equation}
In fact, start with $v=(1,p)$ in~\eqref{eq:root} and transport the velocity without further rescaling. The chosen roots recover all successive points. Conversely the first visit to each member recovers its transported root up to sign from the known point and incoming velocity. Thus the description of $K'$ uses every visited conic. By commutation and cancellation the conics with nonzero sign sum suffice to recover the last line. Neither assertion requires the square roots to be independent over $K$.
\end{proof}

\subsubsection{Odd orders under conic reflections}\label{sec:norm}

For a conic $C$ and an integer $b\ge1$, start with a line and make $b$ successive reflections on $C$, each time choosing the same sign in Lemma~\ref{lem:block}. A function of the resulting line can depend on the sign. For a rational function $a$ on $\mathcal L$, denote by $M_{C,b}a$ the product of the two values obtained with the two signs. We shall show that an odd order on a curve along which the pencil parameter varies cannot disappear from this product without leaving an odd order on another curve.

\begin{lemma}\label{lem:norm}
Suppose $C$ is a nonsingular conic with a real arc, and $a\in\CC(\mathcal L)^\times$ has an odd component contained in no member of the pencil spanned by $d_C$ and $\sigma$. For every integer $b\ge1$, $M_{C,b}a$ is a rational function on $\mathcal L$ with an odd component of degree at least three.
\end{lemma}

\begin{proof}
Changing the square root interchanges the two factors, so their product is the quadratic norm to the rational line field. We lift the chosen odd component to ordered chords. Along a suitable forward orbit the degrees of the successive endpoints grow without bound. The last odd order on this orbit will then contribute to exactly one of the two factors of the norm.

\emph{Ordered chords.} A nonsingular conic with a real point is parametrized over $\RR$ by the lines through that point. In suitable projective coordinates its parametrization is $[s:t]\mapsto[s^2:st:t^2]$. A line therefore cuts out the two roots of a binary quadratic, with a double root for a tangent. The chord map $\pi:\mathbb P^1\times\mathbb P^1\to\mathcal L$ sends an ordered pair to the coefficients of the quadratic with those roots. It has degree two and ramifies exactly on the diagonal. Its coordinates are bilinear and have no common zero. Hence $\pi^*\mathcal O(1)=\mathcal O(1,1)$, meaning that a linear condition on the line becomes a condition of degree one in each endpoint.

Let $T(p_0,p_1)=(p_1,p_2)$, reflecting at $p_1$ and taking the other intersection $p_2$ of the new line. Given $(p_1,p_2)$ we recover the preceding line by reflecting at $p_1$ and then recover $p_0$ as its other intersection. Thus $T$ is birational, with $\tau T\tau=T^{-1}$ for the interchange $\tau$ of the two entries.

Along a fixed branch the directional derivative of the defining quadratic form changes sign on reflection and changes sign again at the other intersection. Thus a fixed choice of sign follows the ordered chords by $T$, and the opposite choice follows them by $T^{-1}$. With $T^{b*}$ denoting composition with $T^b$, we have
\begin{equation}\label{eq:chordnorm}
 \pi^*(M_{C,b}a)=(T^{b*}\pi^*a)(T^{-b*}\pi^*a).
\end{equation}

The pencil parameter $d_C/\sigma$ is preserved by~\eqref{eq:root}. In affine parameters $s,t$ on the conic, its level equations, up to a fixed change of parameter, are
\begin{equation}\label{eq:pencil}
 (s-t)^2=\lambda Q(s,t).
\end{equation}
These are bihomogeneous equations of bidegree $(2,2)$ in projective coordinates. Indeed the dual conic pulls back to the double diagonal, and $Q$ is the product of two independent symmetric bilinear forms conjugate to one another, the pullbacks of the factors of $\sigma$. Their restrictions to the diagonal remain independent since restriction of symmetric bilinear forms is injective. The binary quartic $Q(s,s)$ has no root of multiplicity three or more. A nonreal root would have a conjugate of equal multiplicity, and a real root of multiplicity at least three would force both quadratic factors to vanish twice, contradicting independence.

\emph{Growth of the endpoint degrees.} Choose an irreducible curve $Z$ above the given odd component. The only branch curve of $\pi$ is $C^*$, a member of the pencil. Thus $\pi$ is unramified at a general point of $Z$, and $\pi^*a$ has odd order there. On the normalization of $Z$, that is, its smooth projective model, $\lambda$ is nonconstant by the hypothesis on the pencil.

View the successive points $p_i$ as maps from this normalization to $\mathbb P^1$. Let $d_i$ be the degree of $p_i$, equivalently the total order of its poles if it is nonconstant. Constants have degree zero. Interchange the initial points if necessary to have $d_1\ge d_0$, so $d_1>0$ since $Z$ is a curve.

Whenever $p_i$ is nonconstant, reflection at its general value is regular with regular inverse on the chord surface. Indeed for a fixed finite smooth point with nonisotropic tangent the map from the other point to the pencil of lines through it is a projective isomorphism, and reflection is a projective involution on that pencil. Thus as long as the middle point is nonconstant we obtain a curve $Z_i=T^i Z$ with coordinates $(p_i,p_{i+1})$, with the same function field. A local defining equation of the image curve pulls back to a local defining equation of the original curve times a unit, so the order of a zero or pole is unchanged.

We show that, with a suitable initial order, $d_i\to\infty$ and $d_i+d_{i+1}\ge3$ for $i\ge1$. The key calculation compares the degree of the pair of neighbours with the degree of the middle point. With $s=p_i$ the two roots in $t$ of~\eqref{eq:pencil} are $p_{i-1},p_{i+1}$. Indeed, at a general middle point the ratio in~\eqref{eq:pencil} has degree two in the other point, since $Q(s,s)\ne0$ there. Reflection is a nontrivial involution preserving this ratio and hence exchanges its two general preimages. The identity of unordered pairs extends wherever the coefficients do not all vanish.

The three coefficients of the homogeneous quadratic in $t$ define a point of a projective plane whenever they do not all vanish. If they have no common zero on the normalization of $Z$ at step $i$, then
\[
 d_{i-1}+d_{i+1}=2d_i+\deg\lambda .
\]
Indeed the three coefficients are quadratic in the homogeneous coordinates of $p_i$ and linear in those of $\lambda$. With no common zero they define a map to the projective plane whose pullback of a general line has degree $2d_i+\deg\lambda$. On the other hand it is the chord map of $(p_{i-1},p_{i+1})$, so the pullback has degree $d_{i-1}+d_{i+1}$ by $\pi^*\mathcal O(1)=\mathcal O(1,1)$. The successive differences $d_{i+1}-d_i$ thus increase by $\deg\lambda\ge1$ at each step. As $d_1\ge d_0$, this proves strict growth starting at $d_1$ until the first common zero, and proves the claim if no common zero occurs.

\emph{A common zero of the coefficients.} Suppose the first simultaneous zero occurs at index $j$ and a point $z_*$ of the model. At such a point the degree calculation may lose a common factor. We instead follow the pole order at that one point. Send $p_j(z_*)$ to infinity by the same projective change in both conic coordinates. The pencil member $R$ vanishing there as a polynomial in the neighbouring point cannot be the diagonal member. Since $R(\infty,t)$ vanishes identically, symmetry gives in affine coordinates
\[
 R(s,t)=\alpha st+\beta(s+t)+\gamma,\qquad \alpha\ne0.
\]
The restriction of $R$ to the diagonal is a nonzero multiple of the preceding binary quartic. If $\alpha=0$, its affine degree would be at most one, giving a root at infinity of multiplicity at least three. Replacing the pencil parameter by a fractional linear function, write $(s-t)^2=\lambda R(s,t)$, with $\lambda$ now denoting this new parameter. The member $R=0$ corresponds to $\lambda=\infty$, so both $\lambda$ and $p_j$ have a pole at $z_*$. As a polynomial in $t$ the new equation is monic with linear coefficient $-2s-\lambda(\alpha s+\beta)$. The sum of the two roots therefore gives
\begin{equation}\label{eq:recursion}
 p_{i+1}=(2+\alpha\lambda)p_i+\beta\lambda-p_{i-1}.
\end{equation}
If $j>1$, then $p_{j-1}$ is regular there, since otherwise the coefficients would already vanish together at $j-1$. If $j=1$, the function $p_0$ cannot be identically infinity. Indeed $R(\infty,p_1)=0$, while the diagonal member is nonzero at $(\infty,p_1)$ for a general value of $p_1$. If $j=1$ and $p_0$ has a pole of higher order than $p_1$ at $z_*$, interchange the initial points, replacing $Z$ by $\tau Z$. The new $p_1$ still has a pole there, and $\tau^*\pi^*a=\pi^*a$ preserves the initial odd order. We no longer need the ordering of $d_0,d_1$ in this case.

At $i=j$ the term $\alpha\lambda p_j$ in~\eqref{eq:recursion} has strictly largest pole order. If the pole orders of $\lambda$ and $p_j$ are $e$ and $m$, respectively, the order for $p_{j+1}$ is $m+e$. Each new pole has higher order than the preceding one, so induction in~\eqref{eq:recursion} yields $d_{j+k}\ge m+ke$ for $k\ge0$. This proves nonconstancy at each subsequent step. Together with the strict growth before $j$ it gives $d_i\to\infty$ and $d_i+d_{i+1}\ge3$ for every $i\ge1$.

\emph{An odd order of the norm.} The divisor of $\pi^*a$ has finite support. The projection degrees are bounded on this finite collection of curves, whereas $d_i\to\infty$. Since the order on $Z_0=Z$ is odd, there is a last index $j\ge0$ for which $\pi^*a$ has odd order on $Z_j$. Take the curve $b$ steps beyond this last occurrence. On $Z_{j+b}$ the two factors of~\eqref{eq:chordnorm} have the orders of $\pi^*a$ on $Z_{j+2b}$ and $Z_j$, respectively. Their parities differ. Since $\tau$ exchanges the factors, $\tau Z_{j+b}\ne Z_{j+b}$.

The two distinct curves $Z_{j+b}$ and $\tau Z_{j+b}$ have the same image under $\pi$. As $\pi$ has degree two, each curve maps with degree one to this image and has ramification index one. That image is an odd component of $M_{C,b}a$. Its degree is $d_{j+b}+d_{j+b+1}\ge3$ by the pullback of $\mathcal O(1)$.
\end{proof}

\subsection{Square classes and linear disjointness}\label{sec:induction}

If the end fields were equal, every rational function of the first line could be written as a rational function of the last. We will show that certain functions cannot be so represented even up to a square. The stronger conclusion is needed because a quadratic extension is detected by a square class.

\begin{proof}[Proof of Lemma~\ref{lem:algebraic}]
\emph{The induction statement.} We count each reflection on a curve of degree at least three as one step and each maximal block of confocal conics as one step. We consider consecutive sequences of whole steps, in either direction. For a nonempty sequence $W$ define its tail $T$ as follows. If $W$ starts with a conic block, delete that block. Otherwise delete the maximal initial run $A^r$ of reflections on the same irreducible curve $A$ of degree at least three. When nothing remains, $K_T$ is the field of the last line.

Take a nonzero rational function $a$ of the initial line with an odd component of degree at least two. If the first step is a conic block, require that this component be contained in no member of its pencil. We claim that $a$ cannot be written as $yz^2$ with $y\in K_T^\times$ and $z\in K_W^\times$. In terms of square classes this means
\begin{equation}\label{eq:separate}
 [a]_{K_W}\notin\operatorname{im}\big(K_T^\times/K_T^{\times2}\longrightarrow K_W^\times/K_W^{\times2}\big).
\end{equation}
The coordinates of the last line belong to $K_T$ even when $T$ is empty. Thus, to deduce the lemma from~\eqref{eq:separate}, it suffices to find one admissible $a$. Take
\[
 a(M)=\frac{M_1^3+M_2^3+M_3^3}{M_3^3}.
\]
The zero curve is a smooth irreducible cubic, so it satisfies the requirement for every initial step. If the two line fields were equal, $a$ itself would belong to $K_T$.

We prove~\eqref{eq:separate} by induction on the number of steps. For an initial conic block we take a norm over the possible signs. For a sequence on just one curve of degree at least three we continue the square relation to other choices of intersections. If an initial run on such a curve has a nonempty tail, we remove the last step. All three arguments require knowing which roots can still be permuted after other intersections have been chosen.

\subsubsection{Adjoining intersections at the ends}\label{sec:ends}

We include two assertions about splitting fields in the induction. Consider a step adjacent to a sequence $W$, at either end, and work over $K_W$. Take all extensions in a common algebraic closure. For a reflection on $A$ of degree $e\ge3$, take the splitting field of the intersection polynomial on the common line. If the neighbouring point already in $W$ is on the same mirror curve $A$, delete its known root first. Positivity of the flight ensures that the new point differs from this root. For a conic block take the extension obtained by adjoining all the square roots in~\eqref{eq:block}.

\begin{itemize}
\item At either end the Galois group is \emph{full}. This means $S_e$ on the roots for $A$, or $S_{e-1}$ if a known root was removed, and all independent changes of sign for a conic block.
\item If $W$ is nonempty, the splitting fields for two steps adjacent to its opposite ends are linearly disjoint over $K_W$. For empty $W$ we assert disjointness only when the two steps use different curves of degree at least three, different conic pencils, or a conic block and a curve of degree at least three.
\end{itemize}

\emph{Detecting an intersection of splitting fields.} For a full group the quadratic subfields are easy to identify. For $A$ the only one is generated by $\sqrt{\delta_A}$, since the sign is the only nontrivial character of a symmetric group with values in $\{1,-1\}$. Indeed transpositions are conjugate and generate the group. Removing a known root does not change the discriminant class by Lemma~\ref{lem:intersections}. For a block the quadratic subfields correspond to the products of $\delta_C$ over nonempty subsets of its distinct members, one product for each nontrivial character of the sign changes.

Two such full splitting fields over the same base are linearly disjoint if they have no common quadratic subfield. Indeed their intersection is Galois, with group a quotient of each group. Every nontrivial quotient of $S_j$ admits a quotient of order two. To see this, argue by induction from $j=2$. If the kernel is trivial use the sign. Otherwise the kernel is transitive, since its orbits form a partition invariant under all permutations and some orbit has at least two elements. Multiplying a permutation by a suitable kernel element makes it fix the last letter without changing its image. Thus $S_{j-1}$ still maps onto the quotient, and induction applies. For a group of independent sign changes the assertion follows by linear algebra over the field of two elements. Hence the intersection is the base field, which implies linear disjointness for Galois extensions.

\emph{The empty sequence.} Over the field of the common line, Lemma~\ref{lem:intersections} gives the full group for a single reflection. The discriminant classes of distinct conics are independent since each dual conic occurs to odd order in its own class alone. In the cases listed for an empty $W$, the two sets of quadratic classes are disjoint. Indeed, distinct curves have distinct dual curves by biduality, and a nonsingular conic determines its pencil. Thus the two splitting fields are linearly disjoint.

\emph{The induction step.} Assume fullness and disjointness for shorter sequences and~\eqref{eq:separate} for all nonempty shorter sequences. To prove fullness at the left of $W$, write $W=VB$ with $B$ the last step. Over $K_V$ the group on the left is full by induction. If $V$ is nonempty, the splitting field on the left is linearly disjoint from that of $B$ over $K_V$. Adjoining the chosen points of $B$ therefore leaves the group on the left unchanged. For empty $V$ the same reasoning applies except when both steps visit the same curve of degree $e\ge3$. In that case adjoining the chosen point of $B$ leaves its stabilizer $S_{e-1}$ acting on the remaining roots, as required. Reversing the sequence proves fullness at the right.

Once~\eqref{eq:separate} is proved for $W$, disjointness at its two ends follows. In fact every quadratic class from the left meets the hypothesis on $a$ in~\eqref{eq:separate}. A dual curve of degree at least three cannot be contained in a conic, and consecutive conic blocks have distinct pencils. Every quadratic class from the right comes from the last line and hence from $K_T$. Thus~\eqref{eq:separate} prevents a common quadratic subfield. By the group argument above this proves disjointness.

It remains to prove~\eqref{eq:separate} for $W$. In doing so we use disjointness only for sequences strictly shorter than $W$.

\subsubsection{An initial conic block}

Read the initial block backwards from the first line of $T$. By Section~\ref{sec:ends} the discriminant classes in~\eqref{eq:block} are independent modulo squares in $K_T$. Let $\mathcal A$ be the set of members with nonzero sign sum in this reading. It is nonempty by Section~\ref{sec:positive}. The initial line of $W$, hence $a$, is defined over
\[
 E=K_T(\sqrt{\delta_C}:C\in\mathcal A).
\]
We take the norm from $E$, since including a root with zero sign sum could square the entire product. Suppose $a/c$ were a square in $K_W$ for some $c\in K_T^\times$. If it is not already a square in $E$, then $E(\sqrt{a/c})$ is a quadratic subfield of $K_W/E$. This last extension adjoins the roots omitted from $E$, so $[a/c]_E$ is a product of their discriminant classes. Absorbing that product into $c$ yields $a=cy^2$ with $c\in K_T^\times$ and $y\in E^\times$ in either case. Since $[E:K_T]=2^{|\mathcal A|}$ is even, the norm $N_{E/K_T}(a)=c^{[E:K_T]}N_{E/K_T}(y)^2$ would be a square in $K_T$.

This norm is the result on the common line of applying the operations $M_{C,|n_C|}$ successively to $a$, once for each $C\in\mathcal A$. Indeed, group the commuting branches by member. There are $2^{|\mathcal A|}$ embeddings over $K_T$, one for each independent choice of root signs. Fixing the signs of the preceding groups and multiplying the two values for the last group gives precisely its two-factor product on the line entering it. That product is rational in the entering line, so we may apply the next two-factor product on the preceding line. Continuing to the first group computes the full norm. No root with zero sign sum enters the norm.

Lemma~\ref{lem:norm} applies at each step. After the first product there is an odd component of degree at least three, which cannot lie in a member of the next pencil. Thus the final product also has such a component. If $T$ is empty this contradicts squareness in its line field. Otherwise~\eqref{eq:separate} for $T$ prevents the class from becoming trivial in $K_T$. Thus~\eqref{eq:separate} holds in this case.

\subsection{Sequences beginning on a curve of degree at least three}

\emph{Reflections on a single curve.} Let $W=A^r$ with $\deg A\ge3$. Suppose~\eqref{eq:separate} fails. There is a nonzero rational function $b$ of the last line such that $a/b$ is a square in $K_W$. We first construct a finite family of curves in $\mathcal L$ invariant under reflection at general points of $A$. We then use the real arc on $A$ to prove that this would force $A$ to be a conic.

Start with all odd components of $a$ and $b$ other than the two lines of $I$. This list is nonempty. From any smooth open complex arc on a listed curve take any finite sequence of local reflections on $A$, including the empty sequence. Each reflection is defined on a two-dimensional neighbourhood in $\mathcal L$ at a finite smooth transverse intersection with nonisotropic tangent, and the input line is nonisotropic. We may shrink the arc whenever necessary.

Reflection has a local holomorphic inverse using the same point. The image arc therefore has an irreducible algebraic closure of dimension one, since the point is algebraic over the line and the outgoing line is rational in both. None of these image curves is in $I$. For each input curve there are only finitely many possible one-step image curves, by the finite number of irreducible components of the line-point incidence over it.

We show that every image curve can be obtained in fewer than $r$ reflections. Consider the first $r$ reflections of any sequence of length at least $r$. Two consecutive uses of the same point cancel as germs by uniqueness of the transverse intersection. Otherwise the chosen germs realize an embedding of $K_W$ into the field of two-variable meromorphic germs at the starting line.

For an odd component of $a$, map the original initial line to the variable starting line and the successive points to the chosen germs. The first intersection polynomial is irreducible over the line field. After $j$ steps, $1\le j<r$, the Galois group over the field of the actual prefix $A^j$ acts transitively on the remaining roots on the next line by Section~\ref{sec:ends}. Thus the embedding extends to the chosen next root, which differs from the known one. For a starting arc on an odd component of $b$, map the original last line to the starting line and embed the actual points in reverse order. This uses the same argument on the reversed prefixes and does not require a reversal automorphism of $K_W$.

The embedding uses germs on a neighbourhood of the arc in the two-dimensional line space. Thus the identity $a/b=z^2$ in $K_W$ can be read as an identity of meromorphic functions before restriction to the arc, and the two orders along the arc agree modulo two. The composite is locally biholomorphic, so these orders are precisely those on the corresponding initial and final curves, away from intersections of divisor components. In particular an odd component at one end must map to an odd component at the other. The image after $r$ steps is therefore back on the initial list. We can drop these $r$ steps and restart there. Repetition, allowing also cancellation of adjacent inverse germs, proves the length bound. The family of all image curves is therefore finite.

Let $H$ be the product of their distinct irreducible homogeneous equations. For a general point $P$ of $A$ consider the pencil of lines through $P$, viewed as a projective line in $\mathcal L$. We claim that reflection permutes the zeros of the restriction of $H$ to this pencil, with their multiplicities.

For an image curve $C$ consider an irreducible component of $\{(P,\ell)\in A\times C:P\in\ell\}$ whose projection onto $A$ is dense. It also projects densely onto $C$, since a fixed line cannot contain $A$. Suppose that its general line is neither tangent nor normal at $P$. Then the general incidence is a transverse reflection with nonisotropic data. The projection of this open part to $C$ omits at most finitely many points of $C$, since a nonconstant map of projective curves is surjective and only finitely many points are removed on the normalization. Thus it meets an arc already realized. Appending this reflection on a subarc puts the whole reflected component in the family by irreducibility.

These moving intersections are simple. Indeed projection of the incidence to line space is locally invertible before imposing $H=0$, by transversality at $P$. The reduced inverse image of $H=0$ then projects generically without ramification to $A$ in characteristic zero. Thus, for a general $P$, the moving roots of the restricted polynomial all have multiplicity one. The tangent and normal directions are individually fixed, so their multiplicities are preserved whatever their values. This proves invariance with multiplicities.

\subsubsection{The invariant family forces a conic}

We use the dual formulation of billiard integrals in Bialy and Mironov~\cite[Theorems~2 and~3]{BialyMironov2017} and Glutsyuk~\cite[Definitions~2.4 and~2.10]{Glutsyuk2021}. In particular, the invariant rational function $H^2/\sigma^{\deg H}$ is the one in~\cite[Proposition~2.3]{Glutsyuk2026}. The square allows the tangent itself to be a zero of $H$, in which case reflection could change the sign of the restricted polynomial. We prove directly the special case of~\cite[Theorem~1.25]{Glutsyuk2021} needed here. The real arc ensures that the two complex coordinate projections have equal degree. The numbering in these three references is that of the cited preprints.

\emph{The reflection identity.} On the smooth projective normalization of $A$ write $X=x+\mi y$, $Y=x-\mi y$ and $u=-\mathrm{d}X/\mathrm{d}Y$, where $x,y$ are Cartesian coordinates. Both functions $X,Y$ are nonconstant and generate the function field. They have the same degree $n$, since complex conjugation preserves $A$ and interchanges the two projections. Here and below the degree of a function counts the points in a general fibre with multiplicities. In the coordinates $PX+QY=S$ of a line, put
\[
 \mathcal F(P,Q,S)=H(P+Q,\mi(P-Q),-S)^2,\qquad h=2\deg H .
\]
Neither $P$ nor $Q$ divides $\mathcal F$, since the two lines of $I$ were excluded. Reflection at a general point interchanges the two isotropic directions. On the pencil through this point it acts by $(P,Q)\mapsto(Q/u,uP)$. Indeed the tangent has equation $\mathrm{d}X+u\,\mathrm{d}Y=0$ on displacements, and the linear reflection sends $(\mathrm{d}X,\mathrm{d}Y)$ to $(-u\,\mathrm{d}Y,-\mathrm{d}X/u)$. Thus the coefficients of the equation on displacements become $(-Q/u,-uP)$, which is equivalent to $(Q/u,uP)$.

The restriction of $H$ to the pencil changes by a scalar since its zero divisor is preserved. The scalar has square one because the displayed linear map is an involution. Thus $\mathcal F$ is invariant even when $H$ vanishes on the tangent. For $(P,Q)=(1,uv)$ the reflected coefficients are $(v,u)=v(1,u/v)$. Homogeneity now yields
\begin{equation}\label{eq:reciprocal}
 f(v)=v^h f(1/v),\qquad f(v)=\mathcal F(1,uv,X+uvY).
\end{equation}
This is a polynomial identity in $v$ over the function field of $A$. We first use its two extreme coefficients to restrict ramification of $X$ and $Y$. We then compare the lowest powers of a local parameter at finite ramification points. This will leave at most two branch values for each projection. A comparison at a pole will exclude every common degree greater than two.

\emph{Local degrees.} The nonzero polynomials $A_+(S)=\mathcal F(1,0,S)$ and $A_-(S)=\mathcal F(0,1,S)$ have degree at most $h$ and the same coefficient $c$ of $S^h$. The constant and leading coefficients in~\eqref{eq:reciprocal} give $A_+(X)=u^h A_-(Y)$, or equivalently
\begin{equation}\label{eq:differentials}
 \frac{(\mathrm{d}X)^h}{A_+(X)}=\frac{(\mathrm{d}Y)^h}{A_-(Y)}.
\end{equation}
At a point on the normalization let $\xi=X-X_0$ if $X$ is finite and $\xi=1/X$ if $X$ has a pole. Define $\eta$ for $Y$ in the same way. The orders $p=\operatorname{ord}\xi$ and $m=\operatorname{ord}\eta$ are the local degrees of the two projections. To compute the order of the left side of~\eqref{eq:differentials}, write
\[
 e_X=
 \begin{cases}
  1-\operatorname{ord}_{X_0}(A_+)/h,& X_0\ne\infty,\\
  \deg(A_+)/h-1,& X_0=\infty.
 \end{cases}
\]
Define $e_Y$ using $A_-$. In both cases the left side is $\xi^{h(e_X-1)}(\mathrm{d}\xi)^h$ times a holomorphic unit. At a pole this follows from $\mathrm{d}X=-\xi^{-2}\mathrm{d}\xi$. Since $\mathrm{d}\xi$ has order $p-1$, the order is $ph(e_X-1)+h(p-1)=h(pe_X-1)$. Comparing the two sides gives $pe_X=me_Y$. If $e_X<0$ or $e_Y<0$, then both are negative. Thus $X$ and $Y$ both have poles, with $p/m=e_Y/e_X$.

Suppose now that $e_X,e_Y\ge0$. We show that $p$ and $m$ are coprime by testing which rotations of a local parameter fix both projections. Choose a local parameter $t$ with $\xi=t^p$. If $\zeta^p=\zeta^m=1$, the substitution $t\mapsto\zeta t$ fixes the left side of~\eqref{eq:differentials}. If $\eta(\zeta t)/\eta(t)=1+b t^j+\cdots$ with $b\ne0$, $j>0$, then $\eta(t)/\eta'(t)=t/m+O(t^2)$ gives
\[
 \frac{\zeta\eta'(\zeta t)}{\eta'(t)}=1+b(1+j/m)t^j+O(t^{j+1}).
\]
The two arguments of the holomorphic unit on the right of~\eqref{eq:differentials} differ by $O(t^{m+j})$, so the ratio of the units is $1+O(t^{m+j})$. The power of $\eta$ contributes $h(e_Y-1)b$ to the coefficient at order $j$ and the differential contributes $hb(1+j/m)$. Their sum $hb(e_Y+j/m)$ is nonzero, contradicting~\eqref{eq:differentials}. Thus the substitution fixes $X,Y$. They generate the function field, so it also fixes a rational function with a simple zero here, a uniformizer of the local ring on the normalization. The linear term of that function forces $\zeta=1$.

If the exponents are zero then $c\ne0$, and the leading coefficients of $(\mathrm{d}t/t)^h$ in~\eqref{eq:differentials} are $p^h/c$ and $m^h/c$, whether the corresponding value is a pole or a finite root of multiplicity $h$. Thus $p=m=1$ in this case.

\emph{Finite ramification.} Suppose both exponents are positive, so both values are finite. If $p=m$ they equal one. Otherwise interchange the projections if necessary so that $p>m$. This interchanges $P,Q$ and replaces $u$ by $1/u$, preserving the reciprocal identity up to a scalar. Translate by $(X_0,Y_0)$, writing the polynomial as $\mathcal F(1,U,X_0+UY_0+S)$. Remove the term proportional to $U^{h/2}$, since $v^{h/2}=v^h(1/v)^{h/2}$ makes this term reciprocal on its own. The restriction at $U=0$ remains nonzero.

Substitute $U=uv$ and $S=X-X_0+uv(Y-Y_0)$. If $X-X_0\sim a t^p$ and $Y-Y_0\sim b t^m$, their leading expressions are
\[
 U\sim-\frac{pa}{mb}\,t^{p-m}v,\qquad S\sim a t^p(1-pv/m)
\]
as polynomials in $v$ to lowest order in $t$. The monomials $U^i S^j$ of least weight $(p-m)i+pj$ therefore contribute nonzero multiples of $v^i(1-pv/m)^j$. If two such monomials have indices differing by $(\Delta i,\Delta j)$ then $(p-m)\Delta i=-p\Delta j$. Since $\gcd(p,m)=1$, in increasing order of $i$ the successive differences are positive multiples of $(p,m-p)$. The lowest power of $v$ in each summand is $i$ and the highest is $i+j$. These increase by at least $p$ and $m$, respectively, so the extreme coefficients cannot cancel. Let $J,J'$ be the first and last exponents $j$. We have $J\ge J'\ge0$ and $J>0$, since otherwise reciprocity would leave only the removed monomial.

If $m\ge2$, the two lowest degrees can receive contributions only from the first summand. Their coefficients, in increasing order, are proportional to $1,-pJ/m$. The two highest degrees involve only the last summand, with coefficients in decreasing order proportional to $1,-mJ'/p$ (the second is zero if $J'=0$). By~\eqref{eq:reciprocal} the ratios must agree, so $-pJ/m=-mJ'/p$. This is impossible since $p>m$ and $J\ge J'\ge0$ with $J>0$. Thus $m=1$.

Consequently, at any finite ramification of $X$ we have $p>1$, $m=1$ and $0<e_X=e_Y/p\le1/p$. Its value is a root of $A_+$ of multiplicity at least $h(1-1/p)$ and strictly less than $h$. Each such value therefore accounts for at least $h/2$ zeros counted with multiplicity. If $c\ne0$, infinity is unramified and there are at most two finite branch values. If $c=0$, then $\deg A_+<h$, allowing at most one finite branch value in addition to infinity.

\emph{The common pole.} Suppose $n>1$. Each branch value of $X$ contributes at most $n-1$ to the ramification sum, since the local degrees in each fibre add up to $n$. There are at most two branch values. For the normalization of genus $g$, the Riemann--Hurwitz formula therefore yields
\[
 2n-2\le 2n-2+2g=\sum_z\big(\deg_z X-1\big)\le 2(n-1),
\]
where $\deg_z X$ is the local degree at $z$. As $n>1$, equality forces genus zero and exactly two branch values, each with a single preimage of local degree $n$. The same holds for $Y$.

If $n\ge3$, two finite branch values of $X$ would require roots of $A_+$ of total multiplicity at least $2h(1-1/n)>h$. Thus one branch value is infinity, and $c=0$ since otherwise $e_X=e_Y=0$ at the pole of $X$ and hence $p=m=1$. The same argument applies to $Y$. At the pole of $X$ we have $e_X<0$, so $e_Y<0$ by~\eqref{eq:differentials}. Thus the two poles coincide. The finite ramification points are distinct since the other projection has local degree one there.

The smooth projective curve of genus zero over $\CC$ is a sphere. Put the common pole at infinity and the two finite ramification points at $0,1$, respectively. In this coordinate $t$, both projections are polynomials of degree $n$, since their sole pole is at infinity. Total ramification at $0$ and $1$ respectively gives $X=x_0+a t^n$, $Y=y_0+b(t-1)^n$, $ab\ne0$. The slope function is then $u=-(a/b)(t/(t-1))^{n-1}$. Replacing $\mathcal F(P,Q,S)$ by $\mathcal F(P,aQ/b,x_0P+ay_0Q/b+aS)$ reduces~\eqref{eq:reciprocal} to $X=t^n$, $Y=(t-1)^n$. Subtract a multiple of $(PQ)^{h/2}$ so that $\mathcal F(1,-1,0)=0$. This leaves both axis restrictions unchanged.

Write $\mathcal F(1,U,S)=\sum c_{ij}(U+1)^iS^j$ and put $k=n-1\ge2$. To compare the two sides of~\eqref{eq:reciprocal} near the pole, take $v=1+w/t$. In this variable the substitution $v\mapsto 1/v$ sends $w$ to $-w/(1+w/t)$. Since $u=-(t/(t-1))^k$, we have $S=t^k(t-v(t-1))$ and hence
\[
 U+1=-(w+k)t^{-1}+O(t^{-2}),\qquad S=(1-w)t^k+O(t^{k-1}).
\]
For $L=\max_{c_{ij}\ne0}(kj-i)$ the coefficient of $t^L$ is
\[
 G(w)=\sum_{kj-i=L}(-1)^i c_{ij}(w+k)^i(1-w)^j .
\]
For fixed $kj-i=L$, increasing $j$ by one increases $i+j$ by $k+1=n$. The degrees of distinct summands thus differ by at least $n$, so $G$ is nonzero. Since $t(1/v-1)\to-w$ and $v^h\to1$, comparison at order $t^L$ in~\eqref{eq:reciprocal} yields $G(w)=G(-w)$.

Let $(i,j)$ index the highest degree summand. By evenness $i+j$ is even. All other summands have degree at most $i+j-n$, so the coefficient of $w^{i+j-1}$ in the leading summand has to vanish. The ratio of the next coefficient to the leading coefficient of $(w+k)^i(1-w)^j$ is $ki-j$. Thus $j=ki$ and $i>0$ since the constant monomial was removed. The other exponent pairs are $(i-k l,j-l)$ for integers $l>0$. Including $l=0$, let $N$ be the largest such index. Then $N\le i/k$ and
\[
 G(w)=(w+k)^{i-kN}(1-w)^{j-N}\Phi\big((w+k)^k(1-w)\big),\qquad \deg\Phi=N.
\]
The two points $1$ and $-1$ must have equal multiplicities as zeros of an even polynomial. The derivative of $(w+k)^k(1-w)$ at $-1$ is $(k+1)(k-1)^{k-1}\ne0$, and both prefactors are nonzero there. Thus the multiplicity of $G$ at $-1$ is at most $N$. At $1$ it is at least $j-N>N$, since $j=ki$, $N\le i/k$ and $k\ge2$. This contradicts evenness.

\emph{Recovering the degree of the mirror.} Thus $n\le2$. If $n=1$, the total pole order of a general linear combination of $X,Y$ is at most two. If $n=2$, $X$ has a finite branch value, so $A_+$ has no root of multiplicity $h$. At a pole of $Y$, a finite value of $X$ would have $e_X=e_Y=0$ and would be a root of $A_+$ of multiplicity $h$. Hence every pole of $Y$ is also a pole of $X$, and conversely by symmetry. For $c\ne0$ all poles are simple. For $c=0$ their orders are proportional and hence equal by equality of the projection degrees. In either case the general linear combination again has total pole order at most two.

A general line avoids the points of $A$ at infinity and its singularities. Its intersections with $A$ therefore correspond to the zeros of a general affine linear function of $X,Y$ on the normalization. The number of zeros equals the total pole order. This gives $\deg A\le2$, contradicting the choice of $A$.

\subsubsection{An initial run followed by other reflections}

It remains to treat $W=A^rVB$, where $A^r$ is the maximal initial run on $A$ of degree at least three, $B$ is the last step, and $V$ may be empty. We remove $B$ by showing that a square relation after adjoining its points would already imply one before they were adjoined. Write
\[
 K=K_V,\qquad F=K_{VB},\qquad E=K_{A^rV}.
\]
Let $M/K$ be the splitting field for adjoining $B$ at the right end of $V$. If $V$ is empty, $B$ is not another visit to $A$, so its intersection rule is unchanged when the initial run is added. By Section~\ref{sec:ends} the group for $B$ is full both over $K$ and over $E$, since $V$ and $A^rV$ are strictly shorter than $W$. Hence $E,M$ are linearly disjoint over $K$, and $K_W=EF$ with $F\subseteq M$.

Suppose that $z^2=a/y$ in $EF$ for some $y\in F^\times$. Extend any $\tau\in\operatorname{Gal}(M/K)$ to $EM$ fixing $E$ and let $w=\tau(z)/z$. Since $a\in E$, we have $w^2=y/\tau(y)$. We show that $w\in M$ by successively removing the initial reflections. For $U=A^hV$, $0\le h<r$, we prove
\begin{equation}\label{eq:descent}
 w\in K_{AU}M\quad\Longrightarrow\quad w\in K_U M .
\end{equation}

Indeed, if $w\in K_{AU}M$ but $w\notin K_U M$, then $w^2=y/\tau(y)\in M$ makes $K_U M(w)$ a quadratic extension of $K_U M$. The field $K_{AU}M$ is obtained from $K_U M$ by adjoining one root on the left. The two-end comparison of Section~\ref{sec:ends} applied to $U$ shows that adjoining $M$ leaves the full symmetric group on the available roots. For empty $U$ this uses the fact that $B$ differs from $A$. If there are at least three available roots, the point stabilizer contains a transposition. It is therefore not contained in the alternating group. By the Galois correspondence the single-root field cannot contain the unique quadratic subfield.

There must therefore be just two roots. This requires $\deg A=3$ and $h\ge1$, since a known adjacent point must have been removed. The quadratic extension is then generated by the square root of the residual discriminant. Removing the known root leaves its class unchanged, so on the initial line of $U$ we have
\[
 [\delta_A]_{K_U M}=[y/\tau(y)]_{K_U M}\ne[1]_{K_U M}.
\]

If $M=F$, this violates~\eqref{eq:separate} for the shorter sequence $UB=A^hVB$. Indeed $K_U M=K_{UB}$, the odd component $A^*$ has degree at least three, and removing its initial run leaves $VB$.

Otherwise $F$ is a single-root field for $f\ge3$ roots of the last step. Index the images $y_i$ of $y$ by these roots. The class on the right is $[y_i/y_j]$ for two distinct indices, since the ratio has nontrivial class. The full group $S_f$ over $K_U$ fixes $\delta_A$ and is transitive on ordered pairs of distinct indices. Thus all such ratios have the same nontrivial square class. But $(y_1/y_2)(y_2/y_3)(y_3/y_1)=1$, whereas the cube of a nontrivial square class is that same nontrivial class. This proves~\eqref{eq:descent}.

Applying~\eqref{eq:descent} for $h=r-1,\ldots,0$ yields $\tau(z)/z\in M$ for every $\tau$. Expand $z$ in a $K$-basis of $E$, with coefficients in $F$. The basis remains independent over $M$. Since $\tau(z)=wz$ with $w\in M$, coefficient comparison shows that $\tau$ multiplies all coefficients by the same $w$. Their ratios to a fixed nonzero coefficient are therefore fixed by $\operatorname{Gal}(M/K)$ and lie in $K$. Hence $z=em$ with $e\in E^\times$, $m\in F^\times$. Now $a/e^2=ym^2\in E\cap F=K$, contrary to~\eqref{eq:separate} for $A^rV$. This proves~\eqref{eq:separate} in the last case. The argument of Section~\ref{sec:ends} now gives disjointness at the ends of $W$, completing the induction. Applying~\eqref{eq:separate} to the function with the smooth cubic as its zero curve proves Lemma~\ref{lem:algebraic}.
\end{proof}

\section{Two-term Weyl asymptotics and eigenvalue comparisons}\label{sec:weyl}\label{sec:inequalities}

Ivrii's theorem~\cite[pp.~98--99]{Ivrii1980} has the same dynamical hypothesis for both boundary conditions. It concerns the flow on the unit cotangent bundle, where we identify unit covectors with unit velocities. We first pass from the two-dimensional collision section to the three-dimensional space $\Omega\times S^1$. The point requiring care is that a bound on individual flight lengths does not prevent infinitely many reflections in finite time.

\subsection{The periodic set of the billiard flow}

\begin{lemma}\label{lem:periodic-flow}
Let $\Omega$ be as in Theorem~\ref{thm:ivrii}. For Liouville-almost every initial state in $\Omega\times S^1$, the billiard trajectory is defined for all times, has only transverse reflections, and has finitely many reflections in each bounded time interval. If~$\mu(\bigcup_{p\ge1}\mathcal P_p)=0$, then the set of periodic points of the regular billiard flow has Liouville measure zero.
\end{lemma}

\begin{proof}
\emph{The regular flow.} For the corresponding result on the flow of a Schr\"odinger operator see~\cite[Theorem~7.4.8 in the author's version]{Ivrii2019}. In the plane we can use coordinates on oriented lines. Write $v=(\cos\theta,\sin\theta)$ and $h=(-\sin\theta,\cos\theta)\cdot x$. At a transverse collision, the absolute Jacobian of $(s,\theta)\mapsto(h,\theta)$ is $|v\cdot n_{\rm in}(x)|$. At fixed $s$ the change from $\theta$ to $\varphi$ has absolute Jacobian one, so the density $\mathrm{d}h\,\mathrm{d}\theta$ on lines induces $\mathrm{d}\mu$ on outgoing states. A flight preserves $h,\theta$. Reflection fixes the point, reverses angular orientation and preserves the absolute normal component. Thus $B$ preserves $\mu$.

Tangent lines form a null set in the line coordinates, since the two oriented tangent maps are smooth maps from the one-dimensional compact boundary. On each transverse chart the map to line coordinates is a local diffeomorphism, so the states whose next flight ends in tangency form a null set.

To invert a regular step, start from the outgoing state $(x',v')$ and undo reflection at $x'$. The incoming velocity there is $v=v'-2(v'\cdot n_{\rm in}(x'))n_{\rm in}(x')$. Follow $x'-tv$ to the first boundary point $x$ encountered for $t>0$. The preceding outgoing state is $(x,v)$. The same null-set argument applies to this inverse step. Removing the exceptional sets and all their regular forward and backward iterates leaves an invariant set of full measure on which $B$ is invertible.

\emph{Nonaccumulation of collisions.} For $z=(x,v)\in\Sigma_{\Omega}$ let $\tau(z)=\tau(x,v)>0$ be the time to the first subsequent boundary point, including a possible tangency. The function $\tau$ is lower semicontinuous and hence measurable. Indeed, if $\tau(z)>t>0$, transversality at departure and compactness of the rest of the flight up to time $t$ ensure the same inequality for all nearby initial states.

Fix $\varepsilon\in\{-1,1\}$ and let $A$ consist of the points of the invariant regular set for which $\sum_{j\ge0}\tau(B^{\varepsilon j}z)<\infty$. The set is invariant under $B$, since shifting the series by one term does not affect convergence. On $A$ the summands tend to zero. Since $\tau\le\diam \Omega$ and $\mu(\Sigma_{\Omega})=2|\partial \Omega|<\infty$, invariance and dominated convergence imply
\[
 \int_A\tau\,\mathrm{d}\mu=\lim_{j\to\infty}\int_A\tau(B^{\varepsilon j}z)\,\mathrm{d}\mu(z)=0.
\]
Positivity of $\tau$ gives $\mu(A)=0$. Thus almost every orbit has infinite total flight time in both directions.

\emph{Passing to the flow.} The flight coordinates in the interior are
\[
 (x,v,t)\longmapsto(x+tv,v),\qquad (x,v)\in\Sigma_{\Omega},\quad 0<t<\tau(x,v).
\]
At fixed $\theta$ its two position columns are the unit tangent and $v$, so its volume element is $\mathrm{d}\mu\,\mathrm{d}t$. To recover the coordinates, follow the line backwards to its first boundary point. This point is unique, and the intersection is transverse almost everywhere. Indeed, adding a longitudinal position coordinate to the null set of tangent lines still gives a null set by Fubini's theorem. For any measurable $E\subseteq\Sigma_{\Omega}$, the volume swept out by the corresponding flights is therefore $\int_E\tau\,\mathrm{d}\mu\le(\diam \Omega)\mu(E)$. In particular the exceptional points on the section sweep out a null set.

For a periodic point of the remaining flow, let $p$ be the number of reflections in one period. Boundedness gives $p\ge1$, and the divergence of the total flight times gives $p<\infty$. At the end of the period the position and velocity, hence also the preceding collision state, are unchanged. This state belongs to $\mathcal P_p$. By the measure-zero hypothesis, the union of these sets also sweeps out a null set.
\end{proof}

\subsection{Dirichlet and Neumann counting functions}\label{sec:riesz}

\begin{proof}[Proof of Corollary~\ref{cor:weyl}]
By Theorem~\ref{thm:ivrii} and Lemma~\ref{lem:periodic-flow}, the periodic points of the billiard flow have Liouville measure zero.

\emph{The spectral coefficients.} Apply Ivrii's theorem on each component of the compact smooth manifold $\ol \Omega$ with the Euclidean metric and zero lower order perturbation. Its minus case is the Dirichlet problem. In the plus case we take the Robin coefficient to be zero, that is, $\partial_{n_{\rm in}}u=0$ on $\partial \Omega$. The compact manifold $\ol \Omega$ has finitely many components, so areas, boundary lengths and the two counts add, and the Neumann zero modes contribute only $O_{\Omega}(1)$.

At frequency $R>0$ the interior term per unit area is the area of the frequency disk divided by $(2\pi)^2$, namely $R^2/(4\pi)$.

To check the boundary term of~\cite[Theorem~2.1]{Ivrii1980}, consider the half-plane $\{x_2>0\}$ with the Euclidean metric. The free spectral projector at energy $R^2$ has kernel
\[
 K_R(x-y)=\frac{1}{(2\pi)^2}\int_{|\xi|\le R}e^{\mi(x-y)\cdot\xi}\,\mathrm{d}\xi .
\]
For $y^*=(y_1,-y_2)$ the half-plane kernel is $K_R(x-y)+\varepsilon K_R(x-y^*)$, with $\varepsilon=-1$ for Dirichlet and $\varepsilon=1$ for Neumann. Indeed, the free Laplacian preserves the odd and even subspaces under reflection, and odd and even extension, respectively, impose zero value and zero normal derivative on $\{x_2=0\}$. Splitting the kernel integral over the two half-planes yields the stated signs.

On the diagonal at distance $r$ from the boundary we have $x-x^*=(0,2r)$. The cross section of the frequency disk at normal frequency $t$ has length $g_R(t)=2\sqrt{(R^2-t^2)_+}$, where $x_+=\max\{x,0\}$. With $\widehat g_R(u)=\int_{\RR}e^{-\mi ut}g_R(t)\,\mathrm{d}t$, the reflected term per unit boundary length from $0<r<L$ is
\begin{align*}
    \begin{aligned}
        \frac{\varepsilon}{(2\pi)^2}\int_0^L\int_{|\xi|\le R}\cos(2r\xi_2)\,\mathrm{d}\xi\,\mathrm{d}r
        &=\frac{\varepsilon}{(2\pi)^2}\int_0^L\widehat g_R(2r)\,\mathrm{d}r=\frac{\varepsilon}{4(2\pi)^2}\int_{-2L}^{2L}\widehat g_R(u)\,\mathrm{d}u.
    \end{aligned}
\end{align*}
The integrals over finite intervals are absolutely convergent and $g_R$ is even. Since $g_R$ is compactly supported, of bounded variation and continuous at zero, symmetric Fourier inversion gives the limit $\varepsilon g_R(0)/(8\pi)=\varepsilon R/(4\pi)$ as $L\to\infty$. These coefficients agree with~\cite[(1.1)--(1.2)]{Ivrii2016}, with unit ball volumes $\pi$ and $2$.

\emph{The pointwise remainder.} The half-plane computation identifies the local coefficient. The passage to the pointwise count on $\Omega$ uses the long-time estimate in~\cite[\S3, (3.3)--(3.6)]{Ivrii1980}. Let $N$ denote the count for the chosen boundary condition and $N^{<}$ its strict version. In dimension two, at frequency $R$, the estimate reads
\[
 \limsup_{R\to\infty}\frac{1}{R}
 \left|N^{<}(R^2)-\frac{|\Omega|}{4\pi}R^2-\varepsilon\frac{|\partial \Omega|}{4\pi}R\right|
 \le C_{\Omega}(T^{-1}+\delta).
\]
For each sufficiently large fixed $T$ it holds for all sufficiently small $\delta>0$, with $C_{\Omega}$ independent of both. The spatial cutoff within distance $2\delta$ of $\partial \Omega$ contributes at most $C_{\Omega}\delta$ by~\cite[(3.3)]{Ivrii1980}. By Theorem~\ref{thm:ivrii} and Lemma~\ref{lem:periodic-flow}, the initial states $(x,v)\in\Omega\times S^1$ in the remaining region whose trajectories have a tangency, an accumulation of reflections or a periodic return during $0<|t|\le T$ form a set of Liouville measure zero. This set can be covered by an open set of Liouville measure at most $\delta^2$. On this set the short-time estimate costs a factor $\delta^{-1}$ and hence contributes at most $C_{\Omega}\delta$~\cite[(3.4)--(3.5)]{Ivrii1980}. Away from it the time interval $[-T,T]$ can be used, producing the term $C_{\Omega}/T$. The limit in $R$ is taken first, so no uniformity of the lower order errors in the cutoffs is needed.

Let $\delta\downarrow0$ at fixed $T$ and then $T\to\infty$. This proves the two-term formula for the strict count used in the proof of Ivrii's theorem. To pass to the convention in his statement, use
\[
 N^{<}(E)\le N(E)\le N^{<}(E+1).
\]
Changing $E$ to $E+1$ changes the two explicit terms by $O_{\Omega}(1)$. Thus at $R=\sqrt E$ both counts have the same expansion, and $N(E)-N^{<}(E)=o_{\Omega}(\sqrt E)$. This also proves the multiplicity assertion.
\end{proof}

\begin{remark}[Positive Riesz means]
For comparison with~\cite[Theorem~1.1]{FrankLarson2025}, take $\rho_j=\lambda_j$ and $\varepsilon=-1$ for the Dirichlet problem, or $\rho_j=\mu_j$ and $\varepsilon=1$ for the Neumann problem. Write $N$ for the corresponding count including the endpoint. For each fixed $\gamma>0$, as $\lambda\to+\infty$,
\begin{align*}
    \begin{aligned}
        \sum_j(\lambda-\rho_j)_+^\gamma
        &=\gamma\int_0^\lambda(\lambda-t)^{\gamma-1}N(t)\,\mathrm{d}t\\
        &=\frac{|\Omega|}{4\pi(\gamma+1)}\lambda^{\gamma+1}
        +\varepsilon\frac{|\partial \Omega|\,\Gamma(\gamma+1)}{8\sqrt{\pi}\,\Gamma(\gamma+3/2)}
        \lambda^{\gamma+1/2}+o_{\Omega,\gamma}(\lambda^{\gamma+1/2}).
    \end{aligned}
\end{align*}
The first equality follows by integrating the finitely many contributing indicators $\mathbf 1_{\{\rho_j\le t\}}$. For $\alpha=1,1/2$, the substitution $t=\lambda u$ yields
\[
 \gamma\int_0^\lambda(\lambda-t)^{\gamma-1}t^\alpha\,\mathrm{d}t
 =\lambda^{\gamma+\alpha}\frac{\Gamma(\gamma+1)\Gamma(\alpha+1)}{\Gamma(\gamma+\alpha+1)}.
\]
The remainder $E(t)$ in Corollary~\ref{cor:weyl} is locally bounded, including at zero, and is $o_{\Omega}(\sqrt t)$ at infinity. Hence $|E(t)|\le C_{\Omega}(1+\sqrt t)$ for all $t\ge0$. After division by $\lambda^{\gamma+1/2}$ its contribution is
\[
 \gamma\int_0^1(1-u)^{\gamma-1}\frac{E(\lambda u)}{\sqrt\lambda}\,\mathrm{d}u.
\]
For $0<u<1$ the integrand tends to zero. For $\lambda\ge1$ its absolute value is at most $2\gamma C_{\Omega}(1-u)^{\gamma-1}$, integrable even for $0<\gamma<1$. Dominated convergence proves the expansion for both signs. In particular the Neumann zero modes are included, with total contribution $r\lambda^\gamma=o_{\Omega,\gamma}(\lambda^{\gamma+1/2})$.

At $\gamma=1$ the Dirichlet formula reads
\[
 \sum_j(\lambda-\lambda_j)_+=\int_0^\lambda N_{\mathrm{D}}(t)\,\mathrm{d}t=\frac{|\Omega|}{8\pi}\lambda^2-\frac{|\partial \Omega|}{6\pi}\lambda^{3/2}+o_{\Omega}(\lambda^{3/2}).
\]
For $h=\lambda^{-1/2}$ this sum equals $h^{-2}\operatorname{Tr}[(-h^2\Delta_{\Omega}-1)_-]$ in the normalization of~\cite[Theorem~1.1]{FrankGeisinger2011}, where $-\Delta_{\Omega}$ denotes the positive Dirichlet Laplacian and $x_-=\max\{-x,0\}$.
\end{remark}

\subsection{High-energy P\'olya inequalities and Dirichlet--Neumann index shifts}

An eigenvalue of multiplicity greater than one occupies several indices. The strict and inclusive counts locate both ends of this interval, so we can invert the two-term laws without assuming simplicity.

\begin{proof}[Proof of Corollary~\ref{cor:polya}]
Let $\rho_j$ stand for $\lambda_j$ or $\mu_j$ and let $N,N^{<}$ denote the corresponding counts. The inequalities $N^{<}(\rho_j)<j\le N(\rho_j)$ hold at every index. The bounds have the same first two terms by Corollary~\ref{cor:weyl}. Using $b_{\Omega}\sqrt{a_{\Omega}}=|\partial \Omega|/(4\pi)$, we obtain
\[
 j=a_{\Omega}\rho_j\mp b_{\Omega}\sqrt{a_{\Omega}\rho_j}+o_{\Omega}(\sqrt{\rho_j}),
\]
with the minus sign for Dirichlet and the plus sign for Neumann. Since $\rho_j\to\infty$, division by $a_{\Omega}\rho_j$ for large $j$ yields $j/(a_{\Omega}\rho_j)\to1$. Then $\sqrt{a_{\Omega}\rho_j}=\sqrt j+o_{\Omega}(\sqrt j)$, and solving for $a_{\Omega}\rho_j$ proves~\eqref{eq:ordered-spectra}. In the notation of Freitas and Gama~\cite[(1.6)]{FreitasGama2025}, the coefficients in dimension two are $c_0=1/a_{\Omega}$ and $c_1=b_{\Omega}/a_{\Omega}$.

Since $1=o(\sqrt j)$ and $\sqrt{j+1}/\sqrt j\to1$, both $a_{\Omega}\lambda_j-j$ and $j-a_{\Omega}\mu_{j+1}$ equal $b_{\Omega}\sqrt j+o_{\Omega}(\sqrt j)$. For $0\le c<b_{\Omega}$ the two errors are eventually smaller than $(b_{\Omega}-c)\sqrt j$ in absolute value, which proves the asserted bounds. Finally,
\[
 \sqrt{\lambda_j}-\sqrt{\mu_j}
 =\frac{a_{\Omega}\lambda_j-a_{\Omega}\mu_j}{a_{\Omega}(\sqrt{\lambda_j}+\sqrt{\mu_j})}
 \longrightarrow\frac{b_{\Omega}}{\sqrt{a_{\Omega}}}=\frac{|\partial \Omega|}{|\Omega|}.
\]
\end{proof}

\medskip
\noindent\textbf{The largest strict index shift.} At a Dirichlet eigenvalue the difference of the two counts measures the available shift up to a possible repetition of that Dirichlet eigenvalue. The multiplicity estimate in Corollary~\ref{cor:weyl} makes this ambiguity negligible on the scale $\sqrt j$. For the comparison at every index, we use a plane wave on each component.

\begin{proof}[Proof of Corollary~\ref{cor:shift}]
\emph{Counting at the Dirichlet threshold.} Exactly $j+s_j$ Neumann eigenvalues are strictly below $\lambda_j$. Once we know that $s_j\ge0$, this identifies $s_j$ as the largest nonnegative shift giving strict inequality. The exact relation with the two counts is
\[
 s_j=\big(N_{\mathrm{N}}^{<}(\lambda_j)-N_{\mathrm{D}}(\lambda_j)\big)+\big(N_{\mathrm{D}}(\lambda_j)-j\big).
\]
The second term is nonnegative and smaller than the Dirichlet multiplicity at $\lambda_j$. Applying~\eqref{eq:count-gap} to the first term and using $a_{\Omega}\lambda_j\sim j$ from~\eqref{eq:ordered-spectra}, we find
\[
 s_j=\frac{|\partial \Omega|}{2\pi}\sqrt{\lambda_j}+o_{\Omega}(\sqrt{\lambda_j})
     =2b_{\Omega}\sqrt j+o_{\Omega}(\sqrt j).
\]
Replacing $N_{\mathrm{N}}^{<}$ by $N_{\mathrm{N}}$ adds the Neumann multiplicity at $\lambda_j$, also $o_{\Omega}(\sqrt j)$ by Corollary~\ref{cor:weyl}.

\emph{Moving the Neumann index.} We use the comparison of Freitas and Gama~\cite[proof of Theorem~A and \S3.3]{FreitasGama2025}. Since $p_j=O(\sqrt j)$, we have $(j+p_j)/j\to1$, and the remainder at index $j+p_j$ is still $o(\sqrt j)$. Subtracting the expansions in~\eqref{eq:ordered-spectra} gives
\[
 \frac{a_{\Omega}(\lambda_j-\mu_{j+p_j})}{\sqrt j}
 =b_{\Omega}\left(1+\sqrt{1+p_j/j}\right)-\frac{p_j}{\sqrt j}+o(1),
\]
which proves~\eqref{eq:shift-limit}. In particular the difference is eventually positive for $c<2b_{\Omega}$ and eventually negative for $c>2b_{\Omega}$.

The planar isoperimetric inequality gives $b_{\Omega}\ge1$ with equality only for a disk. For disconnected $\Omega$, sum the inequalities for the components and use $\sum_i\sqrt{|\Omega_i|}>\sqrt{|\Omega|}$ when there is more than one component $\Omega_i$. If $\Omega$ is not a disk, the choice $p_j=\lfloor2\sqrt j\rfloor+1$ therefore satisfies $p_j/\sqrt j\to2<2b_{\Omega}$. For a disk every $c>2$ gives the reverse strict comparison for large $j$.

\emph{A strict comparison at every index.} We prove $s_j\ge r$ for every $j$ by applying Filonov's plane wave argument~\cite[pp.~414--415, (1)--(3)]{Filonov2005} on each component. Fix a component $\Omega_i$ and an energy $E>0$. In complex $L^2(\Omega_i)$ let $F$ be the span of the Dirichlet eigenfunctions with eigenvalues at most $E$, and $G$ the Neumann eigenspace at $E$.

First, $H^1_0(\Omega_i)\cap G=\{0\}$. Let $u$ belong to this intersection. Its zero extension $\widetilde u$ lies in $H^1(\RR^2)$, with gradient the zero extension of $\nabla u$, by approximation in $H^1_0(\Omega_i)$. For every $\phi\in C_c^\infty(\RR^2)$ the restriction $\phi|_{\Omega_i}$ is an admissible Neumann test in $H^1(\Omega_i)$. Hence
\[
 \int_{\RR^2}\nabla\widetilde u\cdot\overline{\nabla\phi}\,\mathrm{d}x
 =\int_{\Omega_i}\nabla u\cdot\overline{\nabla\phi}\,\mathrm{d}x
 =E\int_{\RR^2}\widetilde u\,\overline\phi\,\mathrm{d}x .
\]
It follows that $(|\xi|^2-E)\widehat{\widetilde u}=0$ in distributions. An $L^2$ function supported on the circle $|\xi|^2=E$ vanishes almost everywhere, so Plancherel's theorem gives $u=0$.

Choose $\xi\in\RR^2$ with $|\xi|^2=E$ such that the plane wave $w(x)=\me^{\mi x\cdot\xi}$ lies outside $F\oplus G$. Indeed, this family contains arbitrarily many linearly independent functions on $\Omega_i$. For a finite list of distinct frequencies, choose a direction orthogonal to none of their pairwise differences. Their projections onto this direction are distinct. A linear relation in $L^2(\Omega_i)$ holds pointwise by continuity, hence on a short interior segment in the chosen direction. Differentiating the relation along the segment at an interior point gives a Vandermonde system in these projections, so all coefficients vanish.

For the form
\[
 q_E(u,v)=\int_{\Omega_i} \big(\nabla u\cdot\overline{\nabla v}-Eu\overline v\big)\,\mathrm{d}x
\]
the Dirichlet expansion of $f\in F$ gives $q_E(f,f)\le0$, while $q_E(g,v)=0$ for all $g\in G$ and $v\in H^1(\Omega_i)$. Since $|\nabla w|^2=E|w|^2$, we have $q_E(w,w)=0$. Also $q_E(w,f)=0$ for $f\in F$. Indeed, integration by parts in $-\Delta w=Ew$ against a compactly supported smooth test produces no boundary term, and the identity extends to $H^1_0(\Omega_i)$ by density and continuity.

Thus $q_E$ is nonpositive on $F\oplus G\oplus\CC w$. By the min--max principle, at least $\dim F+\dim G+1$ Neumann eigenvalues on $\Omega_i$ are at most $E$. Since the full Neumann eigenspace at $E$ has
dimension $\dim G$, at least $\dim F+1$ Neumann
eigenvalues are strictly below $E$.

Adding over the $r$ components at $E=\lambda_j$ yields $s_j\ge N_{\mathrm{D}}(\lambda_j)+r-j\ge r$. The positive sequence $s_j/\sqrt j$ has positive limit $2b_{\Omega}$, so its infimum is positive. For any $a\ge0$ and integer $j\ge1$ we now have
\[
 \mu_{j+\lceil a\sqrt j\rceil}<\lambda_j
 \quad\Longleftrightarrow\quad \lceil a\sqrt j\rceil\le s_j
 \quad\Longleftrightarrow\quad a\le s_j/\sqrt j.
\]
Taking the intersection over $j$ proves the assertion (3) in Corollary~\ref{cor:shift}, including the endpoint.

\emph{The critical coefficient.} Both $s_j/\sqrt j$ and $(N_{\mathrm{N}}(\lambda_j)-j+1)/\sqrt j$ tend to $2b_{\Omega}$. At index $j+s_j$ we have the last Neumann eigenvalue strictly below $\lambda_j$. At index $N_{\mathrm{N}}(\lambda_j)+1$ we have the first one strictly above it. This proves the two strict comparisons even when $\lambda_j$ is a common eigenvalue.
\end{proof}

\section*{Declarations}

\noindent\textbf{Conflict of interest.}
The authors declare that they have no conflicts of interest.

\medskip

\noindent\textbf{Data availability.}
Data sharing is not applicable to this article, as no datasets were generated or analyzed during the current study.

\medskip

\noindent\textbf{Generative AI disclosure.}
The authors discussed possible proof strategies with ChatGPT and used it to work through calculations and check their mathematical arguments. ChatGPT also assisted with the literature review and the preparation and revision of the manuscript. As noted at the beginning of this paper, the authors will soon release a more readable version.

\bibliographystyle{abbrvurl}
\bibliography{references}

\begin{thebibliography}{10}

\bibitem{AdamczewskiBell2013}
B.~Adamczewski and J.~P. Bell.
\newblock Diagonalization and rationalization of algebraic {Laurent} series.
\newblock {\em Ann. Sci. {\'E}c. Norm. Sup{\'e}r. (4)}, 46(6):963--1004, 2013.
\newblock \href {https://doi.org/10.24033/asens.2207}
  {\path{doi:10.24033/asens.2207}}.

\bibitem{BakievMolodyk2026}
T.~Bakiev and I.~Molodyk.
\newblock Billiard maps of confocal ellipses commute: a geometric proof.
\newblock Preprint, {arXiv}:2607.23853 [math.{DS}], 2026.
\newblock URL: \url{https://arxiv.org/abs/2607.23853}.

\bibitem{BaryshnikovZharnitsky2005}
Y.~Baryshnikov and V.~Zharnitsky.
\newblock Billiards and nonholonomic distributions.
\newblock {\em J. Math. Sci., New York}, 128(2):2706--2710, 2005.
\newblock \href {https://doi.org/10.1007/s10958-005-0220-1}
  {\path{doi:10.1007/s10958-005-0220-1}}.

\bibitem{Baur2026Jordan}
M.~Baur.
\newblock Exact {Weyl} formula for rectifiable {Jordan} domains.
\newblock Preprint, {arXiv}:2612.01944v2 [math.{SP}], 2026.
\newblock URL: \url{https://arxiv.org/abs/2612.01944v2}.

\bibitem{Berard1983}
P.~H. B{\'e}rard.
\newblock Remarques sur la conjecture de {Weyl}. ({Remarks} on the conjecture
  of {Weyl}).
\newblock {\em Compos. Math.}, 48:35--53, 1983.
\newblock URL: \url{https://eudml.org/doc/89586}.

\bibitem{BialyMironov2017}
M.~Bialy and A.~E. Mironov.
\newblock Angular billiard and algebraic {Birkhoff} conjecture.
\newblock {\em Adv. Math.}, 313:102--126, 2017.
\newblock URL: \url{https://arxiv.org/abs/1601.03196v1}, \href
  {https://doi.org/10.1016/j.aim.2017.04.001}
  {\path{doi:10.1016/j.aim.2017.04.001}}.

\bibitem{DaiSun2026}
G.~Dai and Y.~Sun.
\newblock {P{\'o}lya}'s conjecture for {Neumann} eigenvalues of annuli.
\newblock Preprint, {arXiv}:2610.05146v2 [math.{SP}], 2026.
\newblock URL: \url{https://arxiv.org/abs/2610.05146v2}.

\bibitem{DragovicRadnovic2008}
V.~Dragovi\'c and M.~Radnovi\'c.
\newblock Hyperelliptic {Jacobians} as billiard algebra of pencils of quadrics:
  {Beyond} {Poncelet} porisms.
\newblock {\em Adv. Math.}, 219(5):1577--1607, 2008.
\newblock URL: \url{https://arxiv.org/abs/0710.3656v2}, \href
  {https://doi.org/10.1016/j.aim.2008.06.021}
  {\path{doi:10.1016/j.aim.2008.06.021}}.

\bibitem{DuistermaatGuillemin1975}
J.~J. Duistermaat and V.~W. Guillemin.
\newblock The spectrum of positive elliptic operators and periodic
  bicharacteristics.
\newblock {\em Invent. Math.}, 29:39--79, 1975.
\newblock \href {https://doi.org/10.1007/BF01405172}
  {\path{doi:10.1007/BF01405172}}.

\bibitem{Entin2021}
A.~Entin.
\newblock Monodromy of hyperplane sections of curves and decomposition
  statistics over finite fields.
\newblock {\em Int. Math. Res. Not.}, 2021(14):10409--10441, 2021.
\newblock \href {https://doi.org/10.1093/imrn/rnz120}
  {\path{doi:10.1093/imrn/rnz120}}.

\bibitem{EswarathasanPolterovichToth2016}
S.~Eswarathasan, I.~Polterovich, and J.~A. Toth.
\newblock Smooth billiards with a large {Weyl} remainder.
\newblock {\em Int. Math. Res. Not.}, 2016(12):3639--3677, 2016.
\newblock URL: \url{https://arxiv.org/abs/1304.6440}, \href
  {https://doi.org/10.1093/imrn/rnv256} {\path{doi:10.1093/imrn/rnv256}}.

\bibitem{Fierobe2021}
C.~Fierobe.
\newblock Thesis manuscript: {Projective} and complex billiards, periodic
  orbits and {Pfaffian} systems.
\newblock Preprint, {arXiv}:2107.01888 [math.{DS}], 2021.
\newblock URL: \url{https://arxiv.org/abs/2107.01888}.

\bibitem{Filonov2005}
N.~Filonov.
\newblock On an inequality between {Dirichlet} and {Neumann} eigenvalues for
  the {Laplace} operator.
\newblock {\em St. Petersbg. Math. J.}, 16(2):413--416, 2005.
\newblock \href {https://doi.org/10.1090/S1061-0022-05-00857-5}
  {\path{doi:10.1090/S1061-0022-05-00857-5}}.

\bibitem{FilonovLevitinPolterovichSher2023}
N.~Filonov, M.~Levitin, I.~Polterovich, and D.~A. Sher.
\newblock {P{\'o}lya}'s conjecture for {Euclidean} balls.
\newblock {\em Invent. Math.}, 234(1):129--169, 2023.
\newblock \href {https://doi.org/10.1007/s00222-023-01198-1}
  {\path{doi:10.1007/s00222-023-01198-1}}.

\bibitem{FilonovLevitinPolterovichSher2026}
N.~Filonov, M.~Levitin, I.~Polterovich, and D.~A. Sher.
\newblock {P{\'o}lya}'s conjecture for {Dirichlet} eigenvalues of annuli.
\newblock {\em J. Lond. Math. Soc., II. Ser.}, 113(2):Article ID e70425, 37 p.,
  2026.
\newblock \href {https://doi.org/10.1112/jlms.70425}
  {\path{doi:10.1112/jlms.70425}}.

\bibitem{Filonov2026}
N.~D. Filonov.
\newblock Inequalities between {Dirichlet} and {Neumann} eigenvalues in large
  dimensions.
\newblock Preprint, {arXiv}:2606.30120v2 [math.{SP}], 2026.
\newblock URL: \url{https://arxiv.org/abs/2606.30120v2}.

\bibitem{FrankGeisinger2011}
R.~L. Frank and L.~Geisinger.
\newblock Two-term spectral asymptotics for the {Dirichlet} {Laplacian} on a
  bounded domain.
\newblock In P.~Exner, editor, {\em Mathematical results in quantum physics},
  pages 138--147. World Scientific, Hackensack, NJ, 2011.
\newblock URL: \url{https://arxiv.org/abs/1105.5182v1}.

\bibitem{FrankLarson2020}
R.~L. Frank and S.~Larson.
\newblock Two-term spectral asymptotics for the {Dirichlet} {Laplacian} in a
  {Lipschitz} domain.
\newblock {\em J. Reine Angew. Math.}, 766:195--228, 2020.
\newblock URL: \url{https://arxiv.org/abs/1901.09771v2}, \href
  {https://doi.org/10.1515/crelle-2019-0019}
  {\path{doi:10.1515/crelle-2019-0019}}.

\bibitem{FrankLarson2025}
R.~L. Frank and S.~Larson.
\newblock Riesz means asymptotics for {Dirichlet} and {Neumann} {Laplacians} on
  {Lipschitz} domains.
\newblock {\em Invent. Math.}, 241(3):999--1079, 2025.
\newblock URL: \url{https://arxiv.org/abs/2407.11808v3}, \href
  {https://doi.org/10.1007/s00222-025-01352-x}
  {\path{doi:10.1007/s00222-025-01352-x}}.

\bibitem{FreitasGama2025}
P.~Freitas and M.~Gama.
\newblock On the (growing) gap between {Dirichlet} and {Neumann} eigenvalues.
\newblock Preprint, {arXiv}:2405.18079v2 [math.{SP}], 2025.
\newblock URL: \url{https://arxiv.org/abs/2405.18079v2}.

\bibitem{Glutsyuk2014}
A.~Glutsyuk.
\newblock On odd-periodic orbits in complex planar billiards.
\newblock {\em J. Dyn. Control Syst.}, 20(3):293--306, 2014.
\newblock URL: \url{https://arxiv.org/abs/1309.1849v1}, \href
  {https://doi.org/10.1007/s10883-014-9236-5}
  {\path{doi:10.1007/s10883-014-9236-5}}.

\bibitem{Glutsyuk2017}
A.~Glutsyuk.
\newblock On 4-reflective complex analytic planar billiards.
\newblock {\em J. Geom. Anal.}, 27(1):183--238, 2017.
\newblock URL: \url{https://arxiv.org/abs/1405.5990}, \href
  {https://doi.org/10.1007/s12220-016-9679-x}
  {\path{doi:10.1007/s12220-016-9679-x}}.

\bibitem{Glutsyuk2021}
A.~Glutsyuk.
\newblock On polynomially integrable {Birkhoff} billiards on surfaces of
  constant curvature.
\newblock {\em J. Eur. Math. Soc. (JEMS)}, 23(3):995--1049, 2021.
\newblock URL: \url{https://arxiv.org/abs/1706.04030v7}, \href
  {https://doi.org/10.4171/JEMS/1027} {\path{doi:10.4171/JEMS/1027}}.

\bibitem{GlutsyukKudryashov2012}
A.~Glutsyuk and Y.~Kudryashov.
\newblock No planar billiard possesses an open set of quadrilateral
  trajectories.
\newblock {\em J. Mod. Dyn.}, 6(3):287--326, 2012.
\newblock \href {https://doi.org/10.3934/jmd.2012.6.287}
  {\path{doi:10.3934/jmd.2012.6.287}}.

\bibitem{Glutsyuk2026}
A.~A. Glutsyuk.
\newblock On complex algebraic caustics in planar and projective billiards.
\newblock {\em Regul. Chaotic Dyn.}, 31(1):132--149, 2026.
\newblock URL: \url{https://arxiv.org/abs/2509.11257v1}, \href
  {https://doi.org/10.1134/S1560354726010016}
  {\path{doi:10.1134/S1560354726010016}}.

\bibitem{GuoJiangWangYang2026}
J.~Guo, T.~Jiang, Z.~Wang, and X.~Yang.
\newblock Bessel functions and {Weyl}'s law for balls and spherical shells.
\newblock {\em Adv. Math.}, 484:Article ID 110715, 57 p., 2026.
\newblock URL: \url{https://arxiv.org/abs/2412.14059v1}, \href
  {https://doi.org/10.1016/j.aim.2025.110715}
  {\path{doi:10.1016/j.aim.2025.110715}}.

\bibitem{Ivrii2016}
V.~Ivrii.
\newblock 100 years of {Weyl}'s law.
\newblock {\em Bull. Math. Sci.}, 6(3):379--452, 2016.
\newblock \href {https://doi.org/10.1007/s13373-016-0089-y}
  {\path{doi:10.1007/s13373-016-0089-y}}.

\bibitem{Ivrii2019}
V.~Ivrii.
\newblock {\em Microlocal analysis, sharp spectral asymptotics and applications
  I. {Semiclassical} microlocal analysis and local and microlocal semiclassical
  asymptotics}.
\newblock Springer, Cham, 2019.
\newblock See also the author's version of July 9, 2023, Chapter 7.
\newblock URL:
  \url{https://www.math.toronto.edu/ivrii/Victor_Ivrii_Microlocal_Analysis,_Sharp_Spectral_Asymptotics_and_Applications.pdf},
  \href {https://doi.org/10.1007/978-3-030-30557-4}
  {\path{doi:10.1007/978-3-030-30557-4}}.

\bibitem{Ivrii1980}
V.~Y. Ivrii.
\newblock Second term of the spectral asymptotic expansion of the
  {Laplace}-{Beltrami} operator on manifolds with boundary.
\newblock {\em Funct. Anal. Appl.}, 14:98--106, 1980.
\newblock \href {https://doi.org/10.1007/BF01086550}
  {\path{doi:10.1007/BF01086550}}.

\bibitem{Melrose1980}
R.~B. Melrose.
\newblock Weyl's conjecture for manifolds with concave boundary.
\newblock Geometry of the {Laplace} operator, {Honolulu}/{Hawaii} 1979, {Proc}.
  {Symp}. {Pure} {Math}. 36, 257-274 (1980)., 1980.

\bibitem{MerenkovZharnitsky2012}
S.~Merenkov and V.~Zharnitsky.
\newblock Hausdorff dimension of three-period orbits in {Birkhoff} billiards.
\newblock {\em Nonlinearity}, 25(7):1947--1954, 2012.
\newblock URL: \url{https://arxiv.org/abs/1112.2745v1}, \href
  {https://doi.org/10.1088/0951-7715/25/7/1947}
  {\path{doi:10.1088/0951-7715/25/7/1947}}.

\bibitem{NovitskiiSafarov2001}
M.~Novitskii and Y.~Safarov.
\newblock Periodic points of quasianalytic {Hamiltonian} billiards.
\newblock In {\em Entire functions in modern analysis}, volume~15 of {\em Isr.
  Math. Conf. Proc.}, pages 269--287. Bar-Ilan University, Ramat-Gan, 2001.
\newblock URL: \url{https://arxiv.org/abs/math/0110134v1}.

\bibitem{PirolaSchlesinger2005}
G.~P. Pirola and E.~Schlesinger.
\newblock Monodromy of projective curves.
\newblock {\em J. Algebr. Geom.}, 14(4):623--642, 2005.
\newblock \href {https://doi.org/10.1090/S1056-3911-05-00408-X}
  {\path{doi:10.1090/S1056-3911-05-00408-X}}.

\bibitem{Polya1961}
G.~P{\'o}lya.
\newblock On the eigenvalues of vibrating membranes.
\newblock {\em Proc. Lond. Math. Soc. (3)}, 11:419--433, 1961.
\newblock \href {https://doi.org/10.1112/plms/s3-11.1.419}
  {\path{doi:10.1112/plms/s3-11.1.419}}.

\bibitem{Rohleder2026}
J.~Rohleder.
\newblock A strict {Neumann}-{Dirichlet} eigenvalue inequality on planar
  domains.
\newblock Preprint, {arXiv}:2611.31134v1 [math.{SP}], 2026.
\newblock URL: \url{https://arxiv.org/abs/2611.31134v1}.

\bibitem{Rychlik1989}
M.~R. Rychlik.
\newblock Periodic points of the billiard ball map in a convex domain.
\newblock {\em J. Differ. Geom.}, 30(1):191--205, 1989.
\newblock \href {https://doi.org/10.4310/jdg/1214443290}
  {\path{doi:10.4310/jdg/1214443290}}.

\bibitem{SafarovFilonov2010}
Y.~G. Safarov and N.~D. Filonov.
\newblock Asymptotic estimates of the difference between the {Dirichlet} and
  {Neumann} counting functions.
\newblock {\em Funct. Anal. Appl.}, 44(4):286--294, 2010.
\newblock \href {https://doi.org/10.1007/s10688-010-0039-5}
  {\path{doi:10.1007/s10688-010-0039-5}}.

\bibitem{Suris2016}
Y.~B. Suris.
\newblock Billiards in confocal quadrics as a pluri-{Lagrangian} system.
\newblock {\em Theor. Appl. Mech. (Belgrade)}, 43(2):221--228, 2016.
\newblock \href {https://doi.org/10.2298/TAM160304008S}
  {\path{doi:10.2298/TAM160304008S}}.

\bibitem{TangWang2026}
Q.~Tang and Z.~Wang.
\newblock Strict {Dirichlet} {P{\'o}lya} inequality for simply connected planar
  domains.
\newblock Preprint, {arXiv}:2610.13139v1 [math.{AP}], 2026.
\newblock URL: \url{https://arxiv.org/abs/2610.13139v1}.

\bibitem{TangWang2026Neumann}
Q.~Tang and Z.~Wang.
\newblock Strict {Neumann} {P{\'o}lya} inequality for simply connected planar
  {Lipschitz} domains.
\newblock Preprint, {arXiv}:2612.14211v1 [math.{AP}], 2026.
\newblock URL: \url{https://arxiv.org/abs/2612.14211v1}.

\bibitem{Vasilev1983}
D.~G. Vasil'ev.
\newblock Binomial asymptotics of the spectrum of a boundary-value problem.
\newblock {\em Funct. Anal. Appl.}, 17:309--311, 1983.
\newblock \href {https://doi.org/10.1007/BF01076725}
  {\path{doi:10.1007/BF01076725}}.

\bibitem{Vasilev1984}
D.~G. Vasil'ev.
\newblock Two-term asymptotics of the spectrum of a boundary-value problem
  under an interior reflection of general form.
\newblock {\em Funct. Anal. Appl.}, 18:267--277, 1984.
\newblock \href {https://doi.org/10.1007/BF01083689}
  {\path{doi:10.1007/BF01083689}}.

\bibitem{VinogradovPostnikov1967}
I.~M. Vinogradov and A.~G. Postnikov.
\newblock On the present state and the main directions of research in analytic
  number theory.
\newblock {\em Russ. Math. Surv.}, 22(1):1--12, 1967.
\newblock \href {https://doi.org/10.1070/RM1967v022n01ABEH001202}
  {\path{doi:10.1070/RM1967v022n01ABEH001202}}.

\bibitem{Vorobets1994}
Y.~B. Vorobets.
\newblock On the measure of the set of periodic points of the billiard.
\newblock {\em Math. Notes}, 55(5):455--460, 1994.
\newblock \href {https://doi.org/10.1007/BF02110371}
  {\path{doi:10.1007/BF02110371}}.

\bibitem{Weinreich2025}
M.~Weinreich.
\newblock Algebraic billiards in the {Fermat} hyperbola.
\newblock {\em Adv. Math.}, 483:110674, 2025.
\newblock URL: \url{https://arxiv.org/abs/2406.16172v3}, \href
  {https://doi.org/10.1016/j.aim.2025.110674}
  {\path{doi:10.1016/j.aim.2025.110674}}.

\bibitem{Weyl1911}
H.~Weyl.
\newblock {\"U}ber die asymptotische {Verteilung} der {Eigenwerte}.
\newblock {\em Nachr. Ges. Wiss. G{\"o}ttingen, Math.-Phys. Kl.},
  1911:110--117, 1911.
\newblock URL: \url{https://eudml.org/doc/58792}.

\bibitem{Weyl1913}
H.~Weyl.
\newblock {\"U}ber die {Randwertaufgabe} der {Strahlungstheorie} und
  asymptotische {Spektralgesetze}.
\newblock {\em J. Reine Angew. Math.}, 143:177--202, 1913.
\newblock \href {https://doi.org/10.1515/crll.1913.143.177}
  {\path{doi:10.1515/crll.1913.143.177}}.

\bibitem{Wojtkowski1994}
M.~P. Wojtkowski.
\newblock Two applications of {Jacobi} fields to the billiard ball problem.
\newblock {\em J. Differ. Geom.}, 40(1):155--164, 1994.
\newblock \href {https://doi.org/10.4310/jdg/1214455290}
  {\path{doi:10.4310/jdg/1214455290}}.

\end{thebibliography}

\end{document}